\documentclass[a4paper,reqno,11pt]{amsart}

\usepackage{txfonts}
\usepackage{amssymb, amsfonts, amsmath, amsthm}
\usepackage{mathrsfs}
\usepackage{stmaryrd}
\usepackage{esint}
\usepackage{extarrows}
\usepackage{chemarrow}
\usepackage[normalem]{ulem}
\usepackage{soul}
\usepackage{xcolor}

\usepackage[numbers,sort&compress]{natbib}

\usepackage{booktabs, tabularx}
\usepackage{tikz}
\usetikzlibrary{calc}

\usepackage[left=1in, right=1in, top=1in, bottom=1in]{geometry}

\newtheorem{Theorem}{Theorem}[section]

\newtheorem{Lemma}{Lemma}[section]

\newtheorem{Remark}{Remark}[section]
\newtheorem{Corollary}{Corollary}[section]

\numberwithin{equation}{section}

\usepackage{hyperref}
\hypersetup{
    bookmarksnumbered=true,
    colorlinks=false,
    pdfborder={0 0 1},
    linkcolor=blue,
    citecolor=green,
    urlcolor=magenta,
}

\usepackage{bookmark}

\DeclareMathOperator{\diver}{div}
\DeclareMathOperator{\cur}{curl}

\definecolor{deepblue}{RGB}{25,25,112}
\definecolor{deepgreen}{RGB}{0,100,0}
\definecolor{deepred}{RGB}{139,0,0}
\definecolor{deepmaroon}{RGB}{128,0,0}

\newcommand{\na}{\nabla}

\newcommand{\al}{\alpha}
\newcommand{\be}{\beta}
\newcommand{\ga}{\gamma}

\newcommand{\la}{\lambda}
\newcommand{\de}{\delta}
\newcommand{\si}{\sigma}
\newcommand{\pa}{\partial}

\newcommand{\va}{\varepsilon}
\newcommand{\De}{\Delta}

\def\r3{\mathbb{R}^3}

\makeatletter
\@namedef{subjclassname@2020}{\textup{2020} Mathematics Subject Classification}
\makeatother

\allowdisplaybreaks

\def\XXint#1#2#3{{\setbox0=\hbox{$#1{#2#3}{\int}$}
    \vcenter{\hbox{$#2#3$}}\kern-.6\wd0}}

\begin{document}
\bibliographystyle{plain}

\title[G\MakeLowercase{lobal classical solutions for compressible viscoelastic equations}]
{G\MakeLowercase{lobal existence of classical solutions to the compressible viscoelastic system with large initial data of spherical symmetry}}

\author{Chun Liu}
\address{Chun Liu \newline Department of Mathematics, City University of Hong Kong, Kowloon, Hong Kong, China}
\email{chuliu@cityu.edu.hk}

\author{Zhong Tan}
\address{Zhong Tan \newline School of Mathematical Sciences, Xiamen University, Xiamen, Fujian 361005, China}
\email{tan85@xmu.edu.cn}

\author{Yong Wang}
\address{Yong Wang \newline School of Mathematical Sciences, Key Laboratory of Mathematical Foundation and Computation in Nonlinear Sciences of Guangdong Higher Education Institutes, South China Normal University, Guangzhou, Guangdong 510631, China}
\email{wangyongxmu@163.com}

\author{Jianquan Yang$^\ast$}
\address{Jianquan Yang \newline School of Mathematical Sciences, Key Laboratory of Mathematical Foundation and Computation in Nonlinear Sciences of Guangdong Higher Education Institutes, South China Normal University, Guangzhou, Guangdong 510631, China}
\email{yangjianquanscnu@163.com}

\thanks{$^\ast$Corresponding author: Jianquan Yang (yangjianquanscnu@163.com).}

\begin{abstract}
The existence of global classical solutions to the compressible viscoelastic equations without restrictions on the size of the initial data is a challenging open problem [X. P. Hu, F. H. Lin, and C. Liu, Equations for viscoelastic fluids. In Handbook of Mathematical Analysis in Mechanics of Viscous Fluids, 2018].
In this paper, we give a positive answer to this problem in bounded annular domains of $\mathbb{R}^n$ ($n=2,3$) for spherically symmetric initial data.
For the spherically symmetric compressible viscoelastic flows, we first show that the deformation gradient $\mathbb{F}$ is a symmetric-tensor-valued isotropic function taking the form
$\mathbb{F}(x,t)=f(r,t)\frac{x\otimes x}{r^2}+g(r,t)\mathbb{I}_n$,
where $r=|x|$ and $\mathbb{I}_n$ is the $n\times n$ identity matrix.
Then, by exploiting certain well-chosen functionals and a structural identity $\rho(f+g)g^{n-1}=1$, we obtain the pointwise bounds of the density and the deformation gradient, which are essential for establishing the global well-posedness.
We also point out that the effective viscous flux
$\mathcal{G}=(2\mu+\la)\left(u_r+\frac{(n-1)u}{r}\right)-P(\rho)+\rho (f+g)^2$
plays a key role in deriving higher-order energy estimates.
To the best of our knowledge, this is the first result on the global classical solutions to the compressible viscoelastic system with large, spherically symmetric initial data and general pressure laws in two and three dimensions.
\end{abstract}

\maketitle

\setcounter{tocdepth}{3}

\pagenumbering{Roman}
\tableofcontents

\pagenumbering{arabic}

\section{Introduction}
In this paper, we investigate the compressible viscoelastic system (\cite{Hu-Wang2010,Qian-Zhang2010,Giga-Kirshtein-Liu2018}) in a bounded
domain $\Omega\subset\mathbb{R}^n$ ($n=2,3$):
    \begin{equation}
		\label{1.1}
		\begin{cases}
			\ \rho_t+\diver(\rho U)=0,\\
            \ (\rho U)_t+\diver(\rho U\otimes U)+\nabla P(\rho)=\mu\Delta U+(\mu+\la)\na\diver U
            +\diver(\rho\mathbb{F}\mathbb{F}^{\top}),\\
            \ \mathbb{F}_t+U\cdot\na \mathbb{F}=\na U\mathbb{F},
            \quad (x,t)\in\Omega\times\mathbb{R}^+,
		\end{cases}
	\end{equation}
with the initial data
    \begin{equation}
		\label{1.2}
        (\rho,U,\mathbb{F})(x,0)
        =(\rho_0,U_0,\mathbb{F}_0)(x)
        \quad\text{for}\ x\in\Omega,
	\end{equation}
and the no-slip boundary condition
    \begin{equation}
		\label{1.2-1}
        U(x,t)=0\quad\text{for}\ x\in\pa\Omega,\ t\geq0.
	\end{equation}
The unknown variables $\rho=\rho(x,t)$, $U=U(x,t)\in\mathbb{R}^n$, and $\mathbb{F}=\mathbb{F}(x,t)\in\mathbb{M}^{n\times n}$ (the set of $n\times n$ matrices with positive determinants) denote the density, the velocity field, and the deformation gradient, respectively.
The function $P=P(\rho)$ denotes the pressure, which satisfies \eqref{1.7}.
The shear viscosity coefficient $\mu$ and the bulk one $\la$ are constants and satisfy the usual physical constraints: $\mu>0$ and $2\mu+n\la\geq0$.
The symbol $\otimes$ denotes the Kronecker tensor product and the superscript $\top$ means the transpose.

There are numerous studies on the well-posedness and dynamic behavior of solutions to the compressible viscoelastic system \eqref{1.1}.
For the three-dimensional (3D) Cauchy problem, Hu and Wang \cite{Hu-Wang2010} established the existence and uniqueness of the local strong solution with large initial data.
Later, under the condition that the initial data are close to the constant equilibrium state in the $H^2$ framework, Hu and Wu \cite{Hu-Wu2013} showed the global existence and optimal convergence rates of strong solutions.
For the multidimensional ($n\geq2$) case, Qian and Zhang \cite{Qian-Zhang2010}
obtained the local strong solutions with large initial data in the critical $L^p$ framework and the global well-posedness near equilibrium in the critical $L^2$ framework; see also \cite{Han-Zi2020}.
Later, the authors of \cite{Jia-Peng-Mei2014,Pan-Xu2019} established the global well-posedness and optimal time-decay rates in the $L^p$-based Besov space.
This allows the construction of the global solution with highly oscillating initial velocity and thereby improves the results in \cite{Qian-Zhang2010}.
In the case of vanishing shear viscosity ($\mu=0$), Hu and Zhao \cite{ref2020.1,ref2020.2} obtained the global classical solutions for the 2D and 3D compressible viscoelastic equations \eqref{1.1} via the vector field method and Green's function.
Later, Hu, Meng, and Zhang \cite{Hu-Meng-Zhang2025} extended the isentropic polytropic case $P(\rho)=A\rho^\ga$ ($A>0$, $\ga>1$) considered in \cite{ref2020.2} to a general class of pressure laws that need not be monotonically increasing.
Moreover, the limiting behavior of classical solutions as the shear viscosity tends to zero ($\mu\to0$) and the bulk viscosity tends to infinity ($\la\to\infty$) was studied by Cui and Hu \cite{Cui-Hu2022,Cui-Hu2023}.
In the aforementioned works, the structural assumptions
    \begin{equation}
		\label{1.4-1110}
		\begin{cases}
            \ \rho_0\det\mathbb{F}_0=1,\\
            \ \diver (\rho_0\mathbb{F}_0^{\top})=0,\\
			\ \mathbb{F}_{0}^{lk}\na_l\mathbb{F}_{0}^{ij}
            =\mathbb{F}_{0}^{lj}\na_l\mathbb{F}_{0}^{ik},
		\end{cases}
	\end{equation}
which are preserved for all time (cf. \cite{Qian-Zhang2010}), are essential for deriving the dissipation estimates for the density and the deformation gradient.
We note that by treating the elastic term in momentum equation as a ``linear term'', Zhu \cite{Zhu2022} showed the global strong solutions near an equilibrium state to the compressible viscoelastic system \eqref{1.1} in $\mathbb{R}^3$ without requiring the three structural assumptions in \eqref{1.4-1110}, although the $H^{-1}$ conditions on the initial data are needed.
For the multidimensional Cauchy problem, Pan, Xu, and Zhu \cite{Pan-Xu-Zhu2022} also established the global well-posedness without any additional structural assumptions in critical Besov spaces.
Later, Liu et al. \cite{Liu-Meng-Wu-Zhang2023} improved the result in \cite{Pan-Xu-Zhu2022} by relaxing the assumption of the monotonically increasing pressure law, and derived the optimal decay rates of the solutions.
Recently, Huang, Liu, and Zhu \cite{Huang-Liu-Zhu2026} used the spectral analysis technique to obtain an enhanced time-decay rate for the velocity under certain $L^1$ conditions on the initial data, in contrast to the $H^{-1}$ conditions imposed in \cite{Zhu2022}.
Thanks to this enhanced decay rate, they not only established the global small strong solutions without structural assumptions, but also obtained the uniform bounds for both the density and the deformation gradient.

As for the initial-boundary value problem of the compressible viscoelastic system \eqref{1.1}, we refer to \cite{Qian2011,Chen-Wu2018,Shen-Wang2026-1} for the existence and uniqueness of the global strong solution under the condition that the initial data are close to a constant equilibrium state.
Gu, Wang, and Xie \cite{Gu-Wang-Xie2024} considered the inviscid limit of solutions to the half-space problem, where both the no-slip and Navier-slip boundary conditions on velocity are addressed; see also \cite{Wang-Xie2023} for a different approach.
Moreover, the vanishing viscosity limit for the free-boundary problem with surface tension was addressed by Gu and Mei \cite{Gu-Mei2023}.
For the 3D free boundary problem for both the incompressible and compressible viscoelastic equations in an infinite strip without surface tension, Huang, Yao, and You \cite{Huang-Yao-You2025} established the global well-posedness provided the initial data are close to the equilibrium state.
Recently, Zhao and Zou \cite{Zhao-Zou2026} proved the global existence of strong solutions in 3D bounded domains for some classes of large initial data, provided the elastic coefficient is sufficiently large relative to the initial perturbation.
For further topics related to the compressible viscoelastic equations and closely related models, the reader is referred to \cite{Lin-Liu-Zhang2005,Lei-Liu-Zhou2008,Lin-Zhang2008,Hu-Lin2016,Hu2018,
Wu-Wang2023,Fu-Huang-Jiang2025,Hu-Tu-Wen2025,Ishigaki-Kobayashi2026} and the references cited therein.

However, to the best of our knowledge, the global well-posedness of the compressible viscoelastic equations \eqref{1.1} with large initial data still remains open (see \cite{Hu-Lin-Liu2018}).
A deep understanding of the mechanism behind the formation of singularities is therefore needed.
Recently, Wang and Yang \cite{Wang-Yang2026} studied the blow-up criteria of strong solutions to the Dirichlet and Cauchy problems for system \eqref{1.1} in $\mathbb{R}^n$ ($n=2,3$).
More precisely, let $\widetilde{\Omega}$ be either the whole space $\mathbb{R}^n$ or a bounded smooth domain in $\mathbb{R}^n$, and $0<T^*<\infty$ be the maximum time of existence of strong solutions.
It is shown in \cite{Wang-Yang2026} that
    \begin{equation}
		\label{1.9-1}
		\begin{cases}
			\ \lim\limits_{T\to T^*}
        \|(\rho,\mathbb{F})\|_{L^\infty\left(0,T;L^\infty\left(\widetilde{\Omega}\right)\right)}
        =\infty,&n=2,\\
            \ \lim\limits_{T\to T^*}\left(
        \|(\rho,\mathbb{F})\|_{L^\infty\left(0,T;L^\infty\left(\widetilde{\Omega}\right)\right)}
        +\left\|\rho^{\frac{1}{2}}U\right\|_{L^{s}\left(0,T;L^{r}\left(\widetilde{\Omega}\right)\right)}
        \right)=\infty,&n=3,
		\end{cases}
	\end{equation}
where $r$ and $s$ satisfy
    \begin{equation*}
        \frac{2}{s}+\frac{3}{r}\leq1,\quad
        2\leq s\leq \infty,\quad 3< r\leq \infty.
	\end{equation*}
The criterion \eqref{1.9-1} reveals that the strong solution to the 2D compressible viscoelastic system \eqref{1.1} exists globally if the density and the deformation gradient are bounded from above; the same conclusion holds for the 3D case, provided that the velocity remains bounded in certain Serrin-type norms.
Therefore, how to derive the upper bounds for the density and the deformation gradient is the key issue in proving the global-in-time existence of strong (or classical) solutions.

Indeed, if the elastic effect is ignored, system \eqref{1.1} reduces to the well-known isentropic compressible Navier-Stokes equations
    \begin{equation}
		\label{1.1-1019}
		\begin{cases}
			\ \rho_t+\diver(\rho U)=0,\\
            \ (\rho U)_t+\diver(\rho U\otimes U)+\nabla P(\rho)=\mu\Delta U+(\mu+\la)\na\diver U.
		\end{cases}
	\end{equation}
There is a huge amount of literature on the local and global existence of solutions to system \eqref{1.1-1019}.
For the local existence and uniqueness of strong and classical solutions, we refer the reader to \cite{Nash1962,Itaya1971,Choe-Kim2003,Cho-Choe-Kim2004,Li-Liang2014,Li-Zheng2023} and the references therein.
The global existence of classical solutions to the full compressible Navier-Stokes equations in $\mathbb{R}^3$ near a non-vacuum equilibrium was first proved by Matsumura and Nishida \cite{Matsumura-Nishida1980}.
For the multidimensional Cauchy problem of system \eqref{1.1-1019}, Danchin \cite{Danchin2000} obtained the global strong solutions near a stable equilibrium in the $L^2$-based Besov spaces.
Later, the authors of \cite{Charve-Danchin2010,Chen-Miao-Zhang2010} extended Danchin's work \cite{Danchin2000} to the critical $L^p$ framework, where the initial velocity may be highly oscillating; see also \cite{Wang-Wang-Zhang2014}.
In the presence of vacuum in the initial density, Huang, Li, and Xin \cite{Huang-Li-Xin2012} proved the global well-posedness of classical solutions to the 3D Cauchy problem, for the initial data of small energy but with possibly large oscillations.
Later, Li and Xin \cite{Li-Xin2019} established the global existence and large-time behavior of strong and classical solutions in $\mathbb{R}^2$ with vacuum as the far-field density.
In addition, they derived new decay rates for the 3D classical solutions under weaker assumptions on the initial data than those imposed in \cite{Huang-Li-Xin2012}.
Regarding existence results for large initial data, a major breakthrough \cite{Lions1998} is due to Lions, who proved the global existence of weak solutions to the compressible Navier-Stokes system for isentropic polytropic flows under the assumptions that the initial energy is finite and the adiabatic exponent $\ga\geq\frac{3n}{n+2}$ ($n=2,3$).
Later, Feireisl, Novotn\'{y}, and Petzeltov\'{a} \cite{F-N-P2001} relaxed the condition to
$\ga>\frac{3}{2}$ in dimension three.
In addition, Jiang and Zhang generalized the result of Lions \cite{Lions1998} to $\ga>1$ for both spherically symmetric solutions (see \cite{Jiang-Zhang2001}) and axisymmetric solutions (see \cite{Jiang-Zhang2003}).
Recently, Bresch and Jabin \cite{Bresch-Jabin2018} extended the results of \cite{Lions1998,F-N-P2001} to the case of thermodynamically unstable pressure laws and an anisotropic viscous stress tensor.
However, the uniqueness and regularity of these Leray-Hopf type weak solutions are still unclear; see \cite{Li-Qu-Zeng-Zhang2026} for recent progress on the non-uniqueness problem for the hypo-viscous compressible Navier-Stokes equations.
Moreover, as far as we know, apart from certain symmetric settings, there are relatively few results on the global well-posedness of strong or classical solutions to the equations \eqref{1.1-1019} (with constant viscosity) for large initial data.
In particular, for the spherically symmetric compressible Navier-Stokes system in a bounded or unbounded annulus of $\mathbb{R}^n$ ($n\geq2$), Choe and Kim \cite{Choe-Kim2005} proved the global existence of weak and strong solutions with large initial data and vacuum.
Later, Ding et al. \cite{Ding-Wen-Yao-Zhu2012} established global classical solutions by some new mathematical techniques and energy estimates, thereby improving upon the regularity of the solutions obtained in \cite{Choe-Kim2005}.
It is worth pointing out that Merle et al. \cite{M-R-R-S2022} proved that smooth spherically symmetric solutions to the compressible Navier-Stokes system in $\mathbb{R}^3$ that decay at infinity can develop finite-time singularities.
Consequently, one may only expect the corresponding results for annular domains, as given in \cite{Choe-Kim2005,Ding-Wen-Yao-Zhu2012}.

In this paper, we study the global-in-time existence of classical solutions to the compressible viscoelastic equations \eqref{1.1} with large initial data.
It follows from the blow-up criteria \eqref{1.9-1} that the key point is to establish the upper bounds for the density and the deformation gradient.
Indeed, the continuity equation $\eqref{1.1-1019}_1$ can be rewritten as follows:
    \begin{equation}
		\label{1.1-1019-1}
		\rho_t+U\cdot\na\rho=-\rho\diver U.
	\end{equation}
Observe that the transport structure of the equation $\eqref{1.1}_3$ for the deformation gradient is analogous to that of \eqref{1.1-1019-1} for the density.
Therefore, a natural attempt would be to adapt the method for bounding the density from above to obtain an upper bound estimate for the deformation gradient.
However, this attempt encounters substantial difficulties, since the density and the deformation gradient differ fundamentally in both dimension and sign.
Roughly speaking, the density is a non-negative scalar-valued function, while the deformation gradient is a matrix-valued function with a positive determinant.
These differences give rise to certain strategies that are useful for establishing an upper bound for the density, yet are difficult to employ for bounding the deformation gradient.
For example, the equation \eqref{1.1-1019-1} can be further rewritten as follows (under appropriate assumptions):
    \begin{equation}
		\label{1.1-1019-2}
        (\ln\rho)_t+U\cdot\na(\ln\rho)
        =-\diver U.
	\end{equation}
By combining the above equation with the term $\na\diver U$ in the momentum equation $\eqref{1.1-1019}_2$ and exploiting the effective viscous flux and the vorticity, one may bound the density from above; see \cite{Hoff1995,VK1995,Jiu-Wang-Xin2014,Huang-Li2022,Fan-Li-Li2022} and the references cited therein.
Note that $\ln\rho$ being bounded implies that $\rho$ is bounded.
Turning to the deformation gradient, one can deduce from the transport equation $\eqref{1.1}_3$ that
    \begin{equation*}
        [\ln(|\mathbb{F}|)]_t+U\cdot\na[\ln(|\mathbb{F}|)]
        =\frac{(\na U\mathbb{F}):\mathbb{F}}{|\mathbb{F}|^2}.
	\end{equation*}
Nevertheless, the term $\frac{(\na U\mathbb{F}):\mathbb{F}}{|\mathbb{F}|^2}$ on the right-hand side of the above equation, unlike the term $-\diver U$ in \eqref{1.1-1019-2}, has no direct relation to the terms in the momentum equation $\eqref{1.1}_2$.
Moreover, the equation $\eqref{1.1}_3$ also yields that
    \begin{equation*}
        [\ln(\det\mathbb{F})]_t+U\cdot\na[\ln(\det\mathbb{F})]
        =\diver U.
	\end{equation*}
In fact, assuming that $\la_1,\dots,\la_n\geq0$ are the eigenvalues of the real symmetric matrix $\mathbb{F}\mathbb{F}^\top$, we have
    \begin{equation*}
		(\det\mathbb{F})^2
        =\det(\mathbb{F}\mathbb{F}^\top)
        =\prod_{i=1}^n \la_i
        \leq \Bigg(\frac{1}{n}\sum_{i=1}^n \la_i\Bigg)^n
        =\left(\frac{\operatorname{tr}(\mathbb{F}\mathbb{F}^\top)}{n}\right)^n
        =\left(\frac{|\mathbb{F}|^2}{n}\right)^n,
	\end{equation*}
i.e.,
    \begin{equation*}
		\det\mathbb{F}\leq n^{-\frac{n}{2}}|\mathbb{F}|^n.
	\end{equation*}
Conversely, it seems difficult to bound $\mathbb{F}$ from above by means of the boundedness of $\ln(\det\mathbb{F})$ (or $\det\mathbb{F}$).
Therefore, the method for establishing the upper bound on the density (cf., e.g., \cite{Hoff1995,VK1995,Jiu-Wang-Xin2014,Huang-Li2022,Fan-Li-Li2022} for the compressible Navier-Stokes equations) is difficult to use directly for deriving an upper bound on the deformation gradient.
To simplify the problem, a natural idea is to perform a ``dimension reduction'' of the deformation gradient, reducing it from a matrix-valued function to one with fewer independent components or even a scalar quantity.
To this end, we consider the spherically symmetric flow of compressible viscoelastic fluids in the present paper.

Before stating our main results, we give some notations that will be used throughout this paper.

\medskip

\textbf{Notations}.
Let $n=2,3$, and $0<a,b<\infty$.
The symbol $\mathbb{I}_n$ is the $n\times n$ identity matrix.
Denote $\Omega=\{x\in\mathbb{R}^n \mid a<|x|<b\}$ and $I=(a,b)$.
In what follows, we let the domain $D$ be either $\Omega$ or $I$.
For $1\leq p\leq\infty$ and $k\in\mathbb{N}$, we denote by $L^p(D)$ and $W^{k,p}(D)$ the usual Lebesgue and Sobolev spaces on $D$, equipped with the norms $\|\cdot\|_{L^p(D)}$ and $\|\cdot\|_{W^{k,p}(D)}$, respectively.
When $p=2$, we simply write $H^k(D)=W^{k,2}(D)$ with the norm $\|\cdot\|_{H^{k}(D)}$.
Moreover, the spaces involving time $L^p(0,T;Z)$ ($1\leq p\leq\infty$) consist of all measurable functions $h: [0,T]\to Z$ with $\|h\|_{L^{p}(0, T;Z)}\triangleq \left(\int_0^T\|h(t)\|^{p}_{Z} dt\right)^{\frac{1}{p}}<\infty$ for $1\leq p<\infty$ and $\|h\|_{L^{\infty}(0, T;Z)}\triangleq \underset{0\leq t\leq T}{\operatorname{ess} \sup}\, \|h(t)\|_{Z}<\infty$.
For $k\in\mathbb{N}$ and $0<\eta\leq1$, let $C^{k,\eta}(\bar{D})$ be the standard H\"{o}lder space equipped with the norm $\|\cdot\|_{C^{k,\eta}(\bar{D})}$.
The space $C(\bar{D})$ comprises all continuous functions $h: \bar{D}\to \mathbb{R}$ with $\|h\|_{C(\bar{D})}\triangleq\underset{\bar{D}}{\max}\, |h(\cdot)|<\infty$.
We use $C([0,T];Z)$ to represent the space of all continuous functions $h: [0,T]\to Z$ with $\|h\|_{C([0,T];Z)}\triangleq\underset{0\leq t\leq T}{\max}\, \|h(t)\|_{Z}<\infty$.
Besides, we simply write $C(\bar{D}\times[0,T])=C([0,T];C(\bar{D}))$.

\medskip

Define the potential energy $G(\rho)$ as follows:
    \begin{equation}
        \label{1.6}
        G(\rho)\triangleq
        \rho\int_{\hat{\rho}}^{\rho}\frac{P(s)-P(\hat{\rho})}{s^2}\,ds,\quad
        \hat{\rho}>0.
	\end{equation}
The present paper is concerned with system \eqref{1.1} under a general class of pressure laws:
for some constants $\tilde{\rho}, \tilde{c}>0$,
    \begin{equation}
		\label{1.7}
        \begin{cases}
            \ P(\cdot)\in C^1([0,\infty))\cap C^2((0,\infty)),\\
            \ P(\rho),\ G(\rho)\geq0,\quad \forall\, \rho\geq0,\\
            \ P(\rho)\leq \tilde{c} G(\rho),\quad \forall\, \rho\geq\tilde{\rho}.
        \end{cases}
	\end{equation}

Our main result on the global well-posedness of classical solutions to the initial-boundary value problem \eqref{1.1}--\eqref{1.2-1} can be stated as follows.
\begin{Theorem}
	\label{th1.1}
Let $n=2$ or $3$, $0<a,b,\al,\be<\infty$ be some given constants, and $\Omega=\{x\in\mathbb{R}^n \mid a<|x|<b\}$ be a bounded annular domain.
Assume that the pressure law \eqref{1.7} holds, and the initial data $(\rho_0,U_0,\mathbb{F}_0)(x)$ satisfy
    \begin{equation}
        \label{th1.1-1}
        (\rho_0,U_0,\mathbb{F}_0)\in H^2(\Omega),\quad
        U_0|_{\pa\Omega}=0,\quad
        \rho_0\det\mathbb{F}_0=1\ \text{in}\ \Omega,
	\end{equation}
and take the spherically symmetric form
    \begin{equation}
        \label{th1.1-2}
        \rho_0(x)=\rho_0(|x|),\quad
        U_0(x)=u_0(|x|)\frac{x}{|x|},\quad
        \mathbb{F}_0(x)=f_0(|x|)\frac{x\otimes x}{|x|^2}+g_0(|x|)\mathbb{I}_n
	\end{equation}
with
    \begin{equation}
        \label{th1.1-3}
        \al\leq\rho_0(|x|),g_0(|x|)\leq \be
        \quad \text{for}\ x\in\Omega.
	\end{equation}
Then there exists a unique global classical solution $(\rho,U,\mathbb{F})(x,t)$ to the initial-boundary value problem \eqref{1.1}--\eqref{1.2-1} such that for any $T>0$,
    \begin{equation}
		\label{th1.1-4}
        \begin{cases}
        \ (\rho,\ \mathbb{F})\in C([0,T];H^2(\Omega)),\quad
        (\rho_t,\ \mathbb{F}_t)\in C([0,T];H^1(\Omega)),\\
        \ \left(t^{\frac{1}{2}}\rho_{tt},\ t^{\frac{1}{2}}\mathbb{F}_{tt}\right)
        \in L^\infty(0,T; L^2(\Omega)),\quad
        \left(\rho_{tt},\ \mathbb{F}_{tt}\right)\in L^2(0,T; L^2(\Omega)),\\
        \ U\in C([0,T];H^2(\Omega))\cap L^2(0,T;H^3(\Omega)),\\
        \ \rho^{\frac{1}{2}}U_t\in L^\infty(0,T;L^2(\Omega)),\quad
        U_t\in L^2(0,T;H^1(\Omega)),\\
        \ \left(t^{\frac{1}{2}}\na U_t,\ t^{\frac{1}{2}}\na^3 U,\ t\rho^{\frac{1}{2}}U_{tt},\ t\na^2 U_t\right)
        \in L^\infty(0,T;L^2(\Omega)),\\
        \ \left(t^{\frac{1}{2}}\rho^{\frac{1}{2}}U_{tt},\ t^{\frac{1}{2}}\na^2 U_t,\ t\na U_{tt}\right)
        \in L^2(0,T;L^2(\Omega)).
        \end{cases}
	\end{equation}
Moreover, for any $T>0$, the solution $(\rho,U,\mathbb{F})(x,t)$ is also a spherically symmetric one taking the form
    \begin{equation}
        \label{th1.1-5}
        \rho(x,t)=\rho(|x|,t),\quad
        U(x,t)=u(|x|,t)\frac{x}{|x|},\quad
        \mathbb{F}(x,t)=f(|x|,t)\frac{x\otimes x}{|x|^2}+g(|x|,t)\mathbb{I}_n
	\end{equation}
with
    \begin{equation}
        \label{th1.1-6}
        c_0\leq\rho(|x|,t),g(|x|,t)\leq C_0
        \quad \text{for}\ (x,t)\in\Omega\times[0,T],
	\end{equation}
where $c_0$ and $C_0$ are some positive constants depending only on $T$, $n$, $a$, $b$, $\al$, $\be$, $\mu$, $\la$, $\hat{\rho}$, $\tilde{\rho}$, $\tilde{c}$, $P$, and the initial data.
\end{Theorem}

A few remarks on Theorem \ref{th1.1} are in order.
\begin{Remark}
Note that we impose no smallness assumption on the initial data $(\rho_0,U_0,\mathbb{F}_0)(x)$; see \eqref{th1.1-1}--\eqref{th1.1-3}.
Moreover, the solution $(\rho,U,\mathbb{F})(x,t)$ obtained in Theorem \ref{th1.1} is indeed a classical one to the problem \eqref{1.1}--\eqref{1.2-1} in $\Omega\times(0,\infty)$; see \eqref{5.6-1} and \eqref{5.6-2}.
As far as we know, this is the first result on the global existence of classical solutions to the 2D and 3D compressible viscoelastic equations \eqref{1.1} without restrictions on the size of the initial data.
\end{Remark}

\begin{Remark}
We point out that the ``initial state'' assumption $\rho_0\det\mathbb{F}_0=1$ is crucial for establishing the pointwise bounds of the density and the deformation gradient; see Lemma \ref{le3.3} and Corollary \ref{coro3.1}.
Indeed, our analysis does not require the ``$\diver$-$\cur$'' conditions in $\eqref{1.4-1110}_2$--$\eqref{1.4-1110}_3$.
\end{Remark}

\begin{Remark}
The pressure law \eqref{1.7} is free from monotonicity constraints, thereby generalizing the (isentropic) polytropic gas equations of state (or the $\ga$-law):
    \begin{equation*}
        P(\rho)=A\rho^{\ga},\quad
        A>0,\ \ga>1.
	\end{equation*}
In fact, one can take the (approximate) pressure law of certain nuclear fluids (cf. \cite{Feireisl2004,Bresch-Jabin2018}):
    \begin{equation}
        \label{1.23-1020}
        P(\rho)=c_1\rho^3-c_2\rho^2+c_3\rho^{\frac{7}{4}}
	\end{equation}
for some constants $c_i$ ($i=1,2,3$).
We note, in particular, that the pressure function $P(\rho)$ is not monotonic on $[0,\infty)$ and satisfies \eqref{1.7} in the following examples:
    \begin{align*}
        (i)\quad&(c_1,c_2,c_3)=\left(\frac{1}{10000},6,\frac{360}{7}\right)\ in\ \eqref{1.23-1020}
        \quad and\quad
        \hat{\rho}=1\ in\ \eqref{1.6};\\
        (ii)\quad&(c_1,c_2,c_3)=(1,15,16)\ in\ \eqref{1.23-1020}
        \quad and\quad
        \hat{\rho}=\frac{1}{2}\ in\ \eqref{1.6}.
	\end{align*}
\end{Remark}

\begin{Remark}\label{re1.3}
If the deformation gradient $\mathbb{F}$ is neglected, then, by employing the arguments similar to those in the proof of Theorem \ref{th1.1}, we obtain the global large classical solution to the spherically symmetric compressible Navier-Stokes equations without vacuum in a bounded annular domain of $\mathbb{R}^n$ ($n=2,3$).
In our analysis, the positive lower bound of the density is required to establish the upper bound of the deformation gradient (see Corollary \ref{coro3.1}); consequently, the vacuum case is not considered in this paper.
Indeed, we extend the corresponding non-vacuum result in \cite[Theorem 1.1]{Ding-Wen-Yao-Zhu2012} by relaxing the regularity of the initial velocity $U_0$ and allowing more general pressure laws \eqref{1.7}.
\end{Remark}

\begin{Remark}
Theorem \ref{th1.1} shows that the classical solutions to the spherically symmetric compressible viscoelastic equations \eqref{1.1} in a bounded annular domain do not blow up in finite time.
In addition, by suitably modifying the proof of Theorem \ref{th1.1} (cf., e.g., \cite{Guo-Wang-Wang2018,Chen-Huang-Zhu2024}), one may obtain the global spherically symmetric classical solutions to system \eqref{1.1} in the exterior domain of a ball (i.e., $b=\infty$).
However, Merle et al. \cite{M-R-R-S2022} proved that, for the 3D compressible Navier-Stokes equations in the whole space, smooth spherically symmetric solutions  that decay at infinity can form singularities in finite time.
Therefore, it is worth investigating further whether smooth solutions to the compressible viscoelastic system \eqref{1.1} with large initial data can develop finite-time singularities in the whole space or in a solid ball.
\end{Remark}

The main contribution in this paper is that we prove the global-in-time existence of classical solutions for the two- and three-dimensional compressible viscoelastic equations \eqref{1.1} with large, spherically symmetric initial data and general pressure laws.
We then make some comments on the analysis in this paper.

We first show in Lemma \ref{le2.1} that, for spherically symmetric compressible viscoelastic flows, the density $\rho(x,t)$, velocity $U(x,t)$, and deformation gradient $\mathbb{F}(x,t)$ are isotropic functions (cf. \cite{Wang1969}) satisfying \eqref{2.1.3} and hence have the following form
    \begin{equation}
        \label{1.13}
        \rho(x,t)=\rho(|x|,t),\quad
        U(x,t)=u(|x|,t)\frac{x}{|x|},\quad
        \mathbb{F}(x,t)=f(|x|,t)\frac{x\otimes x}{|x|^2}+g(|x|,t)\mathbb{I}_n.
	\end{equation}
In particular, the deformation gradient $\mathbb{F}$ depends only on two scalar functions $f$ and $g$, which realizes the ``dimension reduction'' anticipated.
This form is also consistent with the definition of the deformation gradient under spherically symmetric assumptions; see Remark \ref{re2.1}.
Substituting \eqref{1.13} into \eqref{1.1} yields a new system \eqref{1.12} in spherical coordinates with unknowns $(\rho,u,f,g)$.
Furthermore, by introducing the new variable $H=f+g$ in place of $f$, we find that $H$ and $g$ decouple.
We therefore analyze system \eqref{2.9} in terms of $(\rho,u,H,g)$, that is,
    \begin{equation}
		\label{2.9-1021}
            \begin{cases}
            \ \rho_t+(\rho u)_r+\frac{m\rho u}{r}=0,\\
            \ (\rho u)_t+(\rho u^2)_r+\frac{m\rho u^2}{r}+P(\rho)_r
            =\nu(u _r+\frac{mu}{r})_r
            +(\rho H^2)_r+\frac{m\rho H^2}{r}-\frac{m\rho g^2}{r},\\
            \ H_t+uH_r-u_rH=0,\\
            \ g_t+ug_r-\frac{u}{r}g=0,
            \end{cases}
	\end{equation}
where $r=|x|$, $m=n-1$, and $\nu=2\mu+\la$.

To obtain the global classical solution of system \eqref{2.9-1021}, we shall establish some uniform a priori estimates for $(\rho,u,H,g)(r,t)$ in suitable norms.
The key issue is to derive the pointwise bounds for the density and the deformation gradient.
First, a simple but important observation is that the transport structure of the equation $\eqref{2.9-1021}_4$
allows us to obtain the upper and lower bounds of $g$ via the basic energy estimate \eqref{3.1-1} and the inequality \eqref{2.3-2}; see Lemma \ref{le3.2} for the details.
Next, we are devoted to establishing the pointwise bound for the density $\rho$.
Motivated by the ideas in \cite{Hoff-Jenssen2004} for the full compressible Navier-Stokes equations, we define some well-chosen functionals, including $\Phi$ in \eqref{3.3-5}.
By means of the basic energy estimate, we first obtain a uniform bound for $|\Phi|$ (see \eqref{3.3-18}).
Then, we introduce an auxiliary function $\Gamma(\Phi)=\exp\left\{\frac{\Phi}{\nu}\right\}$ satisfying
    \begin{equation}
        \label{1.15-1025-1}
        C^{-1}\leq \Gamma(\Phi)\leq C,
	\end{equation}
and compute the material derivative of $\rho\Gamma(\Phi)$ (see \eqref{3.3-19-1009-1215}) as follows:
    \begin{equation}
        \label{1.15-1025}
        \frac{D}{Dt}(\rho\Gamma(\Phi))
        =\frac{1}{\nu}\left(-P(\rho)+\rho H^2-\mathcal{R}\right)\rho\Gamma(\Phi),
	\end{equation}
where $\frac{D}{Dt}=\frac{\pa}{\pa t}+u\frac{\pa}{\pa r}$ and $|\mathcal{R}|$ is bounded (see \eqref{3.3-15}).
For the compressible Navier-Stokes system \eqref{1.1-1019}, the equation \eqref{1.15-1025} is reduced to
    \begin{equation*}
        \frac{D}{Dt}(\rho\Gamma(\Phi))
        =-\frac{1}{\nu}\left(P(\rho)
        +\int_a^r\frac{m(\rho u^2)(s,t)}{s}\,ds\right)\rho\Gamma(\Phi)
        \leq0,
	\end{equation*}
which directly implies the upper bound of $\rho$ due to \eqref{1.15-1025-1}; see \cite{Guo-Wang-Wang2018} for instance.
As for the compressible viscoelastic equations \eqref{1.1}, however, the inclusion of the elastic effect leads to a nontrivial term
    \begin{equation}
		\label{1.15-1215}
        \frac{1}{\nu}\rho H^2\rho\Gamma(\Phi)
	\end{equation}
on the right-hand side of \eqref{1.15-1025}.
Since we have not yet established the upper bounds on $\rho$ and $H$, it seems difficult to control the term \eqref{1.15-1215}.
Fortunately, by exploiting the intrinsic structure of system \eqref{2.9-1021}, we derive the following time-invariant identity (see Lemma \ref{le2.2}):
    \begin{equation}
		\label{2.10-1026}
        \rho Hg^m=1,
	\end{equation}
which enables us to overcome this difficulty.
By substituting the identity \eqref{2.10-1026} into  the equation \eqref{1.15-1025} and using the lower bound of $g$, we can obtain
    \begin{equation*}
        \frac{D}{Dt}(\rho\Gamma(\Phi))
        =\frac{1}{\nu}\left(-P(\rho)+\rho^{-1} g^{-2m}-\mathcal{R}\right)\rho\Gamma(\Phi)
        \leq C(\Gamma(\Phi)+\rho\Gamma(\Phi)),
	\end{equation*}
which combined with Gronwall's inequality and \eqref{1.15-1025-1} yields the upper bound of $\rho$.
Subsequently, we compute the material derivative of $\frac{1}{\rho\Gamma(\Phi)}$ (see \eqref{3.3-23}) as follows:
    \begin{equation*}
        \frac{D}{Dt}\left(\frac{1}{\rho\Gamma(\Phi)}\right)
        =\frac{P(\rho)-\rho H^2+\mathcal{R}}{\nu\rho\Gamma(\Phi)}
        \leq \frac{C}{\rho\Gamma(\Phi)},
	\end{equation*}
which gives the lower bound of $\rho$ after using Gronwall's inequality and \eqref{1.15-1025-1}.
Furthermore, the pointwise bound for $H$ follows from the identity \eqref{2.10-1026} and the upper and lower bounds of $g$ and $\rho$.

We then establish higher-order energy estimates on the solution $(\rho,u,H,g)(r,t)$.
Indeed, the coupling between the velocity field and the deformation gradient poses difficulties in improving the regularity of the velocity.
To handle the strong nonlinearities of the convection and elastic terms in the momentum equation, we exploit the effective viscous flux
    \begin{equation*}
        \mathcal{G}
        =\nu \left(u_r+\frac{mu}{r}\right)-P(\rho)+\rho H^2
	\end{equation*}
and some useful Sobolev inequalities \eqref{2.3-1}--\eqref{2.3-2}.
Moreover, in order to obtain a classical solution under the initial conditions \eqref{th2.1-1}--\eqref{th2.1-2}, we need to establish some time-weighted estimates (see Lemmas \ref{le4.5} and \ref{le4.6}) to further improve the regularity of the velocity.
More details can be found in Section \ref{sec4}.
Combining the global a priori estimates on the solution $(\rho,u,H,g)(r,t)$ with the local well-posedness result in Lemma \ref{le2.0-1}, we obtain the global classical solution to the problem \eqref{2.9}--\eqref{2.9-1} (see Theorem \ref{th2.1}).
Finally, we show that the global well-posedness of the initial-boundary value problem \eqref{1.1}--\eqref{1.2-1} in Theorem \ref{th1.1} can be derived by means of Theorem \ref{th2.1} and the spherically symmetric properties in Lemma \ref{le2.1}.

The outline of this paper is as follows.
In Section \ref{sec2}, we first study the spherically symmetric properties of the compressible viscoelastic flows in Theorem \ref{th1.1}.
Based on the spherically symmetric structure of the solution $(\rho,U,\mathbb{F})(x,t)$, we reformulate the initial-boundary value problem \eqref{1.1}--\eqref{1.2-1} (for $(\rho,U,\mathbb{F})(x,t)$) in spherical coordinates, and state the global well-posedness of the reformulated problem \eqref{2.9}--\eqref{2.9-1} (for $(\rho,u,H,g)(r,t)$) in Theorem \ref{th2.1}.
Moreover, we give some auxiliary lemmas that will be used in the later analysis.
Section \ref{sec3} is devoted to establishing the pointwise bounds of the density and the deformation gradient; more precisely, we show the upper and lower bounds of $(\rho,H,g)(r,t)$.
Then the higher-order energy estimates of the solution $(\rho,u,H,g)(r,t)$ are obtained in Section \ref{sec4}.
In Section \ref{sec5}, we prove Theorem \ref{th2.1} by combining Lemma \ref{le2.0-1} with the a priori estimates obtained above, and then derive Theorem \ref{th1.1} from Theorem \ref{th2.1} and Lemma \ref{le2.1}.

\section{Preliminaries}\label{sec2}
\subsection{Spherically symmetric properties in Theorem \ref{th1.1}}\

First, the local-in-time well-posedness of the problem \eqref{1.1}--\eqref{1.2-1} with general initial data can be stated as follows.
\begin{Lemma}
	\label{le2.0}
Let $n=2$ or $3$, and $\Omega=\{x\in\mathbb{R}^n \mid a<|x|<b\}$ with some $0<a,b<\infty$.
Assume that the pressure law \eqref{1.7} holds, and the initial data $(\rho_0,U_0,\mathbb{F}_0)(x)$ satisfy \eqref{th1.1-1}.
Then, there exists a positive time $T_*>0$ such that the initial-boundary value problem \eqref{1.1}--\eqref{1.2-1} admits a unique solution $(\rho,U,\mathbb{F})(x,t)$ in $\Omega\times(0,T_*]$ satisfying \eqref{th1.1-4} with $T$ replaced by $T_*$.
\end{Lemma}

\begin{proof}
Lemma \ref{le2.0} can be proved by combining the arguments analogous to those in \cite{Kagei-Kawashima2006} with certain time-weighted estimates for the solutions.
Further details are given in Appendix \ref{appendix}.
\end{proof}

Next, we show the properties of spherically symmetric compressible viscoelastic flows.
\begin{Lemma}
	\label{le2.1}
Under the conditions of Lemma \ref{le2.0}, if the initial data $(\rho_0,U_0,\mathbb{F}_0)$ are spherically symmetric in the sense of \eqref{th1.1-2}:
    \begin{equation}
        \label{1.3}
        \rho_0(x)=\rho_0(|x|),\quad
        U_0(x)=u_0(|x|)\frac{x}{|x|},\quad
        \mathbb{F}_0(x)=f_0(|x|)\frac{x\otimes x}{|x|^2}+g_0(|x|)\mathbb{I}_n,
	\end{equation}
then the classical solution $(\rho,U,\mathbb{F})$ to the problem \eqref{1.1}--\eqref{1.2-1} is also a spherically symmetric one taking the form \eqref{th1.1-5}:
    \begin{equation}
        \label{2.1.1}
        \rho(x,t)=\rho(|x|,t),\quad
        U(x,t)=u(|x|,t)\frac{x}{|x|},\quad
        \mathbb{F}(x,t)=f(|x|,t)\frac{x\otimes x}{|x|^2}+g(|x|,t)\mathbb{I}_n.
	\end{equation}
\end{Lemma}

\begin{proof}
Let $\mathbb{H}=(\mathbb{H}^{kl})_{n\times n}$ be an $n\times n$ orthogonal real matrix.
It follows from \eqref{1.3} and $|\mathbb{H}x|=|x|$ that
    \begin{equation}
        \label{2.1.2}
        (\rho_0,u_0,f_0,g_0)(\mathbb{H}x)=(\rho_0,u_0,f_0,g_0)(x).
	\end{equation}
Assume that $(\rho,U,\mathbb{F})(x,t)$ is the solution of the system \eqref{1.1} obtained by Lemma \ref{le2.0}. We denote
    \begin{align*}
        &\widetilde{\rho}(x,t)=\rho(\mathbb{H}x,t),\nonumber\\
        &\widetilde{U}(x,t)=\mathbb{H}^\top U(\mathbb{H}x,t)
        =((\mathbb{H}^\top U)_1,\dots,(\mathbb{H}^\top U)_n)^\top,\nonumber\\
        &\widetilde{\mathbb{F}}(x,t)=\mathbb{H}^\top\mathbb{F}(\mathbb{H}x,t)\mathbb{H}
        =((\mathbb{H}^\top \mathbb{F}\mathbb{H})^{kl})_{n\times n},\nonumber
	\end{align*}
which combined with \eqref{2.1.2} and $\mathbb{H}^\top\mathbb{H}=\mathbb{I}_n$ gives
    \begin{equation*}
        \begin{cases}
			\ (\widetilde{\rho},\widetilde{U},\widetilde{\mathbb{F}})(x,0)
        =(\rho_0,U_0,\mathbb{F}_0)(x)
        &\text{for}\ x\in\Omega,\\
			\ \widetilde{U}(x,t)=0
        &\text{for}\ |x|=a\ \text{or}\ b,\ t\geq0.
		\end{cases}
	\end{equation*}
%
%

\textbf{Step 1:} $(\widetilde{\rho},\widetilde{U},\widetilde{\mathbb{F}})(x,t)$ is also a solution to the system \eqref{1.1}.
Let $\de^{ij}$ ($1\leq i,j\leq n$) be the Kronecker symbol satisfying
    \begin{equation*}
		\de^{ij}=
        \begin{cases}
			\ 1,&\text{if}\ i=j,\\
            \ 0,&\text{if}\ i\neq j.
		\end{cases}
	\end{equation*}
For two column vectors $x=(x_1,\dots,x_n)^\top$ and $\xi=(\xi_1,\dots,\xi_n)^\top$, we denote
    \begin{equation*}
		\xi=\mathbb{H}x\quad
        \text{with}\quad
        \xi_k=\mathbb{H}^{kl}x_l,\quad
        \frac{\pa\xi_k}{\pa x_i}=\mathbb{H}^{kl}\de^{li}=\mathbb{H}^{ki},\quad
        \mathbb{H}^{kj}\mathbb{H}^{lj}=\de^{kl},\quad
        \mathbb{H}^{jk'}\mathbb{H}^{jl'}=\de^{k'l'},
	\end{equation*}
where and hereafter the Einstein summation convention is used.
Then one has
    \begin{equation*}
        \widetilde{\rho}(x,t)=\rho(\xi,t),\quad
        \widetilde{U}(x,t)=\mathbb{H}^\top U(\xi,t),\quad
        \widetilde{\mathbb{F}}(x,t)=\mathbb{H}^\top\mathbb{F}(\xi,t)\mathbb{H}.
	\end{equation*}

\textbf{Step 1-1:} $(\widetilde{\rho},\widetilde{U},\widetilde{\mathbb{F}})$ satisfies $\eqref{1.1}_1$. Direct calculations give
    \begin{itemize}
        \item for $\widetilde{\rho}_t$,
        \begin{equation*}
		\widetilde{\rho}_t(x,t)=\rho_t(\xi,t);
	    \end{equation*}
        \item for $\diver(\widetilde{\rho}\widetilde{U})$,
        \begin{align*}
		\diver(\widetilde{\rho}\widetilde{U})
        &=\frac{\pa}{\pa x_j}(\rho(\mathbb{H}^\top U)_j)
        =\frac{\pa }{\pa \xi_k}(\rho\mathbb{H}^{lj}U_l)\frac{\pa \xi_k}{\pa x_j}\\
        &=\frac{\pa }{\pa \xi_k}(\rho U_l)\mathbb{H}^{lj}\mathbb{H}^{kj}
        =\frac{\pa }{\pa \xi_k}(\rho U_l)\de^{lk}\\
        &=\frac{\pa }{\pa \xi_l}(\rho U_l)
        =\diver(\rho U),
	    \end{align*}
    \end{itemize}
which, along with $\eqref{1.1}_1$, implies that $(\widetilde{\rho},\widetilde{U},\widetilde{\mathbb{F}})(x,t)$ indeed satisfies $\eqref{1.1}_1$.

\textbf{Step 1-2:} $(\widetilde{\rho},\widetilde{U},\widetilde{\mathbb{F}})$ satisfies $\eqref{1.1}_2$. Direct calculations give
    \begin{itemize}
        \item for $(\widetilde{\rho}\widetilde{U})_t$,
        \begin{equation*}
		(\widetilde{\rho}\widetilde{U})_t(x,t)
        =(\rho \mathbb{H}^\top U)_t(\xi,t)
        =\mathbb{H}^\top(\rho U)_t(\xi,t);
	    \end{equation*}
        \item for $\diver(\widetilde{\rho}\widetilde{U}\otimes\widetilde{U})$,
        \begin{align*}
		\diver(\widetilde{\rho}\widetilde{U}\otimes\widetilde{U})
        &=\frac{\pa}{\pa x_j}(\rho(\mathbb{H}^\top U)_i(\mathbb{H}^\top U)_j)
        =\frac{\pa}{\pa \xi_s}(\rho\mathbb{H}^{ki} U_k\mathbb{H}^{lj} U_l)\frac{\pa \xi_s}{\pa x_j}\\
        &=\frac{\pa}{\pa \xi_s}(\rho U_k U_l)
        \mathbb{H}^{ki}\mathbb{H}^{lj}\mathbb{H}^{sj}
        =\mathbb{H}^{ki}\frac{\pa}{\pa \xi_s}(\rho U_k U_l)\de^{ls}\\
        &=\mathbb{H}^{ki}\frac{\pa}{\pa \xi_l}(\rho U_k U_l)
        =\mathbb{H}^\top\diver(\rho U\otimes U);
	    \end{align*}
        \item for $\na P(\widetilde{\rho})$,
        \begin{equation*}
		\na P(\widetilde{\rho})
        =\frac{\pa P(\rho)}{\pa x_i}
        =\frac{\pa P(\rho)}{\pa \xi_k}\frac{\pa \xi_k}{\pa x_i}
        =\mathbb{H}^{ki}\frac{\pa P(\rho)}{\pa \xi_k}
        =\mathbb{H}^\top\na P(\rho);
	    \end{equation*}
        \item for $\De \widetilde{U}$,
        \begin{align*}
		\De \widetilde{U}
        &=\frac{\pa}{\pa x_j}\left(\frac{\pa}{\pa x_j}(\mathbb{H}^\top U)_i)\right)
        =\frac{\pa}{\pa \xi_s}\left(\frac{\pa}{\pa \xi_k}(\mathbb{H}^{li} U_l)\frac{\pa \xi_k}{\pa x_j}\right)\frac{\pa \xi_s}{\pa x_j}\\
        &=\frac{\pa}{\pa \xi_s}\left(\frac{\pa U_l}{\pa \xi_k}\right)\mathbb{H}^{li}\mathbb{H}^{kj}\mathbb{H}^{sj}
        =\mathbb{H}^{li}\frac{\pa}{\pa \xi_s}\left(\frac{\pa U_l}{\pa \xi_k}\right)\de^{ks}\\
        &=\mathbb{H}^{li}\frac{\pa}{\pa \xi_k}\left(\frac{\pa U_l}{\pa \xi_k}\right)
        =\mathbb{H}^\top\De U;
	    \end{align*}
        \item for $\na\diver \widetilde{U}$,
        \begin{align*}
		\na\diver \widetilde{U}
        &=\frac{\pa}{\pa x_i}\left(\frac{\pa}{\pa x_j}(\mathbb{H}^\top U)_j)\right)
        =\frac{\pa}{\pa \xi_s}\left(\frac{\pa}{\pa \xi_k}(\mathbb{H}^{lj} U_l)\frac{\pa \xi_k}{\pa x_j}\right)\frac{\pa \xi_s}{\pa x_i}\\
        &=\frac{\pa}{\pa \xi_s}\left(\frac{\pa U_l}{\pa \xi_k}\right)\mathbb{H}^{lj}\mathbb{H}^{kj}\mathbb{H}^{si}
        =\mathbb{H}^{si}\frac{\pa}{\pa \xi_s}\left(\frac{\pa U_l}{\pa \xi_k}\right)\de^{lk}\\
        &=\mathbb{H}^{si}\frac{\pa}{\pa \xi_s}\left(\frac{\pa U_l}{\pa \xi_l}\right)
        =\mathbb{H}^\top\na\diver U;
	    \end{align*}
        \item for $\diver(\widetilde{\rho}\widetilde{\mathbb{F}}\widetilde{\mathbb{F}}^\top)$,
        \begin{align*}
		\diver(\widetilde{\rho}\widetilde{\mathbb{F}}\widetilde{\mathbb{F}}^\top)
        &=\frac{\pa}{\pa x_j}(\rho(\mathbb{H}^\top\mathbb{F}\mathbb{H})^{ik}
        (\mathbb{H}^\top\mathbb{F}\mathbb{H})^{jk})
        =\frac{\pa}{\pa \xi_s}(\rho\mathbb{H}^{i'i}\mathbb{F}^{i'l}\mathbb{H}^{lk}
        \mathbb{H}^{j'j}\mathbb{F}^{j'k'}\mathbb{H}^{k'k})\frac{\pa \xi_s}{\pa x_j}\\
        &=\frac{\pa}{\pa \xi_s}(\rho\mathbb{F}^{i'l}\mathbb{F}^{j'k'})
        \mathbb{H}^{i'i}\mathbb{H}^{lk}\mathbb{H}^{j'j}\mathbb{H}^{k'k}\mathbb{H}^{sj}
        =\mathbb{H}^{i'i}\frac{\pa}{\pa \xi_s}(\rho\mathbb{F}^{i'l}\mathbb{F}^{j'k'})
        \de^{lk'}\de^{j's}\\
        &=\mathbb{H}^{i'i}\frac{\pa}{\pa \xi_{j'}}(\rho\mathbb{F}^{i'l}\mathbb{F}^{j'l})
        =\mathbb{H}^\top\diver(\rho\mathbb{F}\mathbb{F}^\top).
	    \end{align*}
    \end{itemize}
Since $\mathbb{H}$ is an orthogonal real matrix, the above identities together with $\eqref{1.1}_2$ show that $(\widetilde{\rho},\widetilde{U},\widetilde{\mathbb{F}})(x,t)$ satisfies $\eqref{1.1}_2$.

\textbf{Step 1-3:} $(\widetilde{\rho},\widetilde{U},\widetilde{\mathbb{F}})$ satisfies $\eqref{1.1}_3$. Direct calculations give
    \begin{itemize}
        \item for $\widetilde{\mathbb{F}}_t$,
        \begin{equation*}
		\widetilde{\mathbb{F}}_t(x,t)
        =(\mathbb{H}^\top\mathbb{F}(\xi,t)\mathbb{H})_t
        =\mathbb{H}^\top\mathbb{F}_t(\xi,t)\mathbb{H};
	    \end{equation*}
        \item for $\widetilde{U}\cdot\na\widetilde{\mathbb{F}}$,
        \begin{align*}
		\widetilde{U}\cdot\na\widetilde{\mathbb{F}}
        &=(\mathbb{H}^\top U)_k\frac{\pa}{\pa x_k}
        (\mathbb{H}^\top\mathbb{F}\mathbb{H})^{ij}
        =\mathbb{H}^{lk} U_l\frac{\pa}{\pa \xi_s}
        (\mathbb{H}^{i'i}\mathbb{F}^{i'j'}\mathbb{H}^{j'j})\frac{\pa \xi_s}{\pa x_k}\\
        &=\mathbb{H}^{i'i} U_l\frac{\pa \mathbb{F}^{i'j'}}{\pa \xi_s}
        \mathbb{H}^{lk}\mathbb{H}^{sk}\mathbb{H}^{j'j}
        =\mathbb{H}^{i'i} U_l\frac{\pa \mathbb{F}^{i'j'}}{\pa \xi_s}
        \de^{ls}\mathbb{H}^{j'j}\\
        &=\mathbb{H}^{i'i} U_l\frac{\pa \mathbb{F}^{i'j'}}{\pa \xi_l}\mathbb{H}^{j'j}
        =\mathbb{H}^\top (U\cdot\na\mathbb{F})\mathbb{H};
	    \end{align*}
        \item for $\na\widetilde{U}\widetilde{\mathbb{F}}$,
        \begin{align*}
		\na\widetilde{U}\widetilde{\mathbb{F}}
        &=\frac{\pa}{\pa x_k}(\mathbb{H}^\top U)_i
        (\mathbb{H}^\top\mathbb{F}\mathbb{H})^{kj}
        =\frac{\pa}{\pa \xi_s}(\mathbb{H}^{li} U_l)\frac{\pa \xi_s}{\pa x_k}
        (\mathbb{H}^{i'k}\mathbb{F}^{i'j'}\mathbb{H}^{j'j})\\
        &=\mathbb{H}^{li} \frac{\pa U_l}{\pa \xi_s}\mathbb{F}^{i'j'}
        \mathbb{H}^{sk}\mathbb{H}^{i'k}\mathbb{H}^{j'j}
        =\mathbb{H}^{li} \frac{\pa U_l}{\pa \xi_s}\mathbb{F}^{i'j'}
        \de^{si'}\mathbb{H}^{j'j}\\
        &=\mathbb{H}^{li} \frac{\pa U_l}{\pa \xi_{i'}}\mathbb{F}^{i'j'}\mathbb{H}^{j'j}
        =\mathbb{H}^\top (\na U\mathbb{F})\mathbb{H}.
	    \end{align*}
    \end{itemize}
Since $\mathbb{H}$ is an orthogonal real matrix, the above identities together with $\eqref{1.1}_3$ imply that $(\widetilde{\rho},\widetilde{U},\widetilde{\mathbb{F}})(x,t)$ satisfies $\eqref{1.1}_3$.

Therefore, the triplet $(\widetilde{\rho},\widetilde{U},\widetilde{\mathbb{F}})(x,t)$ is also a solution to the problem \eqref{1.1}--\eqref{1.2-1}, which along with the uniqueness obtained in Lemma \ref{le2.0}, yields that
    \begin{equation*}
        \widetilde{\rho}(x,t)=\rho(\mathbb{H}x,t)=\rho(x,t),\quad
        \widetilde{U}(x,t)=\mathbb{H}^\top U(\mathbb{H}x,t)=U(x,t),\quad
        \widetilde{\mathbb{F}}(x,t)
        =\mathbb{H}^\top\mathbb{F}(\mathbb{H}x,t)\mathbb{H}=\mathbb{F}(x,t),
	\end{equation*}
i.e.,
    \begin{equation}
        \label{2.1.3}
        \rho(\mathbb{H}x,t)=\rho(x,t),\quad
        U(\mathbb{H}x,t)=\mathbb{H}U(x,t),\quad
        \mathbb{F}(\mathbb{H}x,t)=\mathbb{H}\mathbb{F}(x,t)\mathbb{H}^\top.
	\end{equation}

\textbf{Step 2:} $(\rho,U,\mathbb{F})(x,t)$ takes the form \eqref{2.1.1}.
It follows from \eqref{2.1.3} that $\rho(x,t)$, $U(x,t)$, and $\mathbb{F}(x,t)$ are scalar-valued, vector-valued, and symmetric-tensor-valued isotropic functions, respectively; cf. \cite{Wang1969}.
In what follows, we show that $\rho(x,t)$, $U(x,t)$, and $\mathbb{F}(x,t)$ indeed have the form \eqref{2.1.1}.
Denote $r=|x|$.

\textbf{Step 2-1:} $\rho(x,t)=\rho(r,t)$, provided $\rho(\mathbb{H}x,t)=\rho(x,t)$.
Define
    \begin{equation*}
        \rho(r,t)\triangleq \rho(re_1,t),
	\end{equation*}
where $e_1=(1,0,\dots,0)^\top$.
Since $|x|=|re_1|$, there exists an orthogonal real matrix $\widetilde{\mathbb{H}}$ such that $\widetilde{\mathbb{H}}x=re_1$.
Hence,
    \begin{equation*}
        \rho(x,t)=\rho(\widetilde{\mathbb{H}}x,t)=\rho(r e_1,t)=\rho(r,t).
	\end{equation*}

\textbf{Step 2-2:} $U(x,t)=u(r,t)\frac{x}{r}$, provided $U(\mathbb{H}x,t)=\mathbb{H}U(x,t)$.
Define $\hat{x}_1\triangleq\frac{x}{r}$, which is a unit vector parallel to $x$.
Let $\{\hat{x}_1,\dots,\hat{x}_n\}$ be an orthonormal basis of $\mathbb{R}^n$.
For any fixed $(x,t)$, there exist some constants $U_1=U_1(x,t),\dots,U_n=U_n(x,t)$ such that
    \begin{equation}
        \label{2.1.4-1114}
        U(x,t)=U_1\hat{x}_1+U_2\hat{x}_2+\cdots+U_n\hat{x}_n.
	\end{equation}
Define
    \begin{equation*}
        \mathbb{H}_{i}\triangleq\mathbb{I}_n-2\hat{x}_i\hat{x}_i^\top
        \quad\text{for}\ i=2,\dots,n.
	\end{equation*}
Since $\hat{x}_i\bot\hat{x}_j$ for $i\neq j$, we have
    \begin{equation}
        \label{2.1.4}
        \mathbb{H}_2x=\mathbb{H}_2(r\hat{x}_1)=r\hat{x}_1=x,
	\end{equation}
and
    \begin{equation}
        \label{2.1.5}
        \mathbb{H}_2U(x,t)=U_1\hat{x}_1-U_2\hat{x}_2+\cdots+U_n\hat{x}_n.
	\end{equation}
Therefore, it follows from $U(\mathbb{H}x,t)=\mathbb{H}U(x,t)$ and \eqref{2.1.4-1114}--\eqref{2.1.5} that
    \begin{align*}
        &\ U_1\hat{x}_1+U_2\hat{x}_2+\cdots+U_n\hat{x}_n\\
        =&\ U(x,t)
        =U(\mathbb{H}_2x,t)
        =\mathbb{H}_2U(x,t)\\
        =&\ U_1\hat{x}_1-U_2\hat{x}_2+\cdots+U_n\hat{x}_n,
	\end{align*}
which implies $U_2=0$.
Repeating the above argument gives $U_i=0$ for $i=2,\dots,n$.
Then one deduces from \eqref{2.1.4-1114} that
    \begin{equation}
        \label{2.1.6}
        U(x,t)=U_1\hat{x}_1=\frac{U_1(x,t)}{r}x,
	\end{equation}
and hence
    \begin{equation}
        \label{2.1.7}
        U(\mathbb{H}x,t)=\frac{U_1(\mathbb{H}x,t)}{r}\mathbb{H}x
	\end{equation}
for any orthogonal real matrix $\mathbb{H}$.
Moreover, combining $U(\mathbb{H}x,t)=\mathbb{H}U(x,t)$ with \eqref{2.1.6}, we get
    \begin{equation*}
        U(\mathbb{H}x,t)
        =\mathbb{H}\left(\frac{U_1(x,t)}{r}x\right)
        =\frac{U_1(x,t)}{r}\mathbb{H}x,
	\end{equation*}
which together with \eqref{2.1.7} yields
    \begin{equation}
        \label{2.1.8}
        U_1(\mathbb{H}x,t)=U_1(x,t)
	\end{equation}
for any orthogonal real matrix $\mathbb{H}$.
Employing \eqref{2.1.8} and the arguments similar to the ones used in \textbf{Step 2-1}, we derive
    \begin{equation*}
        U_1(x,t)=U_1(r,t).
	\end{equation*}
Plugging the above identity into \eqref{2.1.6} yields
    \begin{equation*}
        U(x,t)=\frac{U_1(r,t)}{r}x\triangleq u(r,t)\frac{x}{r}.
	\end{equation*}

\textbf{Step 2-3:} $\mathbb{F}(x,t)=f(|x|,t)\frac{x\otimes x}{|x|^2}+g(|x|,t)\mathbb{I}_n$, provided $\mathbb{F}(\mathbb{H}x,t)=\mathbb{H}\mathbb{F}(x,t)\mathbb{H}^\top$.
Define
    \begin{equation*}
        \mathbb{V}(r,t)\triangleq \mathbb{F}(re_1,t),
	\end{equation*}
where $e_1=(1,0,\dots,0)^\top$.
Since $|x|=|re_1|$, there exists an orthogonal real matrix $\mathbb{R}$ such that $x=\mathbb{R}(re_1)$.
It thus follows that
    \begin{equation}
        \label{2.1.9-0}
        \mathbb{F}(x,t)
        =\mathbb{F}(\mathbb{R}(re_1),t)
        =\mathbb{R}\mathbb{F}(re_1,t)\mathbb{R}^\top
        =\mathbb{R}\mathbb{V}(r,t)\mathbb{R}^\top.
	\end{equation}
It remains to determine the structure of $\mathbb{V}(r,t)$.
For any $(n-1)\times (n-1)$ orthogonal real matrix $\mathbb{Q}$, define
    \begin{equation*}
        \mathbb{W}
        \triangleq\begin{bmatrix}1&0\\ 0&\mathbb{Q}\end{bmatrix}.
	\end{equation*}
Then one obtains $\mathbb{W}(re_1)=re_1$, and hence
    \begin{equation}
        \label{2.1.9}
        \mathbb{V}(r,t)
        =\mathbb{F}(re_1,t)
        =\mathbb{F}(\mathbb{W}(re_1),t)
        =\mathbb{W}\mathbb{F}(re_1,t)\mathbb{W}^\top
        =\mathbb{W}\mathbb{V}(r,t)\mathbb{W}^\top.
	\end{equation}
Denote
    \begin{equation*}
        \mathbb{V}(r,t)
        =\begin{bmatrix}v(r,t)&w(r,t)^\top\\ d(r,t)&\mathbb{E}(r,t)\end{bmatrix},
	\end{equation*}
where $w(r,t),\ d(r,t)\in \mathbb{R}^{n-1}$ and $\mathbb{E}(r,t)\in \mathbb{R}^{(n-1)\times(n-1)}$.
We can deduce from \eqref{2.1.9} that
    \begin{equation*}
        \begin{bmatrix}v(r,t)&w(r,t)^\top\\
         d(r,t)&\mathbb{E}(r,t)\end{bmatrix}
        =\begin{bmatrix}v(r,t)&w(r,t)^\top\mathbb{Q}^\top\\
         \mathbb{Q}d(r,t)&\mathbb{Q}\mathbb{E}(r,t)\mathbb{Q}^\top\end{bmatrix},
	\end{equation*}
which implies
    \begin{equation}
        \label{2.1.10}
        w(r,t)^\top=w(r,t)^\top\mathbb{Q}^\top,\quad
        d(r,t)=\mathbb{Q}d(r,t),\quad
        \mathbb{E}(r,t)=\mathbb{Q}\mathbb{E}(r,t)\mathbb{Q}^\top.
	\end{equation}
Taking $\mathbb{Q}=-\mathbb{I}_{n-1}$ yields that $w(r,t)=-w(r,t)$ and $d(r,t)=-d(r,t)$, which implies $w(r,t)=d(r,t)=0$.
One thus gets
    \begin{equation*}
        \mathbb{V}(r,t)
        =\begin{bmatrix}v(r,t)&0\\ 0&\mathbb{E}(r,t)\end{bmatrix}.
	\end{equation*}

We then show that $\mathbb{E}(r,t)$ is diagonal and all diagonal entries of $\mathbb{E}(r,t)$ are equal.
If $n=2$, then $\mathbb{E}(r,t)$ is a $1\times1$ matrix and the assertion is trivial.
We assume $n=3$ below.
For $1\leq i\leq n-1$, let $\mathbb{Q}_i$ be the diagonal matrix with -1 in the $i$-th diagonal position and 1 elsewhere.
It follows from \eqref{2.1.10} that
    \begin{equation*}
        \mathbb{E}(r,t)=\mathbb{Q}_i\mathbb{E}(r,t)\mathbb{Q}_i^\top,
	\end{equation*}
which gives that for $i\neq j$, $\mathbb{E}^{ij}(r,t)=-\mathbb{E}^{ij}(r,t)$.
Thus, 
    \begin{equation*}
        \mathbb{E}^{ij}(r,t)=0\quad\text{for}\ i\neq j,
	\end{equation*}
i.e., $\mathbb{E}(r,t)$ is diagonal.
Moreover, for $1\leq i,j\leq n-1$, we denote by $\mathbb{P}_{ij}$ the permutation matrix interchanging the $i$-th and $j$-th coordinates.
Using \eqref{2.1.10} again, we derive
    \begin{equation*}
        \mathbb{E}(r,t)=\mathbb{P}_{ij}\mathbb{E}(r,t)\mathbb{P}_{ij}^\top,
	\end{equation*}
which yields that for $1\leq i,j\leq n-1$,
    \begin{equation*}
        \mathbb{E}^{ii}(r,t)=\mathbb{E}^{jj}(r,t).
	\end{equation*}
Therefore, all diagonal entries of $\mathbb{E}(r,t)$ are equal.
We then can deduce that there exists a scalar-valued function $\zeta(r,t)$ such that
    \begin{equation*}
        \mathbb{E}(r,t)
        =\zeta(r,t)\mathbb{I}_{n-1},
	\end{equation*}
and hence
    \begin{equation*}
        \mathbb{V}(r,t)
        =\begin{bmatrix}v(r,t)&0\\ 0&\zeta(r,t)\mathbb{I}_{n-1}\end{bmatrix}.
	\end{equation*}
Substituting the above expression into \eqref{2.1.9-0} leads to
    \begin{equation*}
        \mathbb{F}(x,t)
        =\mathbb{R}\mathbb{V}(r,t)\mathbb{R}^\top
        =\zeta(r,t)\mathbb{I}_{n}
        +(v(r,t)-\zeta(r,t))\mathbb{R}(e_1e_1^\top)\mathbb{R}^\top.
	\end{equation*}
Recalling that $x=\mathbb{R}(re_1)$, i.e., $\mathbb{R}e_1=\frac{x}{r}$, we have
    \begin{equation*}
        \mathbb{R}(e_1e_1^\top)\mathbb{R}^\top
        =(\mathbb{R}e_1)(\mathbb{R}e_1)^\top
        =\frac{x\otimes x}{r^2}.
	\end{equation*}
Consequently,
    \begin{equation*}
        \mathbb{F}(x,t)
        =\zeta(r,t)\mathbb{I}_{n}+(v(r,t)-\zeta(r,t))\frac{x\otimes x}{r^2}
        \triangleq f(r,t)\frac{x\otimes x}{r^2}+g(r,t)\mathbb{I}_{n}.
	\end{equation*}
The proof of Lemma \ref{le2.1} is completed.
\end{proof}

\begin{Remark}
We point out that the method used in the proof of Lemma \ref{le2.1} is independent of the spatial dimension.
Hence, one can generalize Lemma \ref{le2.1} to all cases with $n\geq2$.
\end{Remark}

\begin{Remark}\label{re2.1}
Here we explain the spherically symmetric form of the deformation gradient $\mathbb{F}(x,t)$ based on its definition.
For a given velocity field $U(x,t)$, the flow map
$x(X,t)$ can be determined by the initial value problem
    \begin{equation}
		\label{re2.2-1}
        \begin{cases}
			\ \displaystyle\frac{d}{dt}x(X,t)=U(x(X,t),t),\quad t>0,\\
            \ x(X,0)=X,
		\end{cases}
	\end{equation}
where $x$, $X$ are the current spatial (Eulerian) coordinate and the material (Lagrangian) coordinate for fluid particles, respectively.
We claim that if the velocity field $U(x,t)$ takes the form
    \begin{equation}
        \label{re2.2-2}
        U(x,t)=u(|x|,t)\frac{x}{|x|},
	\end{equation}
then there exists a scalar-valued isotropic function $s(X,t)=s(|X|,t)$ such that
    \begin{equation}
        \label{re2.2-3}
        x(X,t)=s(|X|,t)X.
	\end{equation}
To show this, we define $v(t)\triangleq (\mathbb{I}-\mathbb{P}_e)x(X,t)$, where $e=\frac{X}{|X|}$, and $\mathbb{P}_e=ee^\top$ denotes the orthogonal projection onto the line $\operatorname{span}\{e\}$.
Then it can be deduced that $v(t)$ satisfies
    \begin{equation*}
		\begin{cases}
			\ \displaystyle\frac{d}{dt}v(t)
            =\frac{u(|x(X,t)|,t)}{|x(X,t)|}v(t),
            \quad t>0,\\
            \ v(0)=0,
		\end{cases}
	\end{equation*}
which implies $v(t)\equiv0$ for $t\geq0$, i.e., $x(X,t)\in\operatorname{span}\{e\}=\operatorname{span}\{X\}$ for all $t\geq0$.
Hence, there exists a scalar-valued function $s(X,t)$ such that
    \begin{equation}
        \label{re2.2-4}
        x(X,t)=s(X,t)X.
	\end{equation}
Using \eqref{re2.2-1}, \eqref{re2.2-2}, and \eqref{re2.2-4}, one can further prove that $s(\mathbb{H}X,t)=s(X,t)$ for any orthogonal real matrix $\mathbb{H}$.
Combining this identity with the arguments analogous to those in \textbf{Step 2-1} of Lemma \ref{le2.1} yields
    \begin{equation}
        \label{re2.2-5}
        s(X,t)=s(|X|,t).
	\end{equation}
Then \eqref{re2.2-3} follows from \eqref{re2.2-4} and \eqref{re2.2-5}.

Let $R=|X|$ and $r=|x|$ below.
In Lagrangian coordinates, by virtue of \eqref{re2.2-3}, the deformation gradient $\overline{\mathbb{F}}(X,t)$ can be defined as
    \begin{align*}
        \overline{\mathbb{F}}(X,t)
        &=\frac{\pa x(X,t)}{\pa X}
        =\frac{\pa}{\pa X_j}(s(R,t)X_i)\\
        &=\frac{\pa s(R,t)}{\pa R}\frac{\pa R}{\pa X_j}X_i
        +s(R,t)\frac{\pa X_i}{\pa X_j}\\
        &=\frac{\pa s(R,t)}{\pa R}\frac{X_iX_j}{R}+s(R,t)\de^{ij}\\
        &=s_R(R,t)R\frac{X\otimes X}{R^2}+s(R,t)\mathbb{I}_n.
	\end{align*}
When we look in Eulerian coordinates, the deformation gradient $\mathbb{F}(x,t)$ can be written as
    \begin{align*}
        \mathbb{F}(x(X,t),t)
        &=\overline{\mathbb{F}}(X,t)
        =s_R(R,t)R\frac{X\otimes X}{R^2}+s(R,t)\mathbb{I}_n\\
        &\triangleq f(r(R,t),t)\frac{x\otimes x}{r^2}+g(r(R,t),t)\mathbb{I}_n,
	\end{align*}
i.e.,
    \begin{equation*}
        \mathbb{F}(x,t)
        =f(r,t)\frac{x\otimes x}{r^2}+g(r,t)\mathbb{I}_n.
	\end{equation*}
This is exactly the form of the deformation gradient $\mathbb{F}(x,t)$ in \eqref{2.1.1}.
Indeed, the validity of the statement for any solution of the system \eqref{1.1} is the merit of Lemma \ref{le2.1}.
\end{Remark}

\subsection{Reformulation in spherical coordinates}\

Let $n=2$ or $3$, and
    \begin{equation*}
        \Omega=\{x\in\mathbb{R}^n \mid 0<a<|x|<b<\infty\}.
	\end{equation*}
We are looking for the spherically symmetric classical solution $(\rho,U,\mathbb{F})(x,t)$ to system \eqref{1.1} that enjoys the following form
    \begin{equation}
        \label{1.9}
        \rho(x,t)=\rho(r,t),\quad
        U(x,t)=u(r,t)\frac{x}{r},\quad
        \mathbb{F}(x,t)=f(r,t)\frac{x\otimes x}{r^2}+g(r,t)\mathbb{I}_n,
        \quad r=|x|.
	\end{equation}
Substituting \eqref{1.9} into \eqref{1.1} gives the following system in
spherical coordinates:
    \begin{equation}
		\label{1.12}
            \begin{cases}
            \ \rho_t+(\rho u)_r+\frac{m\rho u}{r}=0,\\
            \ \left((\rho u)_t+(\rho u^2)_r+\frac{m\rho u^2}{r}+P(\rho)_r\right)\frac{x}{r}
            =\left(\nu\left(u _r+\frac{mu}{r}\right)_r
            +(\rho f^2+2\rho fg)_r+\frac{m(\rho f^2+2\rho fg)}{r}
            +(\rho g^2)_r\right)\frac{x}{r},\\
            \ \left(f_t+uf_r-u_rf-\left(\frac{u}{r}\right)_rrg\right)\frac{x\otimes x}{r^2}
        +\left(g_t+ug_r-\frac{u}{r}g\right)\mathbb{I}_n=0,
            \end{cases}
	\end{equation}
where $m=n-1$ and $\nu=2\mu+\la\geq\frac{2(n-1)}{n}\mu>0$.
Note that the equation $\eqref{1.12}_3$ is equivalent to the following
    \begin{equation}
		\label{1.12-1027}
            \begin{cases}
            \ f_t+uf_r-u_rf-(\frac{u}{r})_rrg=0,\\
            \ g_t+ug_r-\frac{u}{r}g=0.
            \end{cases}
	\end{equation}
Adding $\eqref{1.12-1027}_1$ to $\eqref{1.12-1027}_2$ leads to
    \begin{equation*}
		(f+g)_t+u(f+g)_r-u_r(f+g)=0.
	\end{equation*}
Moreover, it follows from the momentum equation $\eqref{1.12}_2$ that
    \begin{equation*}
		(\rho u)_t+(\rho u^2)_r+\frac{m\rho u^2}{r}+P(\rho)_r
        =\nu\left(u _r+\frac{mu}{r}\right)_r
        +(\rho (f+g)^2)_r+\frac{m\rho (f+g)^2}{r}-\frac{m\rho g^2}{r}.
	\end{equation*}
We hence define
    \begin{equation*}
		H\triangleq f+g.
	\end{equation*}
Then the problem \eqref{1.1}--\eqref{1.2-1} can be transformed into
    \begin{equation}
		\label{2.9}
            \begin{cases}
            \ \rho_t+(\rho u)_r+\frac{m\rho u}{r}=0,\\
            \ (\rho u)_t+(\rho u^2)_r+\frac{m\rho u^2}{r}+P(\rho)_r
            =\nu(u _r+\frac{mu}{r})_r
            +(\rho H^2)_r+\frac{m\rho H^2}{r}-\frac{m\rho g^2}{r},\\
            \ H_t+uH_r-u_rH=0,\\
            \ g_t+ug_r-\frac{u}{r}g=0,\quad (r,t)\in I\times\mathbb{R}^+,
            \end{cases}
	\end{equation}
with the initial and boundary conditions
    \begin{equation}
        \label{2.9-1}
        \begin{cases}
			\ (\rho,u,H,g)(r,0)=(\rho_0,u_0,H_0,g_0)(r)
        &\text{for}\ r\in I,\\
			\ u(r,t)=0
        &\text{for}\ r=a\ \text{or}\ b,\ t\geq0.
		\end{cases}
	\end{equation}

To prove Theorem \ref{th1.1}, it suffices to establish the following global-in-time existence result for the problem \eqref{2.9}--\eqref{2.9-1}.
\begin{Theorem}
	\label{th2.1}
Let $n=2$ or $3$, $0<a$, $b$, $\al$, $\be<\infty$ be some given constants, and $I=(a,b)$.
Assume that the pressure law \eqref{1.7} holds, and the initial data $(\rho_0,u_0,H_0,g_0)(r)$ satisfy
    \begin{equation}
        \label{th2.1-1}
        \left(r^{\frac{m}{2}}\rho_0,\ r^{\frac{m}{2}}u_0,\
        r^{\frac{m}{2}}H_0,\ r^{\frac{m}{2}}g_0\right)\in H^2(I),\quad
        u_0(a)=u_0(b)=0,
	\end{equation}
and
    \begin{equation}
        \label{th2.1-2}
        \al\leq\rho_0(r),\ g_0(r)\leq \be,\quad
        \left(\rho_0H_0g_0^m\right)(r)=1\quad
        \text{for}\ r\in I,
	\end{equation}
where $m=n-1$.
Then there exists a unique global classical solution $(\rho,u,H,g)(r,t)$ to the initial-boundary value problem \eqref{2.9}--\eqref{2.9-1} such that for any $T>0$,
    \begin{equation}
        \label{th2.1-3}
        c_0\leq\rho(r,t),\ g(r,t)\leq C_0,\quad
        \left(\rho Hg^m\right)(r,t)=1\quad
        \text{for}\ (r,t)\in I\times[0,T],
	\end{equation}
and
    \begin{equation}
        \label{th2.1-4}
        \begin{cases}
		\ \left(r^{\frac{m}{2}}\rho,\
        r^{\frac{m}{2}}H,\ r^{\frac{m}{2}}g\right)
        \in C([0,T];H^2(I)),\quad
        \left(r^{\frac{m}{2}}\rho_t,\
        r^{\frac{m}{2}}H_t,\ r^{\frac{m}{2}}g_t\right)
        \in C([0,T];H^1(I)),\\
        \ \left(t^{\frac{1}{2}}r^{\frac{m}{2}}\rho_{tt},\
        t^{\frac{1}{2}}r^{\frac{m}{2}}H_{tt},\
        r^{\frac{m}{2}}g_{tt}\right)
        \in L^\infty(0,T; L^2(I)),\quad
        \left(r^{\frac{m}{2}}\rho_{tt},\ r^{\frac{m}{2}}H_{tt}\right)
        \in L^2(0,T; L^2(I)),\\
        \ r^{\frac{m}{2}}u\in C([0,T];H^2(I))\cap L^2(0,T;H^3(I)),\\
        \ r^{\frac{m}{2}}\rho^{\frac{1}{2}}u_t\in L^\infty(0,T;L^2(I)),\quad
        r^{\frac{m}{2}}u_t\in L^2(0,T;H^1(I)),\\
        \ \left(t^{\frac{1}{2}}r^{\frac{m}{2}}u_{rt},\
        t^{\frac{1}{2}}r^{\frac{m}{2}} u_{rrr},\ tr^{\frac{m}{2}}\rho^{\frac{1}{2}}u_{tt},\
        tr^{\frac{m}{2}}u_{rrt}\right)
        \in L^\infty(0,T;L^2(I)),\\
        \ \left(t^{\frac{1}{2}}\rho^{\frac{1}{2}}r^{\frac{m}{2}}u_{tt},\
        t^{\frac{1}{2}}r^{\frac{m}{2}}u_{rrt},\
        tr^{\frac{m}{2}}u_{rtt}\right)
        \in L^2(0,T;L^2(I)),
		\end{cases}
	\end{equation}
where $c_0$ and $C_0$ are some positive constants depending only on $T$, $n$, $a$, $b$, $\al$, $\be$, $\mu$, $\la$, $\hat{\rho}$, $\tilde{\rho}$, $\tilde{c}$, $P$, and the initial data.
\end{Theorem}

\begin{Remark}
The time-invariant identity (see Lemma \ref{le2.2})
    \begin{equation}
		\label{2.10-1104}
        \rho Hg^m=1
	\end{equation}
is the spherically symmetric form of
    \begin{equation}
        \label{2.10-1012}
        \rho\det\mathbb{F}=1,
	\end{equation}
which is an intrinsic property of the compressible viscoelastic system \eqref{1.1} (see \cite{Qian-Zhang2010} for instance).
To show this, we define $\hat{x}_1\triangleq\frac{x}{r}$, and let $\{\hat{x}_1,\dots,\hat{x}_n\}$ be an orthonormal basis of $\mathbb{R}^n$.
Then $\mathbb{Q}=[\hat{x}_1,\dots,\hat{x}_n]$
is an orthogonal real matrix satisfying $\mathbb{Q}^\top=\mathbb{Q}^{-1}$ and
    \begin{equation*}
        \mathbb{Q}^\top(\hat{x}_1\otimes\hat{x}_1)\mathbb{Q}
        =\operatorname{diag}(1,0,\dots,0).
	\end{equation*}
Therefore, we have
    \begin{equation*}
        \mathbb{Q}^\top\mathbb{F}\mathbb{Q}
        =\mathbb{Q}^\top(f\hat{x}_1\otimes\hat{x}_1+gI_n)\mathbb{Q}
        =\operatorname{diag}(f+g,g,\dots,g),
	\end{equation*}
which implies
    \begin{equation}
        \label{2.10-1027}
        \det\mathbb{F}
        =\det(\mathbb{Q}^\top\mathbb{F}\mathbb{Q})
        =(f+g)g^{n-1}.
	\end{equation}
Putting \eqref{2.10-1027} into \eqref{2.10-1012} leads to \eqref{2.10-1104}.
\end{Remark}

\begin{Remark}\label{re2.3}
For $I=(a,b)$ with some given $0<a<b<\infty$, by the standard Sobolev embedding theorem, we have
    \begin{equation}
        \label{re2.3-1}
        H^k(I)\hookrightarrow C^{k-1,\frac{1}{2}}([a,b])\quad\text{for}\ k=1,2.
	\end{equation}
Moreover, we deduce from \eqref{th2.1-4} that for any $T>0$,
    \begin{equation*}
        (\rho,\ u,\ H,\ g)
        \in C([0,T];H^2(I)),\quad
        (\rho_t,\ H_t,\ g_t)
        \in C([0,T];H^1(I)),
	\end{equation*}
which combined with \eqref{re2.3-1} implies
    \begin{equation}
        \label{re2.3-2}
        (\rho,\ \rho_r,\ \rho_t,\ u,\ u_r,\ H,\ H_r,\ H_t,\ g,\ g_r,\ g_t)
        \in C([a,b]\times[0,T]).
	\end{equation}
Furthermore, the condition \eqref{1.7} gives
    \begin{equation}
        \label{re2.3-3}
        P(\rho)_r=P'(\rho)\rho_r
        \in C([a,b]\times[0,T]).
	\end{equation}
We then prove that for any $0<\tau<T$,
    \begin{equation}
        \label{re2.3-4}
        (u_{rr},\ u_t)
        \in C([a,b]\times[\tau,T]).
	\end{equation}
According to \eqref{th2.1-4}, one has
    \begin{align*}
        &u_{rr}\in L^\infty(\tau,T;H^1(I)),\quad
        u_{rrt}\in L^\infty(\tau,T;L^2(I));\nonumber\\
        &u_{t}\in L^\infty(\tau,T;H^2(I)),\quad
        u_{tt}\in L^2(\tau,T;H^1(I)),
	\end{align*}
which together with Lemma \ref{le2.4} yields \eqref{re2.3-4}.
Consequently, it follows from \eqref{re2.3-2}--\eqref{re2.3-4} that the solution $(\rho,u,H,g)(r,t)$ obtained in Theorem \ref{th2.1} is indeed a classical one to the problem \eqref{2.9}--\eqref{2.9-1} in $(a,b)\times(0,\infty)$.
\end{Remark}

\subsection{Auxiliary lemmas}\

In what follows, we provide some useful lemmas which will be needed in later sections.
First, we give the existence and uniqueness of the local classical solution to the problem \eqref{2.9}--\eqref{2.9-1}.
\begin{Lemma}
	\label{le2.0-1}
Let $n=2$ or $3$, and $I=(a,b)$ with some $0<a,b<\infty$.
Assume that the pressure law \eqref{1.7} holds, and the initial data $(\rho_0,u_0,H_0,g_0)(r)$ satisfy \eqref{th2.1-1}--\eqref{th2.1-2}.
Then, there exists a positive time $T_*>0$ such that the initial-boundary value problem \eqref{2.9}--\eqref{2.9-1} admits a unique classical solution $(\rho,u,H,g)(r,t)$ in $I\times(0,T_*]$ satisfying \eqref{th2.1-3}--\eqref{th2.1-4} with $T$ replaced by $T_*$.
\end{Lemma}

\begin{proof}
The local existence result for the problem \eqref{2.9}--\eqref{2.9-1} given in Lemma \ref{le2.0-1} is a corollary of Lemma \ref{le2.0}, Lemma \ref{le2.1}, Lemma \ref{le5.1}, and Remark \ref{re5.1}.
We only need to show that if
    \begin{equation}
        \label{le2.0-1-1}
        \al\leq\rho_0(r),\ g_0(r)\leq \be\quad
        \text{for}\ r\in I,
	\end{equation}
then
    \begin{equation}
        \label{le2.0-1-2}
        c_0\leq\rho(r,t),\ g(r,t)\leq C_0\quad
        \text{for}\ (r,t)\in I\times[0,T_*],
	\end{equation}
where $c_0$ and $C_0$ are some positive constants.

Indeed, it follows from $\eqref{2.9}_1$ and $\eqref{2.9}_4$ that
    \begin{equation*}
        \frac{D}{Dt}\rho
        =\rho_t+u\rho_r
        =-\rho\left(u_r+\frac{mu}{r}\right),
	\end{equation*}
and
    \begin{equation*}
        \frac{D}{Dt}g
        =g_t+ug_r
        =\frac{u}{r}g.
	\end{equation*}
By the standard characteristic method, we have
    \begin{equation}
        \label{le2.0-1-3}
        \rho(r,t)=\rho(y(0;r,t),0)
        \exp\left\{-\int_0^t\left(u_r+\frac{mu}{r}\right)(y(\tau;r,t),\tau)\,d\tau\right\},
	\end{equation}
and
    \begin{equation}
        \label{le2.0-1-4}
        g(r,t)=g(y(0;r,t),0)
        \exp\left\{\int_0^t\frac{u}{r}(y(\tau;r,t),\tau)\,d\tau\right\},
	\end{equation}
where the particle path $y(\tau;r,t)$ is defined by
    \begin{equation*}
        \begin{cases}
			\ \displaystyle\frac{d}{d\tau}y(\tau;r,t)=u(y(\tau;r,t),\tau),
            \quad 0\leq\tau<t,\\
            \ y(t;r,t)=r.
		\end{cases}
	\end{equation*}
The estimate \eqref{le2.0-1-2} follows from \eqref{le2.0-1-1}, \eqref{le2.0-1-3}, \eqref{le2.0-1-4}, and the regularities of $u$ in \eqref{th2.1-4}.
This completes the proof of Lemma \ref{le2.0-1}.
\end{proof}

Next, we show an important structural identity involving $\rho$, $H$, and $g$ for the spherically symmetric system \eqref{2.9}.
\begin{Lemma}\label{le2.2}
Let $n=2$ or $3$, $m=n-1$, and $I=(a,b)$ with some $0<a,b<\infty$.
Assume that $(\rho,u,H,g)(r,t)$ is a classical solution of the system \eqref{2.9}.
Then it holds that for all time $t>0$,
    \begin{equation}
		\label{2.10}
        \rho Hg^m=1,
	\end{equation}
provided that \eqref{2.10} is initially valid.
\end{Lemma}

\begin{proof}
Multiplying the equations $\eqref{2.9}_1$, $\eqref{2.9}_3$, and $\eqref{2.9}_4$ by $Hg^m$, $\rho g^m$, and $m\rho Hg^{m-1}$, respectively, one gets
    \begin{align*}
        &(\rho_t+u\rho_r)Hg^m=-\rho Hg^m \left(u_r+\frac{mu}{r}\right),\\
        &(H_t+uH_r)\rho g^m=\rho Hg^m u_r,\\
        &\left[\left(g^m\right)_t+u\left(g^m\right)_r\right]\rho H=\rho Hg^m\frac{mu}{r}.
	\end{align*}
Adding up the three equations above yields
    \begin{equation*}
        \frac{D}{Dt}\left(\rho Hg^m\right)
        =\left(\rho Hg^m\right)_t+u\left(\rho Hg^m\right)_r
        =0,
	\end{equation*}
which implies that the identity \eqref{2.10} holds for all time $t>0$ if it is initially valid.
\end{proof}

In the following lemma, we establish some useful Sobolev inequalities, which will be frequently used in the later analysis.
\begin{Lemma}\label{le2.3}
Let $n=2$ or $3$, $m=n-1$, and $I=(a,b)$ with some $0<a,b<\infty$.
If $r^{\frac{m}{2}}\varphi\in H^1(I)$, then
    \begin{equation}
		\label{2.3-1}
        \|\varphi\|_{L^\infty(I)}
        \leq C\left(\int_I \left(\varphi_r^2+\varphi^2\right)r^m\,dr\right)^\frac{1}{2}.
	\end{equation}
Moreover, if $\varphi$ also satisfies $\varphi(a)=0$, then
    \begin{equation}
		\label{2.3-2}
        \|\varphi\|_{L^\infty(I)}
        \leq C\left(\int_I \left(\varphi_r^2+\frac{m\varphi^2}{r^2}\right)r^m\,dr\right)^\frac{1}{2}.
	\end{equation}
In both \eqref{2.3-1} and \eqref{2.3-2}, the positive constant $C$ depends only on $n$, $a$, and $b$.
\end{Lemma}

\begin{proof}
It follows from the Sobolev embedding $H^1(I)\hookrightarrow L^\infty(I)$ that
    \begin{equation*}
        \|\varphi\|_{L^\infty(I)}^2
        \leq C\int_I \left(\varphi_r^2+\varphi^2\right)\,dr
        \leq \frac{C}{a^m}\int_I \left(\varphi_r^2+\varphi^2\right)r^m\,dr,
	\end{equation*}
which implies \eqref{2.3-1}.
Furthermore, if $\varphi(a)=0$, then a direct calculation gives
    \begin{equation*}
		\varphi^2(r)
        = 2\int_a^r \varphi\varphi_s\,ds
        \leq \int_I \left(\varphi_r^2+\frac{m\varphi^2}{r^2}\right)\frac{r}{\sqrt{m}}\,dr
        \leq \frac{1}{\sqrt{m}a^{m-1}}
        \int_I \left(\varphi_r^2+\frac{m\varphi^2}{r^2}\right)r^m\,dr.
	\end{equation*}
This proves \eqref{2.3-2}. The proof of Lemma \ref{le2.3} is completed.
\end{proof}

The following lemma (cf. \cite{B-R-F2003,Cao-Li-Zhu2024}) is useful in the derivation of time-weighted estimates for the velocity.

\begin{Lemma}\label{le2.5}
If $0\leq \psi(t)\in L^1([0,T])$ for $T>0$, then there exists a sequence $\{t_k\}$ such that
    \begin{equation*}
        t_k\to0,\ t_k\psi(t_k)\to0
        \quad\text{as}\ k\to\infty.
	\end{equation*}
\end{Lemma}


Finally, we recall the classical Aubin-Lions Lemma, whose proof can be found in \cite{Simon1987}.
\begin{Lemma}\label{le2.4}
Let $X\subset Y\subset Z$ be three Banach spaces.
Assume that $X$ is compactly embedded in $Y$ ($X\hookrightarrow\hookrightarrow Y$) and $Y$ is continuously embedded in $Z$ ($Y\hookrightarrow Z$).
Then the following embeddings are compact:

(i) for $1\leq p<\infty$,
    \begin{equation*}
        \left\{\phi\ \Big|\ \phi\in L^p(0,T;X),\phi_t\in L^1(0,T;Z)\right\}
        \hookrightarrow\hookrightarrow L^p(0,T;Y);
	\end{equation*}

(ii) for $1<q\leq\infty$,
    \begin{equation*}
        \left\{\phi\ \Big|\ \phi\in L^\infty(0,T;X),\phi_t\in L^q(0,T;Z)\right\}
        \hookrightarrow\hookrightarrow C([0,T];Y).
	\end{equation*}

%
\end{Lemma}


\section{Pointwise bounds for the density and the deformation gradient}\label{sec3}
This section is devoted to the derivation of the upper and lower bounds for the density and the deformation gradient, which are key to deriving the higher-order a priori estimates later.
In what follows, we assume that $(\rho,u,H,g)(r,t)$ is the classical solution to the initial-boundary value problem \eqref{2.9}--\eqref{2.9-1} in $I\times(0,T]$ for some $T>0$.
Moreover, we denote by $C>0$ some generic constant depending only on $T$, $n$, $a$, $b$, $\al$, $\be$, $\mu$, $\la$, $\hat{\rho}$, $\tilde{\rho}$, $\tilde{c}$, $P$,
$\|r^{\frac{m}{2}}u_0\|_{L^2(I)}$,
$\|r^{\frac{m}{2}}H_0\|_{L^2(I)}$, and
$\|r^{\frac{m}{2}}g_0\|_{L^2(I)}$.

For any sufficiently smooth functions $\upsilon=\upsilon(r,t)$ and $\omega=\omega(r,t)$, we define
    \begin{equation*}
        \frac{D}{Dt}\upsilon
        =\dot{\upsilon}
        \triangleq \upsilon_t+u\upsilon_r
        \quad\text{and}\quad
        \frac{\pa}{\pa \xi}\omega
        =\omega_\xi
        \triangleq \omega_r+\frac{m\omega}{r}.
	\end{equation*}
If $\upsilon(r,t)|_{r=a,b}=0$ or $\omega(r,t)|_{r=a,b}=0$, then integration by parts gives
    \begin{equation}
        \label{4.0-1-1113}
        \int_I \upsilon_r \omega r^m\,dr
        =-\int_I \upsilon \omega_\xi r^m\,dr.
	\end{equation}
Moreover, it follows from the equation $\eqref{2.9}_1$ that
    \begin{equation}
		\label{4.2-6-1102}
        \rho_t=-(\rho u)_{\xi}.
	\end{equation}
Combining \eqref{4.0-1-1113} and \eqref{4.2-6-1102}, one derives the transport theorem in spherical coordinates as follows:
    \begin{equation}
        \label{4.0-2-1113}
        \int_I\rho \frac{D}{Dt}\upsilon r^m\,dr
        =\int_I\rho \upsilon_tr^m\,dr-\int_I(\rho u)_\xi \upsilon r^m\,dr
        =\int_I\rho \upsilon_tr^m\,dr+\int_I\rho_t \upsilon r^m\,dr
        =\frac{d}{dt}\int_I\rho \upsilon r^m\,dr.
	\end{equation}

First of all, we have the following basic energy estimate.
\begin{Lemma}\label{le3.1}
Under the conditions of Theorem \ref{th2.1}, it holds that
    \begin{equation}
        \label{3.1-1}
        \sup_{0\leq t\leq T} \int_I\left(\rho u^2+G(\rho)+\rho H^2+m\rho g^2\right)r^m\,dr
        +\int_0^T\int_I\left(u_r^2+\frac{mu^2}{r^2}\right)r^m\,drdt
        \leq C,
	\end{equation}
where $G(\rho)$ is defined in \eqref{1.6}.
\end{Lemma}

\begin{proof}
First, we rewrite the equation $\eqref{2.9}_2$ as follows:
    \begin{equation}
        \label{3.1-3}
        \rho u_t+\rho uu_r+P(\rho)_r
        =\nu\left(u _r+\frac{mu}{r}\right)_r
        +(\rho H^2)_{\xi}-\frac{m\rho g^2}{r}.
	\end{equation}
Multiplying \eqref{3.1-3} by $ur^m$, integrating the resulting equation over $I$ by parts, and using \eqref{4.0-2-1113}, one has
    \begin{align}
        \label{3.1-4}
        &\ \frac{1}{2}\frac{d}{dt}\int_I\rho u^2r^m\,dr
        +\nu\int_I\left(u_r^2+\frac{mu^2}{r^2}\right)r^m\,dr\nonumber\\
        =& -\int_I P(\rho)_r u r^m\,dr
        +\int_I (\rho H^2)_{\xi} u r^m\,dr
        -\int_I \frac{m\rho g^2}{r} u r^m\,dr.
	\end{align}
Multiplying $\eqref{2.9}_1$ by $G'(\rho)$, and using the definition of $G(\rho)$ (see \eqref{1.6}), we deduce
    \begin{align}
        \label{3.1-5}
        G(\rho)_t
        &=-uG(\rho)_r-\rho G'(\rho) u_{\xi}\nonumber\\
        &=-uG(\rho)_r-(G(\rho)+P(\rho)-P(\hat{\rho})) u_{\xi}\nonumber\\
        &=-(G(\rho)u)_\xi-(P(\rho)-P(\hat{\rho}))u_{\xi}.
	\end{align}
Multiplying $\eqref{2.9}_1$ and $\eqref{2.9}_3$ by $H^2$ and $2\rho H$, respectively, and then adding the results, one obtains
    \begin{equation}
		\label{3.1-6}
        (\rho H^2)_t
        =-u(\rho H^2)_r-\rho H^2u_\xi+2\rho H^2u_r
        =-(\rho H^2u)_\xi+2\rho H^2u_r.
	\end{equation}
Similarly, we have
    \begin{equation}
		\label{3.1-7}
        (m\rho g^2)_t
        =-u(m\rho g^2)_r-m\rho g^2u_\xi+\frac{2m\rho g^2u}{r}
        =-(m\rho g^2u)_\xi+\frac{2m\rho g^2u}{r}.
	\end{equation}
Multiplying \eqref{3.1-5}--\eqref{3.1-7} by $r^m$, $\frac{1}{2}r^m$, and $\frac{1}{2}r^m$, respectively, summing up, and integrating the resulting equation over $I$, one derives
    \begin{align}
        \label{3.1-8}
        &\ \frac{1}{2}\frac{d}{dt}\int_I\left(2G(\rho)+\rho H^2+m\rho g^2\right)r^m\,dr\nonumber\\
        =& -\int_I (P(\rho)-P(\hat{\rho})) u_\xi r^m\,dr
        +\int_I \rho H^2 u_r r^m\,dr
        +\int_I \frac{m\rho g^2}{r} u r^m\,dr,
	\end{align}
where one has used the fact that
    \begin{equation*}
        -\int_I \left(G(\rho)u+\frac{1}{2}\rho H^2u+\frac{m}{2}\rho g^2u\right)_\xi r^m\,dr=0.
	\end{equation*}
Adding \eqref{3.1-8} to \eqref{3.1-4}, we deduce from \eqref{4.0-1-1113} that
    \begin{equation}
        \label{3.1-8-1216}
        \frac{1}{2}\frac{d}{dt}\int_I\left(\rho u^2+2G(\rho)+\rho H^2+m\rho g^2\right)r^m\,dr
        +\nu\int_I\left(u_r^2+\frac{mu^2}{r^2}\right)r^m\,dr
        =0.
	\end{equation}
Indeed, it follows from \eqref{1.7} and \eqref{th2.1-2} that
    \begin{equation}
        \label{3.1-9-1216}
        \int_I G(\rho_0)r^m\,dr
        =\int_I\left(\rho_0\int_{\hat{\rho}}^{\rho_0}
        \frac{P(s)-P(\hat{\rho})}{s^2}\,ds\right)r^m\,dr
        \leq \max_{\varsigma\in J}|P(\varsigma)-P(\hat{\rho})|
        \int_I\frac{|\rho_0-\hat{\rho}|}{\hat{\rho}}r^m\,dr
        \leq C,
	\end{equation}
where $J=[\min\{\hat{\rho},\al\},\max\{\hat{\rho},\be\}]$.
Integrating \eqref{3.1-8-1216} over $[0,t]$ with $0\leq t\leq T$, and then applying the initial conditions \eqref{th2.1-1}--\eqref{th2.1-2} and the estimate \eqref{3.1-9-1216}, we arrive at the basic energy estimate \eqref{3.1-1}.
This completes the proof of Lemma \ref{le3.1}.
\end{proof}

Next, we show the upper and lower bounds of $g$, which are crucial for establishing pointwise estimates for the density $\rho$.
\begin{Lemma}\label{le3.2}
Under the conditions of Theorem \ref{th2.1}, it holds that
    \begin{equation}
        \label{3.2-1}
        C^{-1}\leq g(r,t)\leq C
	\end{equation}
for $(r,t)\in I\times[0,T]$.
\end{Lemma}

\begin{proof}
For any $r\in I$ and $t>0$, we denote the particle path $y(\tau;r,t)$ by
    \begin{equation}
		\label{3.2-3}
        \begin{cases}
			\ \displaystyle\frac{d}{d\tau}y(\tau;r,t)=u(y(\tau;r,t),\tau),
            \quad 0\leq\tau<t,\\
            \ y(t;r,t)=r.
		\end{cases}
	\end{equation}
It follows from $\eqref{2.9}_4$ that
    \begin{equation*}
        \frac{D}{Dt}g=\frac{u}{r}g,
	\end{equation*}
which implies
    \begin{equation}
        \label{3.2-2}
        g(r,t)=g(y(0;r,t),0)\exp\left\{\int_0^t\frac{u}{r}(y(\tau;r,t),\tau)\,d\tau\right\}.
	\end{equation}
By Cauchy's inequality, \eqref{2.3-2} with $\varphi=u$, and \eqref{3.1-1}, one has
    \begin{align*}
        \left|\int_0^t\frac{u}{r}(y(\tau;r,t),\tau)\,d\tau\right|
        &\leq \left|\int_0^t\frac{1+u^2}{r}(y(\tau;r,t),\tau)\,d\tau\right|
        \leq C+C\int_0^T\|u\|_{L^\infty(I)}^2\,dt\\
        &\leq C+C\int_0^T\int_I\left(u_r^2+\frac{mu^2}{r^2}\right)r^m\,drdt
        \leq C.
	\end{align*}
Substituting the above inequality into \eqref{3.2-2} and utilizing \eqref{th2.1-2}, we derive \eqref{3.2-1} and hence complete the proof of Lemma \ref{le3.2}.
\end{proof}

Motivated by Hoff and Jenssen's ideas in \cite{Hoff-Jenssen2004} for the full compressible Navier-Stokes equations, we then show that the density $\rho$ is bounded from above and below.
\begin{Lemma}\label{le3.3}
Under the conditions of Theorem \ref{th2.1}, it holds that
    \begin{equation}
        \label{3.3-1}
        C^{-1}\leq \rho(r,t)\leq C
	\end{equation}
for $(r,t)\in I\times[0,T]$.
\end{Lemma}

\begin{proof}
Define the effective viscous flux $\mathcal{G}$ by
    \begin{equation}
        \label{4.1-7-1004}
        \mathcal{G}
        \triangleq
        \nu u_{\xi}-P(\rho)+\rho H^2,
	\end{equation}
and denote
    \begin{align}
        \mathcal{R}(r,t)
        &\triangleq\int_a^r\frac{m\rho}{s}\left(u^2-H^2+g^2\right)(s,t)\,ds,\label{3.3-3}\\
        \Psi
        &\triangleq\rho u^2-\mathcal{G}+\mathcal{R},\label{3.3-4}\\
        \Phi(r,t)
        &\triangleq\int_a^r(\rho_0u_0)(s)\,ds-\int_0^t\Psi(r,\tau)\,d\tau.\label{3.3-5}
	\end{align}
Then the equation $\eqref{2.9}_2$ can be rewritten as
    \begin{equation}
        \label{3.3-6}
        (\rho u)_t+\Psi_r=0.
	\end{equation}
It follows from \eqref{3.3-5} and \eqref{3.3-6} that
    \begin{equation}
        \label{3.3-7}
        \Phi_r=\rho u,\quad \Phi_t=-\Psi,
	\end{equation}
and hence \eqref{3.3-4} gives that
    \begin{equation}
        \label{3.3-8}
        \Phi_t+u\Phi_r=\mathcal{G}-\mathcal{R}.
	\end{equation}

\textbf{Step 1:} $\Phi(r,t)\in L^\infty(0,T;L^\infty(I))$.
First, we establish the $L^1$ estimate of $\Phi_r$.
Multiplying \eqref{4.2-6-1102} by $r^m$, and integrating the resulting equation over $I$ by parts, one derives
    \begin{equation*}
        \frac{d}{dt}\int_I \rho r^m\,dr=-\int_I (\rho u)_{\xi} r^m\,dr=0,
	\end{equation*}
which implies
    \begin{equation}
        \label{3.1-10}
        \sup_{0\leq t\leq T} \int_I \rho r^m\,dr
        =\int_I \rho_0 r^m\,dr
        \leq C.
	\end{equation}
By Cauchy's inequality, \eqref{3.1-1}, and \eqref{3.1-10}, we get
    \begin{equation}
        \label{3.3-10}
        \int_I|\rho u|\,dr
        \leq \frac{1}{a^m}\int_I\rho |u|r^m\,dr
        \leq C\left(\int_I\rho u^2r^m\,dr+\int_I\rho r^m\,dr\right)
        \leq C,
	\end{equation}
which, along with \eqref{3.3-7}, yields that
    \begin{equation}
        \label{3.3-11}
        \sup_{0\leq t\leq T}\|\Phi_r\|_{L^1(I)}\leq C.
	\end{equation}
Next, we are devoted to showing that $\Phi\in L^\infty(0,T;L^1(I))$.
It follows from the definition of $\Phi$ (see \eqref{3.3-5}) that
    \begin{align}
        \label{3.3-12}
        &\ \int_I|\Phi|\,dr
        \leq \int_I\left|\int_a^r (\rho_0u_0)(s)\,ds\right|dr
        +\int_I\left|\int_0^t \Psi(r,\tau)\, d\tau\right|dr\nonumber\\
        \leq&\ \int_I\int_a^r |\rho_0u_0|(s)\,dsdr
        +\int_0^t\int_I (\rho u^2)(r,\tau)\,drd\tau
        +\int_0^t\int_I |\mathcal{G}|(r,\tau)\,drd\tau
        +\int_0^t\int_I |\mathcal{R}|(r,\tau)\,drd\tau\nonumber\\
        \triangleq&\ \sum_{i=1}^4 I_i.
	\end{align}
For $I_1$ and $I_2$, utilizing \eqref{3.3-10} and \eqref{3.1-1}, we have
    \begin{equation}
        \label{3.3-13}
        I_1+I_2
        \leq \int_I\int_I |\rho_0u_0|(s)\,dsdr
        +\frac{1}{a^m}\int_0^T\int_I (\rho u^2)(r,t)r^m\,drdt
        \leq C.
	\end{equation}
For $I_3$, employing the definition of $\mathcal{G}$ (see \eqref{4.1-7-1004}), Cauchy's inequality, \eqref{1.7}, and \eqref{3.1-1}, one derives
    \begin{align}
        \label{3.3-14}
        I_3
        \leq&\ \nu\int_0^t\int_I \left|u _r+\frac{mu}{r}\right|\,drd\tau
        +\int_0^t\int_I P(\rho)\,drd\tau
        +\int_0^t\int_I \rho H^2\,drd\tau\nonumber\\
        \leq&\ \frac{C}{a^m}\int_0^T\int_I \left(1+u_r^2+\frac{mu^2}{r^2}+\rho H^2\right)r^m\,drdt
        +\int_0^T\int_I \left(1|_{\{0\leq\rho\leq\tilde{\rho}\}}+1|_{\{\rho>\tilde{\rho}\}}\right)
        P(\rho)\,drdt\nonumber\\
        \leq&\ C
        +\int_0^T\int_I 1|_{\{0\leq\rho\leq\tilde{\rho}\}}
        \max_{0\leq\rho\leq\tilde{\rho}}P(\rho)\,drdt
        +\frac{\tilde{c}}{a^m}\int_0^T\int_I 1|_{\{\rho>\tilde{\rho}\}}
        G(\rho) r^m\,drdt\nonumber\\
        \leq&\ C.
	\end{align}
For $I_4$, we deduce from \eqref{3.3-3} and \eqref{3.1-1} that for $t\in[0,T]$,
    \begin{equation}
        \label{3.3-15}
        |\mathcal{R}(r,t)|
        =\left|\int_a^r\frac{m\rho}{s}\left(u^2-H^2+g^2\right)(s,t)\,ds\right|
        \leq \frac{m}{a^{m+1}}\int_I\rho\left(u^2+H^2+g^2\right)(r,t)r^m\,dr
        \leq C,
	\end{equation}
which immediately implies
    \begin{equation}
        \label{3.3-16}
        I_4\leq C.
	\end{equation}
Plugging \eqref{3.3-13}, \eqref{3.3-14}, and \eqref{3.3-16} into \eqref{3.3-12} yields that
    \begin{equation}
        \label{3.3-17}
        \sup_{0\leq t\leq T}\|\Phi\|_{L^1(I)}\leq C.
	\end{equation}
Since $W^{1,1}(I)\hookrightarrow L^\infty(I)$, one deduces from \eqref{3.3-11} and \eqref{3.3-17} that
    \begin{equation}
        \label{3.3-18}
        \sup_{0\leq t\leq T}\|\Phi\|_{L^\infty(I)}\leq C.
	\end{equation}

\textbf{Step 2:} $\rho(r,t)\in L^\infty(0,T;L^\infty(I))$.
Define
    \begin{equation*}
        \Gamma(\Phi)\triangleq\exp\left\{\frac{\Phi}{\nu}\right\}.
	\end{equation*}
It thus follows from \eqref{3.3-18} that for $(r,t)\in I\times[0,T]$,
    \begin{equation}
        \label{3.3-20}
        C^{-1}\leq \Gamma(\Phi(r,t))\leq C.
	\end{equation}
Using the equations $\eqref{2.9}_1$, \eqref{3.3-8}, and the definition of $\mathcal{G}$ (see \eqref{4.1-7-1004}),
we deduce
    \begin{equation}
        \label{3.3-19-1009-1215}
        \frac{D}{Dt}(\rho\Gamma(\Phi))
        =\dot{\rho}\Gamma(\Phi)+\rho\Gamma(\Phi)\frac{\dot{\Phi}}{\nu}
        =\left(-u_\xi+\frac{\mathcal{G}-\mathcal{R}}{\nu}\right)\rho\Gamma(\Phi)
        =\frac{1}{\nu}\left(-P(\rho)+\rho H^2-\mathcal{R}\right)\rho\Gamma(\Phi).
	\end{equation}
To handle the tricky term $\frac{1}{\nu}\rho H^2\rho\Gamma(\Phi)(\geq0)$ in \eqref{3.3-19-1009-1215}, we utilize the structural identity \eqref{2.10}:
    \begin{equation*}
        \rho Hg^m=1.
	\end{equation*}
In fact, putting the above identity into \eqref{3.3-19-1009-1215} gives
    \begin{equation}
        \label{3.3-19-1009}
        \frac{D}{Dt}(\rho\Gamma(\Phi))
        =\frac{1}{\nu}\left(-P(\rho)+\rho^{-1} g^{-2m}-\mathcal{R}\right)\rho\Gamma(\Phi)
        \leq C(\Gamma(\Phi)+\rho\Gamma(\Phi)),
	\end{equation}
where one has used \eqref{3.2-1}, \eqref{3.3-15}, and the fact that
    \begin{equation*}
        -\frac{1}{\nu}P(\rho)\rho\Gamma(\Phi)\leq0.
	\end{equation*}
Applying Gronwall's inequality to \eqref{3.3-19-1009} gives
    \begin{equation*}
        [\rho\Gamma(\Phi)](r,t)
        \leq C[\rho\Gamma(\Phi)](y(0;r,t),0)
        +C\int_0^t\Gamma(\Phi(y(\tau;r,t),\tau))\,d\tau,
	\end{equation*}
where the particle path $y(\tau;r,t)$ is defined in \eqref{3.2-3}.
Therefore,
    \begin{equation*}
        \rho(r,t)
        \leq C\Gamma(\Phi(r,t))^{-1}[\rho\Gamma(\Phi)](y(0;r,t),0)
        +C\Gamma(\Phi(r,t))^{-1}
        \int_0^t\Gamma(\Phi(y(\tau;r,t),\tau))\,d\tau,
	\end{equation*}
which combined with \eqref{th2.1-2} and \eqref{3.3-20} yields
    \begin{equation}
        \label{3.3-21}
        \rho(r,t)\leq C
	\end{equation}
for $(r,t)\in I\times[0,T]$.

\textbf{Step 3:} $\rho(r,t)^{-1}\in L^\infty(0,T;L^\infty(I))$.
It follows from \eqref{1.7} and \eqref{3.3-21} that for $(r,t)\in I\times[0,T]$,
    \begin{equation}
        \label{3.3-22}
        P(\rho(r,t))\leq C.
	\end{equation}
With the equations $\eqref{2.9}_1$ and \eqref{3.3-8}, a direct calculation gives
    \begin{equation}
        \label{3.3-23}
        \frac{D}{Dt}\left(\frac{1}{\rho\Gamma(\Phi)}\right)
        =-\frac{\dot{\rho}\Gamma(\Phi)+\rho\Gamma(\Phi)
        \frac{\dot{\Phi}}{\nu}}{(\rho\Gamma(\Phi))^2}
        =\frac{P(\rho)-\rho H^2+\mathcal{R}}{\nu\rho\Gamma(\Phi)}
        \leq \frac{C}{\rho\Gamma(\Phi)},
	\end{equation}
where in the last inequality one has used the estimates \eqref{3.3-15}, \eqref{3.3-22}, and the fact that
    \begin{equation*}
        -\frac{\rho H^2}{\nu\rho\Gamma(\Phi)}\leq0.
	\end{equation*}
We thus deduce from \eqref{3.3-23} and Gronwall's inequality that
    \begin{equation*}
        \left[\frac{1}{\rho\Gamma(\Phi)}\right](r,t)
        \leq C\left[\frac{1}{\rho\Gamma(\Phi)}\right](y(0;r,t),0),
	\end{equation*}
i.e.,
    \begin{equation*}
        \frac{1}{\rho(r,t)}
        \leq C\frac{\Gamma(\Phi(r,t))}{[\rho\Gamma(\Phi)](y(0;r,t),0)},
	\end{equation*}
where the particle path $y(\tau;r,t)$ is defined in \eqref{3.2-3}.
The above inequality together with \eqref{th2.1-2} and \eqref{3.3-20} gives
    \begin{equation}
        \label{3.3-24}
        \frac{1}{\rho(r,t)}\leq C
	\end{equation}
for $(r,t)\in I\times[0,T]$.
The desired estimate \eqref{3.3-1} follows from \eqref{3.3-21} and \eqref{3.3-24}.
The proof of Lemma \ref{le3.3} is finished.
\end{proof}

The pointwise bounds of $H$ are derived as a corollary of Lemmas \ref{le2.2}, \ref{le3.2}, and \ref{le3.3}.
\begin{Corollary}\label{coro3.1}
    Under the conditions of Theorem \ref{th2.1}, it holds that
    \begin{equation}
        \label{coro3.1-1}
        C^{-1}\leq H(r,t)\leq C
	\end{equation}
for $(r,t)\in I\times[0,T]$.
\end{Corollary}

\begin{proof}
It follows from the identity \eqref{2.10} in Lemma \ref{le2.2} that
    \begin{equation*}
        H=\rho^{-1}g^{-m},
	\end{equation*}
which, along with the upper and lower bounds of $g$ and $\rho$ in Lemmas \ref{le3.2}--\ref{le3.3}, leads to \eqref{coro3.1-1}.
This completes the proof of Corollary \ref{coro3.1}.
\end{proof}

\section{Higher-order energy estimates}\label{sec4}
In this section, we assume that $(\rho,u,H,g)(r,t)$ is the classical solution to the initial-boundary value problem \eqref{2.9}--\eqref{2.9-1} in $I\times(0,T]$ for some $T>0$.
Based on the pointwise estimates on the density and the deformation gradient obtained in Section \ref{sec3}, we shall establish some higher-order a priori estimates for $(\rho,u,H,g)(r,t)$ to guarantee the global extension of the local classical solution.
In what follows, we let $C>0$ be some generic constant depending only on $T$, $n$, $a$, $b$, $\al$, $\be$, $\mu$, $\la$, $\hat{\rho}$, $\tilde{\rho}$, $\tilde{c}$, $P$, $P'$, $P''$, $\|r^{\frac{m}{2}}\rho_0\|_{H^2(I)}$, $\|r^{\frac{m}{2}}u_0\|_{H^2(I)}$, $\|r^{\frac{m}{2}}H_0\|_{H^2(I)}$, and $\|r^{\frac{m}{2}}g_0\|_{H^2(I)}$.

We start with the $L^2$ estimate of $r^{\frac{m}{2}}u_r$.
\begin{Lemma}\label{le4.1}
Under the conditions of Theorem \ref{th2.1}, it holds that
    \begin{equation}
        \label{4.1-1}
        \sup_{0\leq t\leq T} \int_I\left(u_r^2+\frac{mu^2}{r^2}\right)r^m\,dr
        +\int_0^T\int_I\rho\dot{u}^2r^m\,drdt
        \leq C.
	\end{equation}
\end{Lemma}

\begin{proof}
We first rewrite the equation $\eqref{2.9}_2$ as
    \begin{equation}
		\label{2.9-0922}
            \rho \dot{u}+P_r
            =\nu\left(u _r+\frac{mu}{r}\right)_r
            +(\rho H^2)_r+\frac{m\rho(H^2-g^2)}{r}.
	\end{equation}
Then, multiplying \eqref{2.9-0922} by $u_t r^m$, integrating the resulting equation over $I$ by parts, and using \eqref{4.0-1-1113}, we get
    \begin{align}
		\label{4.1-2}
        &\ \frac{\nu}{2}\frac{d}{dt}
        \int_I\left(u_r^2+\frac{mu^2}{r^2}\right)r^m\,dr
        +\int_I\rho\dot{u}^2r^m\,dr\nonumber\\
        =&\ \int_I\rho\dot{u}uu_rr^m\,dr
        +\int_I Pu_{\xi t}r^m\,dr
        -\int_I(\rho H^2)u_{\xi t}r^m\,dr
        +m\int_I\frac{\rho (H^2-g^2)}{r}u_tr^m\,dr
        \nonumber\\
        =&\
        \frac{d}{dt}\int_I(P-\rho H^2)u_{\xi}r^m\,dr
        +\int_I\rho\dot{u}uu_rr^m\,dr
        -\int_I P_tu_\xi r^m\,dr
        +\int_I(\rho H^2)_tu_\xi r^m\,dr\nonumber\\
        &\ +\int_I\frac{m\rho(H^2-g^2)}{r}\dot{u}r^m\,dr
        -\int_I\frac{m\rho(H^2-g^2)}{r}uu_rr^m\,dr\nonumber\\
        \triangleq&\
        \frac{d}{dt}\int_I(P-\rho H^2)u_{\xi}r^m\,dr
        +\sum_{i=1}^5 J_i.
	\end{align}
For $J_1$, employing \eqref{3.3-1}, H\"{o}lder's and Cauchy's inequalities, one has
    \begin{align}
		\label{4.1-3}
        J_1
        \leq C\left\|\rho^{\frac{1}{2}}u\right\|_{L^\infty(I)}
        \left(\int_I\rho\dot{u}^2r^m\,dr\right)^{\frac{1}{2}}
        \left(\int_I u_r^2r^m\,dr\right)^{\frac{1}{2}}
        \leq \va\int_I\rho\dot{u}^2r^m\,dr
        +C(\va)\|u\|_{L^\infty(I)}^2\int_I u_r^2r^m\,dr.
	\end{align}
For $J_2$, multiplying $\eqref{2.9}_1$ by $P'(\rho)$ gives
    \begin{equation}
		\label{4.1-4}
        P_t
        =-uP_r-P'(\rho)\rho u_\xi
        =-(Pu)_\xi-\left(P'(\rho)\rho-P\right)u_\xi.
	\end{equation}
With the equation \eqref{4.1-4}, applying integration by parts, H\"{o}lder's inequality, \eqref{1.7}, and \eqref{3.3-1}, we deduce
    \begin{align}
		\label{4.1-5}
        J_2
        &=-\int_I Pu u_{\xi r} r^m\,dr
        +\int_I\left(P'(\rho)\rho-P\right)u_\xi^2 r^m\,dr\nonumber\\
        &\leq -\int_I Pu u_{\xi r} r^m\,dr
        +C\left\|P'(\rho)\rho-P\right\|_{L^\infty(I)}
        \int_I\left(u_r+\frac{mu}{r}\right)^2 r^m\,dr\nonumber\\
        &\leq -\int_I Pu u_{\xi r} r^m\,dr
        +C\int_I\left(u_r^2+\frac{mu^2}{r^2}\right)r^m\,dr.
	\end{align}
For $J_3$,
by the equation \eqref{3.1-6}, integration by parts, H\"{o}lder's and Cauchy's inequalities, \eqref{3.3-1}, and \eqref{coro3.1-1}, we derive
    \begin{align}
		\label{4.1-7}
        J_3
        &=\int_I\rho H^2u u_{\xi r} r^m\,dr
        +2\int_I\rho H^2u_ru_\xi r^m\,dr\nonumber\\
        &\leq \int_I\rho H^2u u_{\xi r} r^m\,dr
        +C\left\|\rho H^2\right\|_{L^\infty(I)}
        \int_I u_r\left(u_r+\frac{mu}{r}\right)r^m\,dr\nonumber\\
        &\leq \int_I\rho H^2u u_{\xi r} r^m\,dr
        +C\int_I\left(u_r^2+\frac{mu^2}{r^2}\right)r^m\,dr.
	\end{align}
One thus deduces from \eqref{4.1-7-1004}, \eqref{4.1-5}, and \eqref{4.1-7} that
    \begin{align}
		\label{4.1-8}
        J_2+J_3
        &\leq -\frac{1}{\nu}\int_I(P-\rho H^2)u (\mathcal{G}+P-\rho H^2)_r r^m\,dr
        +C\int_I\left(u_r^2+\frac{mu^2}{r^2}\right)r^m\,dr\nonumber\\
        &= -\frac{1}{\nu}\int_I(P-\rho H^2)u \mathcal{G}_r r^m\,dr
        -\frac{1}{2\nu}\int_I\left[(P-\rho H^2)^2\right]_ru r^m\,dr
        +C\int_I\left(u_r^2+\frac{mu^2}{r^2}\right)r^m\,dr.
	\end{align}
Indeed, it follows from the equation \eqref{2.9-0922} that
    \begin{equation}
		\label{4.1-9}
        \mathcal{G}_r=\rho \dot{u}-\frac{m\rho(H^2-g^2)}{r}.
	\end{equation}
Employing the equation \eqref{4.1-9}, H\"{o}lder's and Cauchy's inequalities, \eqref{1.7}, \eqref{4.0-1-1113}, \eqref{3.1-1}, \eqref{3.2-1}, \eqref{3.3-1}, and \eqref{coro3.1-1}, we can estimate the first and second terms on the right-hand side of \eqref{4.1-8} as follows:
    \begin{align}
		\label{4.1-10}
         & -\frac{1}{\nu}\int_I(P-\rho H^2)u \mathcal{G}_r r^m\,dr\nonumber\\
        =& -\frac{1}{\nu}\int_I(P-\rho H^2)u \rho \dot{u}r^m\,dr
        +\frac{1}{\nu}\int_I(P-\rho H^2)u \frac{m\rho(H^2-g^2)}{r} r^m\,dr\nonumber\\
        \leq&\ C\left\|P-\rho H^2\right\|_{L^\infty(I)}
        \left(\int_I \rho u^2r^m\,dr\right)^{\frac{1}{2}}
        \left(\int_I \rho \dot{u}^2r^m\,dr\right)^{\frac{1}{2}}\nonumber\\
        &\ +C
        \left\|P-\rho H^2\right\|_{L^\infty(I)}
        \left(\|H\|_{L^\infty(I)}+\|g\|_{L^\infty(I)}\right)
        \int_I \rho\left(u^2+H^2+g^2\right)r^m\,dr
        \nonumber\\
        \leq&\ \va\int_I \rho \dot{u}^2r^m\,dr
        +C(\va)\int_I \rho \left(u^2+H^2+g^2\right)r^m\,dr
        \nonumber\\
        \leq&\ \va\int_I \rho \dot{u}^2r^m\,dr+C(\va),
	\end{align}
and
    \begin{align}
		\label{4.1-11}
        -\frac{1}{2\nu}\int_I\left[(P-\rho H^2)^2\right]_ru r^m\,dr
        &=\frac{1}{2\nu}\int_I(P-\rho H^2)^2u_\xi r^m\,dr\nonumber\\
        &\leq C\left\|P-\rho H^2\right\|_{L^\infty(I)}^2
        \int_I\left(1+\left(u_r+\frac{mu}{r}\right)^2\right) r^m\,dr\nonumber\\
        &\leq C\int_I\left(u_r^2+\frac{mu^2}{r^2}\right)r^m\,dr+C.
	\end{align}
Putting \eqref{4.1-10} and \eqref{4.1-11} into \eqref{4.1-8} gives
    \begin{equation}
		\label{4.1-12}
        J_2+J_3
        \leq \va\int_I \rho \dot{u}^2r^m\,dr
        +C(\va)\left(1+\int_I\left(u_r^2+\frac{mu^2}{r^2}\right)r^m\,dr\right).
	\end{equation}
For $J_4$ and $J_5$, by H\"{o}lder's and Cauchy's inequalities, \eqref{3.1-1}, \eqref{3.2-1}, \eqref{3.3-1}, and \eqref{coro3.1-1}, we have
    \begin{equation}
		\label{4.1-13}
        J_4
        \leq C\left(\|H\|_{L^\infty(I)}+\|g\|_{L^\infty(I)}\right)
        \left(\int_I \rho\left(H^2+g^2\right)r^m\,dr\right)^{\frac{1}{2}}
        \left(\int_I \rho \dot{u}^2r^m\,dr\right)^{\frac{1}{2}}
        \leq \va\int_I \rho \dot{u}^2r^m\,dr
        +C(\va),
	\end{equation}
and
    \begin{equation}
		\label{4.1-14}
        J_5
        \leq C\left\|\rho^{\frac{1}{2}}\left(H^2+g^2\right)\right\|_{L^\infty(I)}
        \int_I \left(\rho u^2+u_r^2\right)r^m\,dr
        \leq C\int_I u_r^2r^m\,dr+C.
	\end{equation}
Substituting \eqref{4.1-3} and \eqref{4.1-12}--\eqref{4.1-14} into \eqref{4.1-2}, and choosing $\va>0$ suitably small, we obtain
    \begin{equation}
		\label{4.1-15}
        \Theta'(t)+\int_I\rho\dot{u}^2r^m\,dr
        \leq C\left(1+\|u\|_{L^\infty(I)}^2\right)
        \int_I\left(u_r^2+\frac{mu^2}{r^2}\right)r^m\,dr+C,
	\end{equation}
where
    \begin{equation*}
		\Theta(t)\triangleq\int_I\left[\nu\left(u_r^2+\frac{mu^2}{r^2}\right)
        -2(P-\rho H^2)u_{\xi}\right]r^m\,dr.
	\end{equation*}
It follows from Cauchy's inequality, \eqref{1.7}, \eqref{3.3-1}, and \eqref{coro3.1-1} that
    \begin{align*}
		\left|\int_I-2(P-\rho H^2)u_{\xi}r^m\,dr\right|
        &\leq2\int_I\left|P-\rho H^2\right|\left|u_r+\frac{mu}{r}\right|r^m\,dr\\
        &\leq \frac{\nu}{2}\int_I\left(u_r^2+\frac{mu^2}{r^2}\right)r^m\,dr
        +C\int_I(P-\rho H^2)^2r^m\,dr\\
        &\leq \frac{\nu}{2}\int_I\left(u_r^2+\frac{mu^2}{r^2}\right)r^m\,dr
        +C,
	\end{align*}
which implies
    \begin{equation}
		\label{4.1-16}
        \frac{\nu}{2}\int_I\left(u_r^2+\frac{mu^2}{r^2}\right)r^m\,dr-C
        \leq\Theta(t)
        \leq \frac{3\nu}{2}\int_I\left(u_r^2+\frac{mu^2}{r^2}\right)r^m\,dr+C.
	\end{equation}
Integrating \eqref{4.1-15} over $[0,t]$ with $0\leq t\leq T$, and using the estimate \eqref{4.1-16}, we obtain
    \begin{align*}
        \int_I\left(u_r^2+\frac{mu^2}{r^2}\right)r^m\,dr
        +\int_0^t\int_I\rho\dot{u}^2r^m\,drd\tau
        &\leq C\Theta(t)
        +C\int_0^t\int_I\rho\dot{u}^2r^m\,drd\tau+C\\
        &\leq C\int_0^t\left(1+\|u\|_{L^\infty(I)}^2\right)
        \int_I\left(u_r^2+\frac{mu^2}{r^2}\right)r^m\,drd\tau
        +C,
	\end{align*}
which gives \eqref{4.1-1} after using Gronwall's inequality and the following estimate
    \begin{equation*}
        \int_0^T\|u\|_{L^\infty(I)}^2\,dt
        \leq C\int_0^T\int_I\left(u_r^2+\frac{mu^2}{r^2}\right)r^m\,drdt
        \leq C
	\end{equation*}
due to \eqref{2.3-2} with $\varphi=u$ and \eqref{3.1-1}.
The proof of Lemma \ref{le4.1} is completed.
\end{proof}

By means of the effective viscous flux $\mathcal{G}$ (see \eqref{4.1-7-1004}), we can estimate the $L^2(0,T;L^\infty(I))$ norm of $u_r$, and then obtain the $L^2$ bound for $(r^{\frac{m}{2}}\rho_r,r^{\frac{m}{2}}H_r,r^{\frac{m}{2}}g_r)$.
\begin{Lemma}\label{le4.2}
Under the conditions of Theorem \ref{th2.1}, it holds that
    \begin{equation}
        \label{4.2-0}
        \sup_{0\leq t\leq T} \|u\|_{L^\infty(I)}
        +\int_0^T\|u_r\|_{L^\infty(I)}^2\,dt
        \leq C,
	\end{equation}
and
    \begin{equation}
        \label{4.2-1}
        \sup_{0\leq t\leq T} \int_I\left(\rho_r^2+H_r^2+g_r^2
        +\rho_t^2+H_t^2+g_t^2\right)r^m\,dr
        +\int_0^T\int_I u_{rr}^2r^m\,drdt
        \leq C.
	\end{equation}
\end{Lemma}

\begin{proof}
It follows from the inequality \eqref{2.3-2} (with $\varphi=u$) and the estimate \eqref{4.1-1} that
    \begin{equation}
		\label{4.1-0-1}
        \sup_{0\leq t\leq T}\|u\|_{L^\infty(I)}
        \leq C\sup_{0\leq t\leq T}
        \left(\int_I\left(u_r^2+\frac{mu^2}{r^2}\right)r^m\,dr\right)^{\frac{1}{2}}
        \leq C.
	\end{equation}
Moreover, by \eqref{4.1-7-1004}, \eqref{4.1-9}, and H\"{o}lder's inequality, we obtain
    \begin{align}
        \label{4.2-2}
        &\ \sup_{0\leq t\leq T} \int_I\mathcal{G}^2r^m\,dr
        +\int_0^T\int_I\mathcal{G}_r^2r^m\,drdt\nonumber\\
        =&\ \sup_{0\leq t\leq T} \int_I\left[\nu \left(u_r+\frac{mu}{r}\right)-P+\rho H^2\right]^2r^m\,dr
        +\int_0^T\int_I\left[\rho \dot{u}-\frac{m\rho(H^2-g^2)}{r}\right]^2r^m\,drdt\nonumber\\
        \leq&\ C\sup_{0\leq t\leq T} \int_I\left(u_r^2+\frac{mu^2}{r^2}+P^2+\rho^2 H^4\right)r^m\,dr\nonumber\\
        &\ +C\sup_{0\leq t\leq T}\left[\|\rho\|_{L^\infty(I)}
        \left(1+\|H\|_{L^\infty(I)}^2+\|g\|_{L^\infty(I)}^2\right)\right]
        \int_0^T\int_I\rho\left(\dot{u}^2+H^2+g^2\right)r^m\,drdt\nonumber\\
        \leq&\ C,
	\end{align}
where in the last inequality we have used \eqref{1.7}, \eqref{3.1-1}, \eqref{3.2-1}, \eqref{3.3-1}, \eqref{coro3.1-1}, and \eqref{4.1-1}.
The estimate \eqref{4.2-2} and the inequality \eqref{2.3-1} (with $\varphi=\mathcal{G}$) yield
    \begin{equation}
        \label{4.2-3-0}
        \int_0^T\|\mathcal{G}\|_{L^\infty(I)}^2\,dt
        \leq C\int_0^T\int_I\left(\mathcal{G}^2+\mathcal{G}_r^2\right)r^m\,drdt
        \leq C.
	\end{equation}
We then utilize \eqref{4.1-7-1004} to obtain
    \begin{align*}
        u_r^2
        = \left(u_\xi-\frac{mu}{r}\right)^2
        \leq 2u_\xi^2+\frac{2m^2u^2}{r^2}
        \leq \frac{2}{\nu^2}\left(\mathcal{G}+P-\rho H^2\right)^2+\frac{2m^2u^2}{a^2}
        \leq C\left(\mathcal{G}^2+P^2+\rho^2 H^4+u^2\right),
	\end{align*}
which combined with \eqref{1.7}, \eqref{3.3-1}, \eqref{coro3.1-1}, \eqref{4.1-0-1}, and \eqref{4.2-3-0} gives
    \begin{equation}
        \label{4.2-3}
        \int_0^T\|u_r\|_{L^\infty(I)}^2\,dt
        \leq C\int_0^T\left(\|\mathcal{G}\|_{L^\infty(I)}^2
        +\|P\|_{L^\infty(I)}^2
        +\|\rho H^2\|_{L^\infty(I)}^2
        +\|u\|_{L^\infty(I)}^2\right)\,dt
        \leq C.
	\end{equation}
The estimate \eqref{4.2-0} thus follows from \eqref{4.1-0-1} and \eqref{4.2-3}.

Differentiating $\eqref{2.9}_4$ with respect to $r$ leads to
    \begin{equation}
		\label{4.2-7-1028}
        g_{rt}+ug_{rr}+\left(u_r-\frac{u}{r}\right)g_r-\left(\frac{u}{r}\right)_rg=0.
	\end{equation}
Multiplying \eqref{4.2-7-1028} by $g_rr^m$, integrating the resulting equation over $I$ by parts, and utilizing H\"{o}lder's and Cauchy's inequalities, \eqref{3.2-1}, \eqref{4.1-1}, and \eqref{4.1-0-1}, we deduce
    \begin{align}
		\label{4.2-4}
        \frac{1}{2}\frac{d}{dt}\int_I g_r^2r^m\,dr
        &= -\int_I\left[ug_{rr}
        +\left(u_r-\frac{u}{r}\right)g_r
        -\left(\frac{u}{r}\right)_rg
        \right]g_rr^m\,dr\nonumber\\
        &= -\int_I\left[\left(-\frac{1}{2}u_\xi+u_r-\frac{u}{r}\right)g_r
        -\frac{u_rr-u}{r^2}g\right]g_rr^m\,dr\nonumber\\
        &\leq C\int_I\left[
        \left(\left|u_r+\frac{mu}{r}\right|+|u_r|+|u|\right)|g_r|
        +\left(|u_r|+\frac{|u|}{r}\right)g
        \right]|g_r|r^m\,dr\nonumber\\
        &\leq C\left(1+\|u_r\|_{L^\infty(I)}+\|u\|_{L^\infty(I)}\right)
        \int_I g_r^2r^m\,dr
        +C\|g\|_{L^\infty(I)}^2\int_I\left(u_r^2+\frac{mu^2}{r^2}\right)r^m\,dr\nonumber\\
        &\leq C\left(1+\|u_r\|_{L^\infty(I)}\right)
        \int_I g_r^2r^m\,dr+C,
	\end{align}
where in the second identity we have used
    \begin{equation}
        \label{4.2-4-1028}
        -\int_I uh_{r}h r^m\,dr
        =-\frac{1}{2}\int_I u\left(h^2\right)_rr^m\,dr
        =\frac{1}{2}\int_I u_\xi h^2r^m\,dr
	\end{equation}
with $h=g_r$.
Applying Gronwall's inequality to \eqref{4.2-4}, and then employing \eqref{4.2-3}, one gets
    \begin{equation}
        \label{4.2-5}
        \sup_{0\leq t\leq T} \int_I g_r^2r^m\,dr
        \leq C.
	\end{equation}
Moreover, it follows from the equation $\eqref{2.9}_4$, H\"{o}lder's inequality, the estimates \eqref{3.2-1}, \eqref{4.1-0-1}, and \eqref{4.2-5} that for any $t\in[0,T]$,
    \begin{equation*}
        \int_I g_t^2r^m\,dr
        =\int_I\left(-ug_r+\frac{u}{r}g\right)^2r^m\,dr
        \leq C\|u\|_{L^\infty}^2\int_I\left(g_r^2+g^2\right)r^m\,dr
        \leq C.
	\end{equation*}

We rewrite the equation $\eqref{2.9}_1$ as follows:
    \begin{equation}
		\label{4.2-6}
            \rho_t+u\rho_r+\rho u_\xi=0.
	\end{equation}
Differentiating \eqref{4.2-6} with respect to $r$, we get
    \begin{equation}
		\label{4.2-6-1}
            \rho_{rt}+u\rho_{rr}+(u_r+u_\xi)\rho_r+\rho u_{\xi r}=0.
	\end{equation}
Multiplying \eqref{4.2-6-1} by $\rho_rr^m$, and integrating the resulting equation over $I$ by parts, by H\"{o}lder's and Cauchy's inequalities, \eqref{1.7}, \eqref{3.3-1}, \eqref{coro3.1-1}, and \eqref{4.1-0-1}, one has
    \begin{align}
		\label{4.2-7}
        \frac{1}{2}\frac{d}{dt}\int_I\rho_r^2r^m\,dr
        =& -\int_I\left[u\rho_{rr}+(u_r+u_\xi)\rho_r+\rho u_{\xi r}\right]\rho_rr^m\,dr\nonumber\\
        =& -\int_I\left[\left(u_r+\frac{1}{2}u_\xi\right)\rho_r +\frac{1}{\nu}\rho\left(\mathcal{G}+P-\rho H^2\right)_r\right]\rho_rr^m\,dr\nonumber\\
        \leq&\ C\int_I\left[\left(|u_r|+\left|u_r+\frac{mu}{r}\right|\right)|\rho_r|
        +\rho\left(|\mathcal{G}_r|+|P'(\rho)||\rho_r|
        +|\rho_r|H^2+\rho H|H_r|\right)\right]|\rho_r|r^m\,dr\nonumber\\
        \leq&\ C\left(1+\|u_r\|_{L^\infty(I)}+\|u\|_{L^\infty(I)}
        +\left\|\rho P'(\rho)\right\|_{L^\infty(I)}+\left\|\rho H^2\right\|_{L^\infty(I)}\right)
        \int_I\rho_r^2r^m\,dr\nonumber\\
        &\ +C\left(\|\rho\|_{L^\infty}^2+
        \left\|\rho^2H\right\|_{L^\infty}^2\right)
        \int_I\left(\mathcal{G}_r^2+H_r^2\right)r^m\,dr\nonumber\\
        \leq&\ C\left(1+\|u_r\|_{L^\infty(I)}\right)
        \int_I\rho_r^2r^m\,dr+C\int_I\left(\mathcal{G}_r^2+H_r^2\right)r^m\,dr,
	\end{align}
where in the second identity we have used \eqref{4.1-7-1004} and \eqref{4.2-4-1028} with $h=\rho_r$.

Indeed, it follows from \eqref{4.1-7-1004} that
    \begin{equation*}
        u_{rr}
        =\left(u_\xi-\frac{mu}{r}\right)_r
        =\frac{1}{\nu}\left(\mathcal{G}+P-\rho H^2\right)_r
        -\left(\frac{mu}{r}\right)_r
        =\frac{1}{\nu}\left(\mathcal{G}_r+P'(\rho)\rho_r-\rho_r H^2-2\rho HH_r\right)
        -m\frac{u_rr-u}{r^2},
	\end{equation*}
which, along with H\"{o}lder's inequality, \eqref{1.7}, \eqref{3.3-1}, \eqref{coro3.1-1}, and \eqref{4.1-1}, implies
    \begin{align}
        \label{4.2-8-0}
        \int_I u_{rr}^2r^m\,dr
        \leq&\ C\int_I\left(|\mathcal{G}_r|+|P'(\rho)||\rho_r|
        +|\rho_r|H^2+\rho H|H_r|
        +|u_r|+\frac{m|u|}{r}\right)^2r^m\,dr\nonumber\\
        \leq&\ C\left(1+
        \left\|P'(\rho)\right\|_{L^\infty(I)}^2+\|H\|_{L^\infty(I)}^4
        +\|\rho H\|_{L^\infty(I)}^2\right)
        \int_I\left(\mathcal{G}_r^2+\rho_r^2+H_r^2
        +u_r^2+\frac{mu^2}{r^2}\right)r^m\,dr\nonumber\\
        \leq&\ C\int_I\left(\mathcal{G}_r^2+\rho_r^2+H_r^2\right)r^m\,dr+C.
	\end{align}
Differentiating $\eqref{2.9}_3$ with respect to $r$ leads to
    \begin{equation}
		\label{4.2-8-1028}
        H_{rt}+uH_{rr}-u_{rr}H=0.
	\end{equation}
Multiplying \eqref{4.2-8-1028} by $H_rr^m$, integrating the resulting equation over $I$ by parts,
and applying H\"{o}lder's and Cauchy's inequalities, \eqref{coro3.1-1}, \eqref{4.1-0-1}, and \eqref{4.2-8-0}, we derive
    \begin{align}
		\label{4.2-8}
        \frac{1}{2}\frac{d}{dt}\int_I H_r^2r^m\,dr
        =& -\int_I(uH_{rr}-u_{rr}H)H_rr^m\,dr
        = \int_I\left(\frac{1}{2}u_\xi H_r +u_{rr}H\right)H_rr^m\,dr\nonumber\\
        \leq&\ C\int_I \left(\left|u_r+\frac{mu}{r}\right||H_r|
        +|u_{rr}|H\right)|H_r|r^m\,dr\nonumber\\
        \leq&\ C\left(1+\|u_r\|_{L^\infty(I)}+\|u\|_{L^\infty(I)}\right)
        \int_I H_r^2r^m\,dr
        +C\|H\|_{L^\infty(I)}^2\int_I u_{rr}^2r^m\,dr\nonumber\\
        \leq&\ C\left(1+\|u_r\|_{L^\infty(I)}\right)\int_I H_r^2r^m\,dr
        +C\int_I\left(\mathcal{G}_r^2+\rho_r^2\right)r^m\,dr+C,
	\end{align}
where in the second identity we have used \eqref{4.2-4-1028} with $h=H_r$.

Adding \eqref{4.2-8} to \eqref{4.2-7} gives
    \begin{equation*}
        \frac{1}{2}\frac{d}{dt}\int_I\left(\rho_r^2+H_r^2\right)r^m\,dr
        \leq C\left(1+\|u_r\|_{L^\infty(I)}\right)
        \int_I\left(\rho_r^2+H_r^2\right)r^m\,dr
        +C\int_I\mathcal{G}_r^2r^m\,dr+C,
	\end{equation*}
which combined with Gronwall's inequality, \eqref{4.2-2}, and \eqref{4.2-3} yields
    \begin{equation}
        \label{4.2-9}
        \sup_{0\leq t\leq T} \int_I\left(\rho_r^2+H_r^2\right)r^m\,dr
        \leq C.
	\end{equation}
It immediately follows from \eqref{4.2-2}, \eqref{4.2-8-0}, and \eqref{4.2-9} that
    \begin{equation*}
        \int_0^T\int_I u_{rr}^2r^m\,drdt
        \leq C.
	\end{equation*}
Moreover, utilizing the equations \eqref{4.2-6} and $\eqref{2.9}_3$, H\"{o}lder's inequality, the estimates \eqref{3.3-1}, \eqref{coro3.1-1}, \eqref{4.1-1}, \eqref{4.1-0-1}, and \eqref{4.2-9}, we deduce that for any $t\in[0,T]$,
    \begin{align*}
        \int_I\left(\rho_t^2+H_t^2\right)r^m\,dr
        &=\int_I\left[(u\rho_r+\rho u_\xi)^2+(uH_r-u_rH)^2\right]r^m\,dr\\
        &\leq C\int_I\left[u^2\rho_r^2+\rho^2\left(u_r+\frac{mu}{r}\right)^2
        +u^2H_r^2+u_r^2H^2\right]r^m\,dr\\
        &\leq C\left(\|u\|_{L^\infty}^2+\|\rho\|_{L^\infty}^2+\|H\|_{L^\infty}^2\right)
        \int_I\left(\rho_r^2+u_r^2+\frac{mu^2}{r^2}+H_r^2\right)r^m\,dr\\
        &\leq C.
	\end{align*}
This completes the proof of Lemma \ref{le4.2}.
\end{proof}

In the following lemma, we establish the $L^2$ estimates for $r^{\frac{m}{2}}\rho^{\frac{1}{2}} u_t$ and $r^{\frac{m}{2}}u_{rr}$.
\begin{Lemma}\label{le4.3}
Under the conditions of Theorem \ref{th2.1}, it holds that
    \begin{equation}
        \label{4.3-1}
        \sup_{0\leq t\leq T}\int_I\left(\rho u_t^2+u_{rr}^2\right)r^m\,dr
        +\int_0^T\int_I\left(u_{rt}^2+\frac{mu_t^2}{r^2}\right)r^m\,drdt
        \leq C,
	\end{equation}
and hence
    \begin{equation}
        \label{4.3-1-1}
        \sup_{0\leq t\leq T} \|u_r\|_{L^\infty(I)}
        +\int_0^T\|u_t\|_{L^\infty(I)}^2\,dt
        \leq C.
	\end{equation}
\end{Lemma}

\begin{proof}
Differentiating the equation \eqref{3.1-3} with respect to $t$ yields
    \begin{equation}
        \label{4.3-2}
        \rho u_{tt}+\rho uu_{rt}-\nu\left(u _r+\frac{mu}{r}\right)_{rt}
        =-\rho_t(u_t+uu_r)-\rho u_tu_r-P_{rt}
        +(\rho H^2)_{\xi t}
        -\frac{m\rho_t g^2}{r}-\frac{2m\rho gg_t}{r}.
	\end{equation}
Multiplying \eqref{4.3-2} by $u_tr^m$, integrating the resulting equation over $I$ by parts, and then using \eqref{4.0-1-1113}--\eqref{4.0-2-1113}, we have
     \begin{align}
		\label{4.3-3}
        &\ \frac{1}{2}\frac{d}{dt}\int_I\rho u_t^2r^m\,dr
        +\nu\int_I\left(u_{rt}^2+\frac{mu_t^2}{r^2}\right)r^m\,dr\nonumber\\
        =&\ \int_I(\rho u)_{\xi}(u_t+uu_r)u_tr^m\,dr
        -\int_I\rho u_tu_ru_tr^m\,dr
        -\int_I P_{rt}u_tr^m\,dr\nonumber\\
        &\ +\int_I(\rho H^2)_{\xi t}u_tr^m\,dr
        +\int_I(\rho u)_\xi\frac{m u_tg^2}{r}r^m\,dr
        -\int_I\frac{2m\rho gg_t}{r}u_tr^m\,dr
        \nonumber\\
        =& -\int_I\rho u[(u_t+uu_r)u_t]_rr^m\,dr
        -\int_I\rho u_tu_ru_tr^m\,dr
        +\int_I P_{t}u_{\xi t}r^m\,dr\nonumber\\
        &\ -\int_I(\rho H^2)_{t}u_{rt}r^m\,dr
        -\int_I\rho u\left(\frac{m u_tg^2}{r}\right)_rr^m\,dr
        -\int_I\frac{2m\rho gg_t}{r}u_tr^m\,dr
        \nonumber\\
        \triangleq&\ \sum_{i=1}^6 K_i.
	\end{align}
For $K_1$ and $K_2$, one deduces from H\"{o}lder's and Cauchy's inequalities, \eqref{3.3-1}, \eqref{4.1-1}, and \eqref{4.2-0} that
    \begin{align}
		\label{4.3-4}
        K_1
        \leq&\ C\int_I \rho|u|
        \left[|u_{rt}|(|u_t|+|u||u_r|)
        +|u_t|(u_r^2+|u||u_{rr}|)\right]r^m\,dr\nonumber\\
        \leq&\ C\left(\int_I u_{rt}^2r^m\,dr\right)^{\frac{1}{2}}
        \left[
        \left\|\rho^{\frac{1}{2}}u\right\|_{L^\infty}\left(\int_I \rho u_{t}^2r^m\,dr\right)^{\frac{1}{2}}
        +\left\|\rho u^2\right\|_{L^\infty}\left(\int_I u_{r}^2r^m\,dr\right)^{\frac{1}{2}}\right]
        \nonumber\\
        &\ +C\left\|\rho^{\frac{1}{2}}u\right\|_{L^\infty}
        \left(\int_I \rho u_{t}^2r^m\,dr\right)^{\frac{1}{2}}
        \left[\|u_r\|_{L^\infty}\left(\int_I u_r^2r^m\,dr\right)^{\frac{1}{2}}
        +\left\|u\right\|_{L^\infty}\left(\int_I u_{rr}^2r^m\,dr\right)^{\frac{1}{2}}\right]
        \nonumber\\
        \leq&\ \va\int_I u_{rt}^2r^m\,dr
        +C(\va)\left(1+\|u_r\|_{L^\infty(I)}^2
        +\int_I \left(\rho u_{t}^2+u_{rr}^2\right)r^m\,dr\right),
	\end{align}
and
    \begin{equation}
		\label{4.3-5}
        K_2
        \leq C\|u_r\|_{L^\infty(I)}\int_I \rho u_{t}^2r^m\,dr.
	\end{equation}
For $K_3$ and $K_4$, employing H\"{o}lder's and Cauchy's inequalities, \eqref{1.7}, \eqref{3.3-1}, \eqref{coro3.1-1}, and \eqref{4.2-1}, we obtain
    \begin{align}
		\label{4.3-6}
        K_3
        &= \int_I P'(\rho)\rho_{t}\left(u_{rt}+\frac{mu_t}{r}\right)r^m\,dr\nonumber\\
        &\leq C\left\|P'(\rho)\right\|_{L^\infty(I)}
        \left(\int_I \rho_{t}^2r^m\,dr\right)^{\frac{1}{2}}
        \left(\int_I \left(u_{rt}^2+\frac{mu_t^2}{r^2}\right)r^m\,dr\right)^{\frac{1}{2}}\nonumber\\
        &\leq \va\int_I\left(u_{rt}^2+\frac{mu_t^2}{r^2}\right)r^m\,dr+C(\va),
	\end{align}
and
    \begin{align}
		\label{4.3-7}
        K_4
        &\leq C\int_I \left(|\rho_t|H^2+\rho H|H_t|\right)|u_{rt}|r^m\,dr\nonumber\\
        &\leq C\left(\|H\|_{L^\infty(I)}^2
        +\|\rho H\|_{L^\infty(I)}\right)
        \left(\int_I \left(\rho_{t}^2+H_{t}^2\right)r^m\,dr\right)^{\frac{1}{2}}
        \left(\int_I u_{r t}^2r^m\,dr\right)^{\frac{1}{2}}\nonumber\\
        &\leq \va\int_I u_{rt}^2r^m\,dr+C(\va).
	\end{align}
For $K_5$ and $K_6$, applying H\"{o}lder's and Cauchy's inequalities, \eqref{3.1-1}, \eqref{3.2-1}, \eqref{3.3-1}, \eqref{4.2-0}, and \eqref{4.2-1}, we deduce
    \begin{align}
		\label{4.3-9}
        K_5
        =& -\int_I\rho u \frac{m(u_{rt}g^2+2u_tgg_r)r-mu_tg^2}{r^2}r^m\,dr
        \leq C\int_I\rho|u|\left(|u_{rt}|g^2+|u_t||g_r|g
        +|u_t|g^2\right)r^m\,dr\nonumber\\
        \leq&\ C\left\|\rho^{\frac{1}{2}}g^2\right\|_{L^\infty}
        \left(\int_I \rho u^2r^m\,dr\right)^{\frac{1}{2}}
        \left(\int_I u_{rt}^2r^m\,dr\right)^{\frac{1}{2}}
        +C\left(\left\|\rho^{\frac{1}{2}}ug\right\|_{L^\infty(I)}
        +\|g\|_{L^\infty(I)}^2\right)
        \int_I \left(\rho u_t^2+g_r^2+\rho u^2\right)r^m\,dr\nonumber\\
        \leq&\ \va\int_I u_{rt}^2r^m\,dr
        +C(\va)\left(1+\int_I \rho u_{t}^2r^m\,dr\right),
	\end{align}
and
    \begin{equation}
		\label{4.3-10}
        K_6
        \leq C\left\|\rho^{\frac{1}{2}}g\right\|_{L^\infty}
        \int_I \left(g_t^2+\rho u_t^2\right)r^m\,dr
        \leq C\int_I \rho u_{t}^2r^m\,dr+C.
	\end{equation}
Plugging \eqref{4.3-4}--\eqref{4.3-10} into \eqref{4.3-3}, and choosing $\va>0$ suitably small, we derive
    \begin{align*}
        &\ \frac{d}{dt}\int_I\rho u_t^2r^m\,dr
        +\nu\int_I\left(u_{rt}^2+\frac{mu_t^2}{r^2}\right)r^m\,dr\nonumber\\
        \leq&\ C\left(1+\|u_r\|_{L^\infty(I)}\right)\int_I \rho u_{t}^2r^m\,dr
        +C\left(1+\|u_r\|_{L^\infty(I)}^2+\int_I u_{rr}^2r^m\,dr\right),
	\end{align*}
which, along with Gronwall's inequality, \eqref{4.2-0}, and \eqref{4.2-1}, gives
    \begin{equation}
        \label{4.3-14}
        \sup_{0\leq t\leq T}\int_I \rho u_t^2r^m\,dr
        +\int_0^T\int_I\left(u_{rt}^2+\frac{mu_t^2}{r^2}\right)r^m\,drdt
        \leq C.
	\end{equation}
By the equation \eqref{4.1-9}, H\"{o}lder's inequality, the estimates \eqref{3.1-1}, \eqref{3.2-1}, \eqref{3.3-1}, \eqref{coro3.1-1}, \eqref{4.1-1}, and \eqref{4.2-0}, we deduce that for any $t\in[0,T]$,
    \begin{align*}
        &\ \int_I \mathcal{G}_r^2r^m\,dr
        = \int_I\left(\rho \dot{u}-\frac{m\rho(H^2-g^2)}{r}\right)^2r^m\,dr
        = \int_I\left(\rho u_t+\rho uu_r-\frac{m\rho(H^2-g^2)}{r}\right)^2r^m\,dr\nonumber\\
        \leq&\ C\left(\|\rho\|_{L^\infty(I)}
        +\|\rho u\|_{L^\infty(I)}^2
        +\left\|\rho H^2\right\|_{L^\infty(I)}
        +\left\|\rho g^2\right\|_{L^\infty(I)}\right)
        \int_I\left(\rho u_t^2+u_r^2+\rho H^2+\rho g^2\right)r^m\,dr\nonumber\\
        \leq&\ C\int_I\rho u_t^2r^m\,dr+C,
	\end{align*}
which together with \eqref{4.3-14} yields
    \begin{equation}
        \label{4.3-15}
        \sup_{0\leq t\leq T}\int_I \mathcal{G}_r^2r^m\,dr
        \leq C.
	\end{equation}
Then it follows from \eqref{4.2-1}, \eqref{4.2-8-0}, and \eqref{4.3-15} that
    \begin{equation}
        \label{4.3-16}
        \sup_{0\leq t\leq T}\int_I u_{rr}^2r^m\,dr
        \leq C.
	\end{equation}
Furthermore, by the inequalities \eqref{2.3-1}--\eqref{2.3-2}, the estimates \eqref{4.1-1}, \eqref{4.3-14}, and \eqref{4.3-16}, one derives for any $t\in[0,T]$,
    \begin{equation*}
        \|u_r\|_{L^\infty(I)}^2
        +\int_0^t\|u_t\|_{L^\infty(I)}^2\,d\tau
        \leq C\int_I\left(u_{rr}^2+u_r^2\right)r^m\,dr
        +C\int_0^T\int_I\left(u_{rt}^2+\frac{mu_t^2}{r^2}\right)r^m\,drdt
        \leq C.
	\end{equation*}
The proof of Lemma \ref{le4.3} is finished.
\end{proof}

Then we show the estimate for the $L^2$ norm of $(r^{\frac{m}{2}}\rho_{rr},r^{\frac{m}{2}}H_{rr},r^{\frac{m}{2}}g_{rr})$.
\begin{Lemma}\label{le4.4}
Under the conditions of Theorem \ref{th2.1}, it holds that
    \begin{equation}
        \label{4.4-1}
        \sup_{0\leq t\leq T}\int_I\left(
        \rho_{rr}^2+H_{rr}^2+g_{rr}^2
        +\rho_{rt}^2+H_{rt}^2+g_{rt}^2+g_{tt}^2
        \right)r^m\,dr+\int_0^T\int_I\left(\rho_{tt}^2
        +H_{tt}^2+u_{rrr}^2\right)r^m\,drdt
        \leq C,
	\end{equation}
and hence
    \begin{equation}
        \label{4.4-1-1}
        \sup_{0\leq t\leq T}\left(
        \|\rho_r\|_{L^\infty(I)}+\|H_r\|_{L^\infty(I)}+\|g_r\|_{L^\infty(I)}
        +\|\rho_t\|_{L^\infty(I)}+\|H_t\|_{L^\infty(I)}+\|g_t\|_{L^\infty(I)}
        \right)
        \leq C.
	\end{equation}
\end{Lemma}

\begin{proof}
Differentiating \eqref{4.2-7-1028} with respect to $r$ leads to
    \begin{equation}
		\label{4.4-2}
        g_{rrt}+ug_{rrr}+\left(2u_r-\frac{u}{r}\right)g_{rr}
        +\left(u_{rr}-2\left(\frac{u}{r}\right)_r\right)g_r
        -\left(\frac{u}{r}\right)_{rr}g=0.
	\end{equation}
Multiplying \eqref{4.4-2} by $g_{rr}r^m$, integrating the resulting equation over $I$ by parts, and utilizing \eqref{4.2-4-1028} with $h=g_{rr}$, H\"{o}lder's and Cauchy's inequalities, we deduce
    \begin{align}
		\label{4.4-3}
        \frac{1}{2}\frac{d}{dt}\int_I g_{rr}^2r^m\,dr
        =& -\int_I\left[ug_{rrr}
        +\left(2u_r-\frac{u}{r}\right)g_{rr}
        +\left(u_{rr}-2\left(\frac{u}{r}\right)_r\right)g_r
        -\left(\frac{u}{r}\right)_{rr}g\right]g_{rr}r^m\,dr\nonumber\\
        =& -\int_I\left[\left(-\frac{1}{2}u_\xi+2u_r-\frac{u}{r}\right)g_{rr}
        +\left(u_{rr}-2\frac{u_rr-u}{r^2}\right)g_r
        -\left(\frac{u_{rr}r^2-2u_rr+2u}{r^3}\right)g\right]g_{rr}r^m\,dr\nonumber\\
        \leq&\ C\int_I\left[
        \left(\left|u_r+\frac{mu}{r}\right|+|u_r|+|u|\right)|g_{rr}|
        +\left(|u_{rr}|+|u_r|+\frac{|u|}{r}\right)(|g_r|+g)\right]|g_{rr}|r^m\,dr\nonumber\\
        \leq&\ C\left(1+\|u_r\|_{L^\infty(I)}+\|u\|_{L^\infty(I)}\right)
        \int_I g_{rr}^2r^m\,dr\nonumber\\
        &\ +C\left(\|g_r\|_{L^\infty(I)}^2+\|g\|_{L^\infty(I)}^2\right)
        \int_I\left(u_{rr}^2+u_r^2+\frac{mu^2}{r^2}\right)r^m\,dr\nonumber\\
        \leq&\ C\int_I g_{rr}^2r^m\,dr+C,
	\end{align}
where in the last inequality we have used \eqref{3.2-1}, \eqref{4.1-1}, \eqref{4.2-0}, \eqref{4.3-1}, \eqref{4.3-1-1}, and the following estimate
    \begin{equation}
		\label{4.4-4}
        \|g_r\|_{L^\infty(I)}^2
        \leq C\int_I\left(g_r^2+g_{rr}^2\right)r^m\,dr
        \leq C\int_I g_{rr}^2r^m\,dr+C
	\end{equation}
by \eqref{2.3-1} (with $\varphi=g_r$) and \eqref{4.2-1}.
Applying Gronwall's inequality to \eqref{4.4-3} yields
    \begin{equation}
        \label{4.4-4-1}
        \sup_{0\leq t\leq T}\int_I g_{rr}^2r^m\,dr
        \leq C,
	\end{equation}
and hence the estimate \eqref{4.4-4} implies
    \begin{equation}
        \label{4.4-4-2}
        \sup_{0\leq t\leq T}\|g_r\|_{L^\infty(I)}
        \leq C.
	\end{equation}
It thus follows from \eqref{4.2-7-1028}, $\eqref{2.9}_4$, and H\"{o}lder's inequality that for any $t\in[0,T]$,
    \begin{align*}
        \int_I g_{rt}^2r^m\,dr
        &=\int_I\left[ug_{rr}
        +\left(u_r-\frac{u}{r}\right)g_r
        -\left(\frac{u}{r}\right)_rg
        \right]^2r^m\,dr\\
        &\leq C\int_I\left[|u||g_{rr}|+(|u_r|+|u|)|g_r|
        +\left(|u_r|+\frac{|u|}{r}\right)g\right]^2r^m\,dr\\
        &\leq C\left(\|u\|_{L^\infty(I)}^2+\|u_r\|_{L^\infty(I)}^2
        +\|g\|_{L^\infty(I)}^2\right)
        \int_I\left(g_{rr}^2+g_r^2+u_r^2+\frac{mu^2}{r^2}\right)r^m\,dr,
	\end{align*}
and
    \begin{align}
        \label{4.4-4-2-1216}
        \int_I g_{tt}^2r^m\,dr
        &=\int_I\left(ug_r-\frac{u}{r}g\right)_t^2r^m\,dr
        \leq C\int_I\left[|u|(|g_{rt}|+|g_t|)+|u_t|(|g_r|+g)\right]^2r^m\,dr\nonumber\\
        &\leq C\|u\|_{L^\infty(I)}^2\int_I \left(g_{rt}^2+g_t^2\right)r^m\,dr
        +C\left(\|g_r\|_{L^\infty(I)}^2+\|g\|_{L^\infty(I)}^2\right)
        \left\|\rho^{-1}\right\|_{L^\infty(I)}\int_I \rho u_t^2r^m\,dr,
	\end{align}
which together with \eqref{3.2-1}, \eqref{3.3-1}, \eqref{4.1-1}, \eqref{4.2-0}, \eqref{4.2-1}, \eqref{4.3-1}, \eqref{4.3-1-1}, \eqref{4.4-4-1}, and \eqref{4.4-4-2} gives
    \begin{equation*}
        \sup_{0\leq t\leq T}\int_I\left(g_{rt}^2+g_{tt}^2\right)r^m\,dr
        \leq C.
	\end{equation*}
Besides, by \eqref{2.3-1}, \eqref{4.2-1}, and the above estimate, one gets
    \begin{equation*}
        \sup_{0\leq t\leq T}\|g_t\|_{L^\infty(I)}^2
        \leq C\sup_{0\leq t\leq T}\int_I\left(g_t^2+g_{rt}^2\right)r^m\,dr
        \leq C.
	\end{equation*}

It can be deduced from the equation \eqref{4.1-7-1004} that
    \begin{equation*}
		u_{\xi rr}
        =\frac{1}{\nu}\left(\mathcal{G}+P-\rho H^2\right)_{rr}
        =\frac{1}{\nu}\left(\mathcal{G}_{rr}
        +P''(\rho)\rho_r^2+P'(\rho)\rho_{rr}
        -\rho_{rr} H^2-4\rho_r HH_r-2\rho H_r^2-2\rho HH_{rr}\right).
	\end{equation*}
Employing the above equation, H\"{o}lder's inequality, \eqref{1.7}, \eqref{3.3-1}, \eqref{coro3.1-1}, and \eqref{4.2-1}, we have
    \begin{align}
        \label{4.4-5-01}
        &\ \int_I u_{\xi rr}^2r^m\,dr
        \leq C\int_I\left(
        |\mathcal{G}_{rr}|
        +|P''(\rho)|\rho_r^2+|P'(\rho)||\rho_{rr}|
        +|\rho_{rr}|H^2+|\rho_r||H_r|H
        +\rho|H_r|^2+\rho H|H_{rr}|
        \right)^2r^m\,dr\nonumber\\
        \leq&\ C\left(1
        +\left\|P'(\rho)\right\|_{L^\infty(I)}^2
        +\|H\|_{L^\infty(I)}^4
        +\|\rho H\|_{L^\infty(I)}^2\right)
        \int_I\left(\mathcal{G}_{rr}^2+\rho_{rr}^2+H_{rr}^2\right)r^m\,dr
        \nonumber\\
        &\ +\left[
        \left\|P''(\rho)\right\|_{L^\infty(I)}^2\|\rho_r\|_{L^\infty(I)}^2
        +\left(\|H\|_{L^\infty(I)}^2+\|\rho\|_{L^\infty(I)}^2\right)
        \|H_r\|_{L^\infty(I)}^2\right]\int_I\left(\rho_r^2+H_r^2\right)r^m\,dr
        \nonumber\\
        \leq&\ C\int_I\left(\mathcal{G}_{rr}^2
        +\rho_{rr}^2+H_{rr}^2\right)r^m\,dr+C,
	\end{align}
where in the last inequality we have used the following estimates
    \begin{equation}
		\label{4.4-5-02}
        \|\rho_r\|_{L^\infty(I)}^2
        \leq C\int_I\left(\rho_r^2+\rho_{rr}^2\right)r^m\,dr
        \leq C\int_I\rho_{rr}^2r^m\,dr+C,
	\end{equation}
and
    \begin{equation}
		\label{4.4-5-03}
        \|H_r\|_{L^\infty(I)}^2
        \leq C\int_I\left(H_r^2+H_{rr}^2\right)r^m\,dr
        \leq C\int_I H_{rr}^2r^m\,dr+C
	\end{equation}
due to \eqref{2.3-1} and \eqref{4.2-1}.
Furthermore, it follows from \eqref{4.1-1}, \eqref{4.3-1}, and \eqref{4.4-5-01} that
    \begin{align}
        \label{4.4-5-04}
        \int_I u_{rrr}^2r^m\,dr
        &=\int_I\left(u_{\xi rr}-\left(\frac{mu}{r}\right)_{rr}\right)^2r^m\,dr\nonumber\\
        &=\int_I\left(u_{\xi rr}-m\frac{u_{rr}r^2-2u_rr+2u}{r^3}\right)^2r^m\,dr\nonumber\\
        &\leq C\int_I\left(u_{\xi rr}^2+u_{rr}^2+u_r^2+\frac{mu^2}{r^2}\right)r^m\,dr\nonumber\\
        &\leq C\int_I\left(\mathcal{G}_{rr}^2
        +\rho_{rr}^2+H_{rr}^2\right)r^m\,dr+C.
	\end{align}

Differentiating \eqref{4.2-6-1} with respect to $r$, one gets
    \begin{equation}
		\label{4.4-5}
        \rho_{rrt}+u\rho_{rrr}+(2u_r+u_\xi)\rho_{rr}+(u_{rr}+2u_{\xi r})\rho_{r}+\rho u_{\xi rr}=0.
	\end{equation}
Multiplying \eqref{4.4-5} by $\rho_{rr}r^m$, integrating the resulting equation over $I$ by parts, and utilizing H\"{o}lder's and Cauchy's inequalities, \eqref{3.3-1}, \eqref{4.1-1}, \eqref{4.2-0}, \eqref{4.2-4-1028} (with $h=\rho_{rr}$), \eqref{4.3-1}, and \eqref{4.3-1-1}, we obtain
    \begin{align}
		\label{4.4-6}
        \frac{1}{2}\frac{d}{dt}\int_I\rho_{rr}^2r^m\,dr
        =& -\int_I\left[u\rho_{rrr}+(2u_r+u_\xi)\rho_{rr}+(u_{rr}+2u_{\xi r})\rho_{r}+\rho u_{\xi rr}\right]\rho_{rr}r^m\,dr\nonumber\\
        =& -\int_I\left[\left(2u_r+\frac{1}{2}u_\xi\right)\rho_{rr}
        +\left(3u_{rr}+2m\frac{u_rr-u}{r^2}\right)\rho_r
        +\rho u_{\xi rr}\right]\rho_{rr}r^m\,dr\nonumber\\
        \leq&\ C\int_I\left[
        \left(|u_r|+\left|u_r+\frac{mu}{r}\right|\right)|\rho_{rr}|
        +\left(|u_{rr}|+|u_r|+\frac{|u|}{r}\right)|\rho_r|
        +\rho|u_{\xi rr}|\right]|\rho_{rr}|r^m\,dr\nonumber\\
        \leq&\ C\left(1+\|u_r\|_{L^\infty(I)}+\|u\|_{L^\infty(I)}\right)
        \int_I\rho_{rr}^2r^m\,dr\nonumber\\
        &\ +C\|\rho_r\|_{L^\infty(I)}^2
        \int_I\left(u_{rr}^2+u_r^2+\frac{mu^2}{r^2}\right)r^m\,dr
        +C\|\rho\|_{L^\infty(I)}^2\int_I u_{\xi rr}^2r^m\,dr\nonumber\\
        \leq&\ C\int_I\left(\mathcal{G}_{rr}^2
        +\rho_{rr}^2+H_{rr}^2\right)r^m\,dr+C,
	\end{align}
where in the last inequality we have used \eqref{4.4-5-01} and \eqref{4.4-5-02}.

Moreover, differentiating \eqref{4.2-8-1028} with respect to $r$ yields
    \begin{equation}
		\label{4.4-8}
        H_{rrt}+uH_{rrr}+u_rH_{rr}-u_{rr}H_r-u_{rrr}H=0.
	\end{equation}
Multiplying \eqref{4.4-8} by $H_{rr}r^m$, integrating the resulting equation over $I$ by parts, and utilizing H\"{o}lder's and Cauchy's inequalities, \eqref{coro3.1-1}, \eqref{4.2-0}, \eqref{4.2-4-1028} (with $h=H_{rr}$), \eqref{4.3-1}, and \eqref{4.3-1-1}, one derives
    \begin{align}
		\label{4.4-9}
        \frac{1}{2}\frac{d}{dt}\int_I H_{rr}^2r^m\,dr
        =& -\int_I\left(uH_{rrr}+u_rH_{rr}-u_{rr}H_r-u_{rrr}H\right)H_{rr}r^m\,dr\nonumber\\
        =& -\int_I\left[\left(-\frac{1}{2}u_\xi+u_r\right)H_{rr}
        -u_{rr}H_r-u_{rrr}H\right]H_{rr}r^m\,dr\nonumber\\
        \leq&\ C\int_I\left[
        \left(\left|u_r+\frac{mu}{r}\right|+|u_r|\right)|H_{rr}|
        +|u_{rr}||H_r|+|u_{rrr}|H\right]|H_{rr}|r^m\,dr\nonumber\\
        \leq&\ C\left(1+\|u_r\|_{L^\infty(I)}+\|u\|_{L^\infty(I)}\right)
        \int_I H_{rr}^2r^m\,dr\nonumber\\
        &\ +C\|H_r\|_{L^\infty(I)}^2\int_I u_{rr}^2r^m\,dr
        +C\|H\|_{L^\infty(I)}^2\int_I u_{rrr}^2r^m\,dr\nonumber\\
        \leq&\ C\int_I\left(\mathcal{G}_{rr}^2
        +\rho_{rr}^2+H_{rr}^2\right)r^m\,dr+C,
	\end{align}
where in the last inequality one has used \eqref{4.4-5-03} and \eqref{4.4-5-04}.

With the equation \eqref{4.1-9}, we obtain
    \begin{align*}
        \mathcal{G}_{rr}
        =&\ \left(\rho \dot{u}-\frac{m\rho(H^2-g^2)}{r}\right)_{r}
        =\left(\rho u_t+\rho uu_r-\frac{m\rho(H^2-g^2)}{r}\right)_{r}\\
        =&\ \rho\left(u_{rt}+u_r^2+uu_{rr}-\frac{2m(HH_r-gg_r)r-m(H^2-g^2)}{r^2}\right)
        +\rho_r\left(u_t+uu_r-\frac{m(H^2-g^2)}{r}\right),
	\end{align*}
which, along with \eqref{3.1-1}, \eqref{3.2-1}, \eqref{3.3-1}, \eqref{coro3.1-1}, \eqref{4.1-1}, \eqref{4.2-0}, \eqref{4.2-1}, \eqref{4.3-1}, and \eqref{4.3-1-1} implies for any $t\in[0,T]$,
    \begin{align}
        \label{4.4-9-1103}
        \int_I \mathcal{G}_{rr}^2r^m\,dr
        \leq&\ C
        \Big(\|\rho\|_{L^\infty(I)}^2
        +\|\rho u_r\|_{L^\infty(I)}^2
        +\|\rho u\|_{L^\infty(I)}^2\Big)
        \int_I\left(u_{rt}^2+u_r^2+u_{rr}^2\right)r^m\,dr
        \nonumber\\
        &\ +C\Big(\|\rho H\|_{L^\infty(I)}^2
        +\|\rho g\|_{L^\infty(I)}^2
        +\|\rho H^2\|_{L^\infty(I)}
        +\|\rho g^2\|_{L^\infty(I)}\Big)
        \int_I\left(H_r^2+g_r^2+\rho H^2+\rho g^2\right)r^m\,dr\nonumber\\
        &\ +C\left(\|u_t\|_{L^\infty(I)}^2
        +\|u u_r\|_{L^\infty(I)}^2
        +\|H\|_{L^\infty(I)}^4+\|g\|_{L^\infty(I)}^4\right)
        \int_I\rho_r^2r^m\,dr\nonumber\\
        \leq&\ C\left(1+\|u_t\|_{L^\infty(I)}^2
        +\int_I u_{rt}^2r^m\,dr\right).
	\end{align}
From \eqref{4.4-9-1103}, \eqref{4.3-1}, and \eqref{4.3-1-1}, it follows that
    \begin{equation}
        \label{4.4-10}
        \int_0^T\int_I \mathcal{G}_{rr}^2r^m\,drdt
        \leq C.
	\end{equation}
Adding \eqref{4.4-6} to \eqref{4.4-9}, and then using Gronwall's inequality and the above estimate, one gets
    \begin{equation}
        \label{4.4-11}
        \sup_{0\leq t\leq T}\int_I\left(\rho_{rr}^2+H_{rr}^2\right)r^m\,dr
        \leq C.
	\end{equation}
Besides, from the estimates \eqref{4.4-5-02}--\eqref{4.4-5-04}, \eqref{4.4-10}, and \eqref{4.4-11}, we derive
    \begin{equation*}
        \sup_{0\leq t\leq T}\left(\|\rho_r\|_{L^\infty(I)}+\|H_r\|_{L^\infty(I)}\right)
        +\int_0^T\int_I u_{rrr}^2r^m\,drdt
        \leq C.
	\end{equation*}

It follows from the equations \eqref{4.2-6} and \eqref{4.2-6-1}, H\"{o}lder's inequality, the estimates \eqref{3.3-1}, \eqref{4.1-1}, \eqref{4.2-0}, \eqref{4.2-1}, \eqref{4.3-1}, \eqref{4.3-1-1}, and \eqref{4.4-11} that for any $t\in[0,T]$,
    \begin{align*}
        &\ \int_I\rho_{rt}^2r^m\,dr
        =\int_I\left[u\rho_{rr}+(u_r+u_\xi)\rho_r+\rho u_{\xi r}\right]^2r^m\,dr\nonumber\\
        \leq&\  C\int_I\left[|u||\rho_{rr}|+\left(|u_r|+\left|u_r+\frac{mu}{r}\right|\right)|\rho_r|
        +\rho\left|u_{rr}+m\frac{u_rr-u}{r^2}\right|\right]^2r^m\,dr\nonumber\\
        \leq&\ C\left(\|u\|_{L^\infty(I)}^2+\|u_r\|_{L^\infty(I)}^2
        +\|\rho\|_{L^\infty(I)}^2\right)
        \int_I\left(\rho_{rr}^2+\rho_r^2+u_{rr}^2+u_r^2+\frac{mu^2}{r^2}\right)r^m\,dr,\nonumber\\
        \leq&\  C,
	\end{align*}
and hence
    \begin{align}
        \label{4.4-12}
        &\ \int_I\rho_{tt}^2r^m\,dr
        =\int_I\left(u\rho_r+\rho u_\xi\right)_t^2r^m\,dr
        =\int_I\left(u\rho_{rt}+u_t\rho_r+\rho_tu_\xi+\rho u_{\xi t}\right)^2r^m\,dr\nonumber\\
        \leq&\ C\int_I\left(|u||\rho_{rt}|+|u_t||\rho_r|
        +|\rho_t|\left|u_r+\frac{mu}{r}\right|
        +\rho\left|u_{rt}+\frac{mu_t}{r}\right|\right)^2r^m\,dr\nonumber\\
        \leq&\ C\left(\|u\|_{L^\infty(I)}^2
        +\|u_t\|_{L^\infty(I)}^2
        +\|u_r\|_{L^\infty(I)}^2
        +\|\rho\|_{L^\infty(I)}\right)
        \int_I\left(\rho_{rt}^2+\rho_r^2+\rho_t^2++\rho u_t^2\right)r^m\,dr
        +C\|\rho\|_{L^\infty(I)}^2\int_I u_{rt}^2r^m\,dr\nonumber\\
        \leq&\ C\left(1+\|u_t\|_{L^\infty(I)}^2
        +\int_I u_{rt}^2r^m\,dr\right).
	\end{align}
Therefore, we deduce from \eqref{4.3-1} and \eqref{4.3-1-1} that
    \begin{equation*}
        \sup_{0\leq t\leq T}\int_I\rho_{rt}^2r^m\,dr
        +\int_0^T\int_I\rho_{tt}^2r^m\,drdt
        \leq C,
	\end{equation*}
which, along with \eqref{2.3-1} and \eqref{4.2-1}, yields
    \begin{equation*}
        \sup_{0\leq t\leq T}\|\rho_t\|_{L^\infty(I)}^2
        \leq C\sup_{0\leq t\leq T}\int_I\left(\rho_t^2+\rho_{rt}^2\right)r^m\,dr
        \leq C.
	\end{equation*}
Similarly, one can deduce from the equations \eqref{4.2-8-1028} and $\eqref{2.9}_3$, H\"{o}lder's inequality, the estimates \eqref{coro3.1-1}, \eqref{4.2-0}, \eqref{4.2-1}, \eqref{4.3-1}, \eqref{4.3-1-1}, and \eqref{4.4-11} that for any $t\in[0,T]$,
    \begin{equation*}
        \int_I H_{rt}^2r^m\,dr
        =\int_I\left(uH_{rr}-u_{rr}H\right)^2r^m\,dr\\
        \leq C\left(\|u\|_{L^\infty(I)}^2+\|H\|_{L^\infty(I)}^2\right)
        \int_I\left(H_{rr}^2+u_{rr}^2\right)r^m\,dr
        \leq C,
	\end{equation*}
and hence
    \begin{align}
        \label{4.4-13}
        &\ \int_I H_{tt}^2r^m\,dr
        =\int_I\left(-uH_r+u_rH\right)_t^2r^m\,dr
        =\int_I\left(-uH_{rt}-u_tH_r+u_rH_t+u_{rt}H\right)^2r^m\,dr\nonumber\\
        \leq&\ C\left(\|u\|_{L^\infty(I)}^2
        +\|u_t\|_{L^\infty(I)}^2+\|u_r\|_{L^\infty(I)}^2\right)
        \int_I\left(H_{rt}^2+H_r^2+H_t^2\right)r^m\,dr
        +C\|H\|_{L^\infty(I)}^2\int_I u_{rt}^2r^m\,dr\nonumber\\
        \leq&\ C\left(1+\|u_t\|_{L^\infty(I)}^2
        +\int_I u_{rt}^2r^m\,dr\right),
	\end{align}
which together with \eqref{4.3-1} and \eqref{4.3-1-1} yields
    \begin{equation*}
        \sup_{0\leq t\leq T}\int_I H_{rt}^2r^m\,dr
        +\int_0^T\int_I H_{tt}^2r^m\,drdt
        \leq C.
	\end{equation*}
It thus follows from \eqref{2.3-1}, \eqref{4.2-1}, and the above estimate that
    \begin{equation*}
        \sup_{0\leq t\leq T}\|H_t\|_{L^\infty(I)}^2
        \leq C\sup_{0\leq t\leq T}\int_I\left(H_t^2+H_{rt}^2\right)r^m\,dr
        \leq C.
	\end{equation*}
This completes the proof of Lemma \ref{le4.4}.
\end{proof}

With the initial conditions \eqref{th2.1-1}--\eqref{th2.1-2}, we will establish time-weighted estimates in order to further improve the regularity of $u$ and thereby obtain a classical solution.
The following lemma gives the $L^2$ estimates for $t^{\frac{1}{2}}r^{\frac{m}{2}}u_{rt}$ and $t^{\frac{1}{2}}r^{\frac{m}{2}} u_{rrr}$.
\begin{Lemma}\label{le4.5}
Under the conditions of Theorem \ref{th2.1}, it holds that
    \begin{equation}
        \label{4.5-1}
        \sup_{0\leq t\leq T}t\int_I\left(u_{rt}^2+\frac{mu_t^2}{r^2}
        +u_{rrr}^2+\rho_{tt}^2+H_{tt}^2\right)r^m\,dr
        +\int_0^T\int_I t\left(\rho u_{tt}^2+u_{rrt}^2\right)r^m\,drdt
        \leq C.
	\end{equation}
\end{Lemma}

\begin{proof}
Multiplying \eqref{4.3-2} by $u_{tt}r^m$, integrating the resulting equation over $I$ by parts, and then using \eqref{4.0-1-1113}--\eqref{4.2-6-1102}, we have
     \begin{align}
		\label{4.5-2}
        &\ \frac{\nu}{2}\frac{d}{dt}\int_I
        \left(u_{rt}^2+\frac{mu_t^2}{r^2}\right)r^m\,dr
        +\int_I\rho u_{tt}^2r^m\,dr\nonumber\\
        =&\ -\int_I\rho uu_{rt}u_{tt}r^m\,dr
        +\int_I(\rho u)_{\xi}(u_t+uu_r)u_{tt}r^m\,dr
        -\int_I\rho u_tu_ru_{tt}r^m\,dr\nonumber\\
        &\ -\int_I P_{rt}u_{tt}r^m\,dr
        +\int_I(\rho H^2)_{\xi t}u_{tt}r^m\,dr
        +\int_I(\rho u)_\xi\frac{m u_{tt}g^2}{r}r^m\,dr
        -\int_I\frac{2m\rho gg_t}{r}u_{tt}r^m\,dr
        \nonumber\\
        =& -\int_I\rho\left(2uu_{rt}+uu_r^2+u^2u_{rr}+u_tu_r\right)u_{tt}r^m\,dr
        -\int_I\rho u(u_t+uu_r)u_{rtt}r^m\,dr\nonumber\\
        &\ +\int_I P_{t}u_{\xi tt}r^m\,dr
        -\int_I(\rho H^2)_{t}u_{rtt}r^m\,dr
        -\int_I\rho u\left(\frac{m u_{tt}g^2}{r}\right)_rr^m\,dr
        -\int_I\frac{2m\rho gg_t}{r}u_{tt}r^m\,dr
        \nonumber\\
        \triangleq&\ \sum_{i=1}^6 L_i.
	\end{align}
For $L_1$ and $L_2$, by H\"{o}lder's and Cauchy's inequalities, \eqref{3.3-1}, \eqref{4.1-1}, \eqref{4.2-0}, \eqref{4.2-1}, \eqref{4.3-1}, and \eqref{4.3-1-1}, one derives
    \begin{align}
		\label{4.5-3}
        L_1
        \leq&\ C\Bigg[
        \left\|\rho^{\frac{1}{2}}u\right\|_{L^\infty(I)}
        \left(\int_I u_{rt}^2r^m\,dr\right)^{\frac{1}{2}}
        +\left\|\rho^{\frac{1}{2}}uu_r\right\|_{L^\infty(I)}
        \left(\int_I u_{r}^2r^m\,dr\right)^{\frac{1}{2}}\nonumber\\
        &\ +\left\|\rho^{\frac{1}{2}}u^2\right\|_{L^\infty(I)}
        \left(\int_I u_{rr}^2r^m\,dr\right)^{\frac{1}{2}}
        +\|u_r\|_{L^\infty(I)}
        \left(\int_I \rho u_{t}^2r^m\,dr\right)^{\frac{1}{2}}
        \Bigg]
        \left(\int_I \rho u_{tt}^2r^m\,dr\right)^{\frac{1}{2}}\nonumber\\
        \leq&\ \va\int_I \rho u_{tt}^2r^m\,dr
        +C(\va)\left(1+\int_I u_{rt}^2r^m\,dr\right),
	\end{align}
and
    \begin{align}
		\label{4.5-4}
        L_2
        =&-\frac{d}{dt}\int_I\rho u(u_t+uu_r)u_{rt}r^m\,dr
        +\int_I[\rho u(u_t+uu_r)]_tu_{rt}r^m\,dr\nonumber\\
        \leq& -\frac{d}{dt}\int_I\rho u(u_t+uu_r)u_{rt}r^m\,dr
        +\int_I\rho|u|(|u_{tt}|+|u_t||u_r|+|u||u_{rt}|)|u_{rt}|r^m\,dr\nonumber\\
        &\ +\int_I(|\rho_t||u|+\rho|u_t|)(|u_t|+|u||u_r|)|u_{rt}|r^m\,dr\nonumber\\
        \leq& -\frac{d}{dt}\int_I\rho u(u_t+uu_r)u_{rt}r^m\,dr
        +C\left\|\rho^{\frac{1}{2}}u\right\|_{L^\infty(I)}
        \left(\int_I \rho u_{tt}^2r^m\,dr\right)^{\frac{1}{2}}
        \left(\int_I u_{rt}^2r^m\,dr\right)^{\frac{1}{2}}\nonumber\\
        &\ +C\left[\left\|\rho^{\frac{1}{2}}uu_r\right\|_{L^\infty(I)}
        \left(\int_I \rho u_{t}^2r^m\,dr\right)^{\frac{1}{2}}
        +\left\|\rho u^2\right\|_{L^\infty(I)}
        \left(\int_I u_{rt}^2r^m\,dr\right)^{\frac{1}{2}}\right]
        \left(\int_I u_{rt}^2r^m\,dr\right)^{\frac{1}{2}}\nonumber\\
        &\ +C\left[\|u\|_{L^\infty(I)}
        \left(\int_I \rho_{t}^2r^m\,dr\right)^{\frac{1}{2}}
        +\|\rho\|_{L^\infty(I)}^{\frac{1}{2}}
        \left(\int_I \rho u_{t}^2r^m\,dr\right)^{\frac{1}{2}}\right]
        \left(\|u_t\|_{L^\infty(I)}
        +\|u u_r\|_{L^\infty(I)}\right)
        \left(\int_I u_{rt}^2r^m\,dr\right)^{\frac{1}{2}}\nonumber\\
        \leq&\ -\frac{d}{dt}\int_I\rho u(u_t+uu_r)u_{rt}r^m\,dr
        +\va\int_I \rho u_{tt}^2r^m\,dr
        +C(\va)\left(1+\int_I\left(u_{rt}^2+\frac{mu_t^2}{r^2}\right)r^m\,dr\right),
	\end{align}
where we have used the following estimate
    \begin{equation}
		\label{4.5-4-1103}
        \|u_t\|_{L^\infty(I)}
        \leq C\left(\int_I\left(u_{rt}^2
        +\frac{mu_t^2}{r^2}\right)r^m\,dr\right)^{\frac{1}{2}}
	\end{equation}
by \eqref{2.3-2} with $\varphi=u_t$.
For $L_3$ and $L_4$, utilizing H\"{o}lder's and Cauchy's inequalities, \eqref{1.7}, \eqref{3.3-1}, \eqref{coro3.1-1}, \eqref{4.2-1}, \eqref{4.4-1-1}, we deduce
    \begin{align}
		\label{4.5-5}
        L_3
        =&\ \frac{d}{dt}\int_I P_{t}u_{\xi t}r^m\,dr
        -\int_I P_{tt}u_{\xi t}r^m\,dr\nonumber\\
        =&\ \frac{d}{dt}\int_I P_{t}u_{\xi t}r^m\,dr
        -\int_I\left(P''(\rho)\rho_t^2+P'(\rho)\rho_{tt}\right)
        \left(u_{rt}+\frac{mu_t}{r}\right)r^m\,dr\nonumber\\
        \leq&\ \frac{d}{dt}\int_a^bP_{t}u_{\xi t}r^m\,dr
        +C\left(\left\|P''(\rho)\rho_t\right\|_{L^\infty(I)}
        +\left\|P'(\rho)\right\|_{L^\infty(I)}\right)\int_I \left(\rho_t^2+\rho_{tt}^2+u_{rt}^2+\frac{mu_t^2}{r^2}\right)r^m\,dr\nonumber\\
        \leq&\ \frac{d}{dt}\int_I P_{t}u_{\xi t}r^m\,dr
        +C\int_I \left(\rho_{tt}^2+u_{rt}^2+\frac{mu_t^2}{r^2}\right)r^m\,dr+C,
	\end{align}
and
    \begin{align}
		\label{4.5-6}
        L_4
        =&-\frac{d}{dt}\int_I(\rho H^2)_{t}u_{rt}r^m\,dr
        +\int_I(\rho H^2)_{tt}u_{rt}r^m\,dr\nonumber\\
        =& -\frac{d}{dt}\int_I(\rho H^2)_{t}u_{rt}r^m\,dr
        +\int_I\left(\rho_{tt}H^2+4H\rho_tH_t+2\rho H_t^2+2\rho HH_{tt}\right)
        u_{rt}r^m\,dr\nonumber\\
        \leq& -\frac{d}{dt}\int_I(\rho H^2)_{t}u_{rt}r^m\,dr
        +C\|(H+\rho)(H+|H_t|)\|_{L^\infty(I)}\int_I \left(\rho_{tt}^2+\rho_t^2+H_t^2+H_{tt}^2+u_{rt}^2\right)r^m\,dr\nonumber\\
        \leq& -\frac{d}{dt}\int_I(\rho H^2)_{t}u_{rt}r^m\,dr
        +C\int_I \left(\rho_{tt}^2+H_{tt}^2+u_{rt}^2\right)r^m\,dr+C.
	\end{align}
For $L_5$, a direct calculation gives
    \begin{equation}
		\label{4.5-7}
        L_5
        =-\int_I\frac{m \rho ug^2}{r}u_{rtt}r^m\,dr
        -\int_I\frac{m \rho u(2gg_rr-g^2)}{r^2}u_{tt}r^m\,dr.
	\end{equation}
Employing H\"{o}lder's and Cauchy's inequalities, \eqref{3.1-1}, \eqref{3.2-1}, \eqref{3.3-1}, \eqref{4.2-0}, \eqref{4.2-1}, and \eqref{4.3-1}, one gets
    \begin{align*}
        &\ -\int_I\frac{m \rho ug^2}{r}u_{rtt}r^m\,dr
        =-\frac{d}{dt}\int_I\frac{m \rho ug^2}{r}u_{rt}r^m\,dr
        +\int_I\left(\frac{m \rho ug^2}{r}\right)_{t}u_{rt}r^m\,dr\nonumber\\
        =& -\frac{d}{dt}\int_I\frac{m \rho ug^2}{r}u_{rt}r^m\,dr
        +m\int_I\frac{\rho_tug^2+\rho u_tg^2+2\rho ugg_t}{r}
        u_{rt}r^m\,dr\nonumber\\
        \leq& -\frac{d}{dt}\int_I\frac{m \rho ug^2}{r}u_{rt}r^m\,dr
        +C\left(\left\|ug^2\right\|_{L^\infty(I)}
        +\left\|\rho^{\frac{1}{2}}g^2\right\|_{L^\infty(I)}
        +\|\rho ug\|_{L^\infty(I)}\right)
        \int_I \left(\rho_{t}^2+\rho u_{t}^2+g_t^2+u_{rt}^2\right)r^m\,dr\nonumber\\
        \leq& -\frac{d}{dt}\int_I\frac{m \rho ug^2}{r}u_{rt}r^m\,dr
        +C\int_I u_{rt}^2r^m\,dr+C,
	\end{align*}
and
    \begin{align*}
        -\int_I\frac{m \rho u(2gg_rr-g^2)}{r^2}u_{tt}r^m\,dr
        &\leq C\left(\left\|\rho^{\frac{1}{2}}ug\right\|_{L^\infty(I)}
        +\|g\|_{L^\infty(I)}^2\right)
        \left(\int_I\left(g_r^2+\rho u^2\right)r^m\,dr\right)^{\frac{1}{2}}
        \left(\int_I\rho u_{tt}^2r^m\,dr\right)^{\frac{1}{2}}\nonumber\\
        &\leq \va\int_I \rho u_{tt}^2r^m\,dr+C(\va).
	\end{align*}
Plugging the above two estimates into \eqref{4.5-7} gives
    \begin{equation}
		\label{4.5-10}
        L_5
        \leq
        -\frac{d}{dt}\int_I\frac{m \rho ug^2}{r}u_{rt}r^m\,dr
        +\va\int_I \rho u_{tt}^2r^m\,dr
        +C(\va)\left(1+\int_I u_{rt}^2r^m\,dr\right).
	\end{equation}
For $L_6$, it follows from H\"{o}lder's and Cauchy's inequalities, \eqref{3.2-1}, \eqref{3.3-1}, \eqref{4.2-0}, and \eqref{4.2-1} that
    \begin{equation}
		\label{4.5-11}
        L_6
        \leq C\left\|\rho^{\frac{1}{2}}g\right\|_{L^\infty(I)}
        \left(\int_I g_t^2r^m\,dr\right)^{\frac{1}{2}}
        \left(\int_I\rho u_{tt}^2r^m\,dr\right)^{\frac{1}{2}}
        \leq \va\int_I \rho u_{tt}^2r^m\,dr+C(\va).
	\end{equation}
Substituting \eqref{4.5-3}, \eqref{4.5-4}, \eqref{4.5-5}, \eqref{4.5-6}, \eqref{4.5-10}, and \eqref{4.5-11} into \eqref{4.5-2}, and choosing $\va>0$ suitably small, we obtain
    \begin{equation}
		\label{4.5-12}
        \Xi'(t)+\int_I\rho u_{tt}^2r^m\,dr
        \leq C\int_I\left(\rho_{tt}^2+H_{tt}^2
        +u_{rt}^2+\frac{mu_t^2}{r^2}\right)r^m\,dr+C,
	\end{equation}
where
    \begin{equation}
		\label{4.5-13}
        \Xi(t)\triangleq
        \int_I\left[\nu\left(u_{rt}^2+\frac{mu_t^2}{r^2}\right)
        +2\rho u(u_t+uu_r)u_{rt}
        -2P_{t}u_{\xi t}
        +2(\rho H^2)_{t}u_{rt}
        +\frac{2m \rho ug^2}{r}u_{rt}\right]r^m\,dr.
	\end{equation}
Indeed, it can be deduced from H\"{o}lder's and Cauchy's inequalities, \eqref{1.7}, \eqref{3.1-1}, \eqref{3.2-1}, \eqref{3.3-1}, \eqref{coro3.1-1}, \eqref{4.1-1}, \eqref{4.2-0}, \eqref{4.2-1}, and \eqref{4.3-1} that
    \begin{align*}
		&\ \left|\int_I\left[2\rho u(u_t+uu_r)u_{rt}
        -2P_{t}u_{\xi t}
        +2(\rho H^2)_{t}u_{rt}
        +\frac{2m \rho ug^2}{r}u_{rt}\right]r^m\,dr\right|\\
        \leq&\ C\int_I\left(\rho |u||u_t|+\rho u^2|u_r|
        +|P'(\rho)||\rho_{t}|+|\rho_t|H^2+\rho H|H_t|+\rho g^2|u|\right)\left(|u_{rt}|+\frac{m|u_t|}{r}\right)r^m\,dr\\
        \leq&\ C\left(
        \left\|\rho^{\frac{1}{2}}u\right\|_{L^\infty(I)}
        +\left\|\rho u^2\right\|_{L^\infty(I)}
        +\left\|P'(\rho)\right\|_{L^\infty(I)}
        +\|H\|_{L^\infty(I)}^2
        +\|\rho H\|_{L^\infty(I)}
        +\left\|\rho^{\frac{1}{2}}g^2\right\|_{L^\infty(I)}\right)\\
        &\ \times\left(\int_I\left(\rho u_t^2+u_r^2+\rho_t^2+H_t^2+\rho u^2\right)r^m\,dr\right)^{\frac{1}{2}}
        \left(\int_I\left(u_{rt}^2+\frac{mu_t^2}{r^2}\right)
        r^m\,dr\right)^{\frac{1}{2}}\\
        \leq&\ \frac{\nu}{2}\int_I\left(u_{rt}^2+\frac{mu_t^2}{r^2}\right)r^m\,dr+C.
	\end{align*}
Putting the above estimate into \eqref{4.5-13} gives
    \begin{equation}
		\label{4.5-14}
        \frac{\nu}{2}\int_I\left(u_{rt}^2+\frac{mu_t^2}{r^2}\right)r^m\,dr-C
        \leq\Xi(t)
        \leq\frac{3\nu}{2}\int_I\left(u_{rt}^2+\frac{mu_t^2}{r^2}\right)r^m\,dr+C.
	\end{equation}
Multiplying \eqref{4.5-12} by $t$, and integrating the resulting inequality over $[s,\tilde{t}]$ with $0< s\leq \tilde{t}\leq T$, we have
    \begin{equation}
        \label{4.5-14-1104}
        \tilde{t}\Xi(\tilde{t})+\int_s^{\tilde{t}}\int_I t\rho u_{tt}^2r^m\,drdt
        \leq s|\Xi(s)|
        +\int_s^{\tilde{t}}\Xi(t)\,dt
        +C\int_s^{\tilde{t}}\int_I t\left(\rho_{tt}^2+H_{tt}^2
        +u_{rt}^2+\frac{mu_t^2}{r^2}\right)r^m\,drdt+C.
	\end{equation}
It follows from \eqref{4.3-1} and \eqref{4.5-14} that $|\Xi(t)|\in L^1([0,T])$, which combined with Lemma \ref{le2.5} yields that there exists a sequence $\{s_k\}$ such that
    \begin{equation*}
        s_k\to0,\ s_k|\Xi(s_k)|\to0\quad\text{as}\ k\to\infty.
	\end{equation*}
Taking $s=s_k$ in \eqref{4.5-14-1104}, letting $k\to\infty$, and employing \eqref{4.5-14}, one has
    \begin{align*}
        &\ \frac{\nu}{2}\tilde{t}\int_I\left(u_{rt}^2+\frac{mu_t^2}{r^2}\right)
        (r,\tilde{t})r^m\,dr
        +\int_0^{\tilde{t}}\int_I t\rho u_{tt}^2r^m\,drdt\\
        \leq&\ \frac{3\nu}{2}\int_0^{\tilde{t}}\int_I
        \left(u_{rt}^2+\frac{mu_t^2}{r^2}\right)r^m\,drdt
        +C\int_0^{\tilde{t}}\int_I t\left(\rho_{tt}^2+H_{tt}^2
        +u_{rt}^2+\frac{mu_t^2}{r^2}\right)r^m\,drdt+C,
	\end{align*}
which together with Gronwall's inequality, \eqref{4.3-1}, and \eqref{4.4-1} leads to
    \begin{equation}
        \label{4.5-15}
        \sup_{0\leq t\leq T}t\int_I\left(u_{rt}^2+\frac{mu_t^2}{r^2}\right)r^m\,dr
        +\int_0^T\int_I t\rho u_{tt}^2r^m\,drdt
        \leq C.
	\end{equation}

It thus follows from \eqref{4.4-9-1103}, \eqref{4.4-12}, \eqref{4.4-13}, \eqref{4.5-4-1103}, and \eqref{4.5-15} that
    \begin{equation*}
        \sup_{0\leq t\leq T}t\int_I\left(\mathcal{G}_{rr}^2+\rho_{tt}^2+H_{tt}^2\right)r^m\,dr
        \leq C.
	\end{equation*}
Moreover, by \eqref{4.4-1}, \eqref{4.4-5-04}, and the above estimate, one has
    \begin{equation*}
        \sup_{0\leq t\leq T}t\int_I u_{rrr}^2r^m\,dr
        \leq C.
	\end{equation*}
From the equation \eqref{4.1-9}, we deduce
    \begin{align*}
        \mathcal{G}_{rt}
        =&\ \left(\rho \dot{u}-\frac{m\rho(H^2-g^2)}{r}\right)_{t}
        =\left(\rho u_{t}+\rho uu_r-\frac{m\rho(H^2-g^2)}{r}\right)_{t}\\
        =&\ \rho\left(u_{tt}+u_tu_r+uu_{rt}-\frac{2m(HH_t-gg_t)}{r}\right)
        +\rho_t\left(u_t+uu_r-\frac{m(H^2-g^2)}{r}\right),
	\end{align*}
which, along with H\"{o}lder's inequality, \eqref{3.2-1}, \eqref{3.3-1}, \eqref{coro3.1-1}, \eqref{4.2-0}, \eqref{4.2-1}, \eqref{4.3-1}, \eqref{4.3-1-1}, and \eqref{4.5-4-1103}, implies
    \begin{align}
        \label{4.5-18}
        \int_I \mathcal{G}_{rt}^2r^m\,dr
        \leq&\ C\left(\|\rho\|_{L^\infty(I)}
        +\|\rho u_r\|_{L^\infty(I)}^2
        +\|\rho u\|_{L^\infty(I)}^2\right)
        \int_I\left(\rho u_{tt}^2+\rho u_t^2
        +u_{rt}^2\right)r^m\,dr\nonumber\\
        &\ +C\left(\|\rho H\|_{L^\infty(I)}^2
        +\|\rho g\|_{L^\infty(I)}^2\right)
        \int_I\left(H_t^2+g_t^2\right)r^m\,dr\nonumber\\
        &\ +C\left(\|u_t\|_{L^\infty(I)}^2
        +\|u u_r\|_{L^\infty(I)}^2
        +\|H\|_{L^\infty(I)}^4
        +\|g\|_{L^\infty(I)}^4\right)
        \int_I\rho_t^2r^m\,dr\nonumber\\
        \leq&\ C\int_I\left(\rho u_{tt}^2+u_{rt}^2+\frac{mu_t^2}{r^2}\right)r^m\,dr+C.
	\end{align}
One gets from the equation \eqref{4.1-7-1004} that
    \begin{align*}
        &u_{rrt}
        =\left(u_{\xi}-\frac{mu}{r}\right)_{rt}
        =\left[\frac{1}{\nu}(\mathcal{G}+P-\rho H^2)-\frac{mu}{r}\right]_{rt}\\
        =&\frac{1}{\nu}\left(\mathcal{G}_{rt}
        +P''(\rho)\rho_t\rho_r+P'(\rho)\rho_{rt}
        -\rho_{rt} H^2-2H\rho_rH_t-2H\rho_tH_r-2\rho H_tH_r-2\rho HH_{rt}\right)
        -m\frac{u_{rt}r-u_t}{r^2}.
	\end{align*}
Using the above equation, H\"{o}lder's inequality, \eqref{1.7}, \eqref{3.3-1}, \eqref{coro3.1-1}, \eqref{4.2-1}, \eqref{4.4-1}, \eqref{4.4-1-1}, and \eqref{4.5-18}, we derive
    \begin{align}
        \label{4.5-19}
        \int_I u_{rrt}^2r^m\,dr
        \leq&\ C\Big(1
        +\left\|P''(\rho)\rho_r\right\|_{L^\infty(I)}^2
        +\left\|P'(\rho)\right\|_{L^\infty(I)}^2
        +\|H\|_{L^\infty(I)}^4
        +\|H\rho_r\|_{L^\infty(I)}^2
        +\|HH_r\|_{L^\infty(I)}^2\nonumber\\
        &\ +\|\rho H_r\|_{L^\infty(I)}^2
        +\|\rho H\|_{L^\infty(I)}^2\Big)
        \times\int_I\left(\mathcal{G}_{rt}^2+\rho_t^2+\rho_{rt}^2
        +H_t^2+H_{rt}^2+u_{rt}^2+\frac{mu_t^2}{r^2}\right)r^m\,dr\nonumber\\
        \leq&\ C\int_I\left(\rho u_{tt}^2+u_{rt}^2+\frac{mu_t^2}{r^2}\right)r^m\,dr+C,
	\end{align}
which together with \eqref{4.5-15} gives
    \begin{equation*}
        \int_0^T\int_I tu_{rrt}^2r^m\,drdt
        \leq C.
	\end{equation*}
The proof of Lemma \ref{le4.5} is completed.
\end{proof}

Finally, we derive the bound for the $L^2$ norm of $(tr^{\frac{m}{2}}\rho^{\frac{1}{2}}u_{tt},tr^{\frac{m}{2}}u_{rrt})$.
\begin{Lemma}\label{le4.6}
Under the conditions of Theorem \ref{th2.1}, it holds that
    \begin{equation*}
        \sup_{0\leq t\leq T}t^2\int_I\left(\rho u_{tt}^2+u_{rrt}^2\right)r^m\,dr
        +\int_0^T\int_I t^2\left(u_{rtt}^2+\frac{mu_{tt}^2}{r^2}\right)r^m\,drdt
        \leq C.
	\end{equation*}
\end{Lemma}

\begin{proof}
Differentiating the equation \eqref{4.3-2} with respect to $t$ yields
    \begin{align}
        \label{4.6-2}
        &\ \rho u_{ttt}+\rho uu_{rtt}-\nu\left(u _r+\frac{mu}{r}\right)_{rtt}\nonumber\\
        =& -2\rho_tu_{tt}
        -\rho_{tt}(u_t+uu_r)
        -2(\rho u)_tu_{rt}
        -2\rho_tu_tu_r
        -\rho u_{tt}u_r\nonumber\\
        & -P_{rtt}
        +(\rho H^2)_{\xi tt}
        -\frac{m\rho_{tt} g^2}{r}
        -\frac{4m\rho_t gg_t}{r}
        -\frac{2m\rho g_t^2}{r}
        -\frac{2m\rho gg_{tt}}{r}.
	\end{align}
Multiplying \eqref{4.6-2} by $u_{tt}r^m$, integrating the resulting equation over $I$ by parts, and then using \eqref{4.0-1-1113}--\eqref{4.0-2-1113}, one obtains
     \begin{align}
		\label{4.6-3}
        &\ \frac{1}{2}\frac{d}{dt}\int_I\rho u_{tt}^2r^m\,dr
        +\nu\int_I\left(u_{rtt}^2+\frac{mu_{tt}^2}{r^2}\right)r^m\,dr\nonumber\\
        =&\ 2\int_I(\rho u)_{\xi}u_{tt}^2r^m\,dr
        +\int_I(\rho u)_{\xi t}(u_t+uu_r)u_{tt}r^m\,dr
        -2\int_I(\rho u)_{t}u_{rt}u_{tt}r^m\,dr
        -2\int_I\rho_tu_tu_ru_{tt}r^m\,dr\nonumber\\
        &\ -\int_I\rho u_ru_{tt}^2r^m\,dr
        -\int_I P_{rtt}u_{tt}r^m\,dr
        +\int_I(\rho H^2)_{\xi tt}u_{tt}r^m\,dr
        +m\int_I(\rho u)_{\xi t}\frac{u_{tt}g^2}{r}r^m\,dr\nonumber\\
        &\ -4m\int_I\frac{\rho_tgg_t}{r}u_{tt}r^m\,dr
        -2m\int_I\frac{\rho g_t^2}{r}u_{tt}r^m\,dr
        -2m\int_I\frac{\rho gg_{tt}}{r}u_{tt}r^m\,dr
        \nonumber\\
        =& -4\int_I\rho uu_{tt}u_{rtt}r^m\,dr
        -\int_I(\rho u)_{t}(u_t+uu_r)u_{rtt}r^m\,dr
        -\int_I(\rho u)_{t}(3u_{rt}+u_r^2+uu_{rr})u_{tt}r^m\,dr\nonumber\\
        &\ -2\int_I\rho_tu_tu_ru_{tt}r^m\,dr
        -\int_I\rho u_ru_{tt}^2r^m\,dr
        +\int_I P_{tt}u_{\xi tt}r^m\,dr
        -\int_I(\rho H^2)_{tt}u_{rtt}r^m\,dr\nonumber\\
        &\
        -m\int_I\frac{(\rho u)_{t}g^2}{r}u_{rtt}r^m\,dr
        -m\int_I(\rho u)_{t}\frac{2gg_rr-g^2}{r^2}u_{tt}r^m\,dr
        -2m\int_I\frac{2\rho_tgg_t+\rho g_t^2+\rho gg_{tt}}{r}u_{tt}r^m\,dr
        \nonumber\\
        \triangleq&\ \sum_{i=1}^{10} Y_i.
	\end{align}
For $Y_1$ and $Y_2$, applying H\"{o}lder's and Cauchy's inequalities, \eqref{3.3-1}, \eqref{4.2-0}, \eqref{4.2-1}, \eqref{4.3-1}, \eqref{4.3-1-1}, and \eqref{4.5-4-1103}, we deduce
    \begin{equation}
		\label{4.6-4}
        Y_1
        \leq C\left\|\rho^{\frac{1}{2}}u\right\|_{L^\infty(I)}
        \left(\int_I\rho u_{tt}^2r^m\,dr\right)^{\frac{1}{2}}
        \left(\int_I u_{rtt}^2r^m\,dr\right)^{\frac{1}{2}}
        \leq \va\int_I u_{rtt}^2r^m\,dr
        +C(\va)\int_I\rho u_{tt}^2r^m\,dr,
	\end{equation}
and
    \begin{align}
		\label{4.6-5}
        Y_2
        \leq&\ C
        \left(\|u_t\|_{L^\infty(I)}
        +\|u u_r\|_{L^\infty(I)}\right)
        \left[\|u\|_{L^\infty(I)}
        \left(\int_I\rho_t^2r^m\,dr\right)^{\frac{1}{2}}
        +\|\rho\|_{L^\infty(I)}^{\frac{1}{2}}
        \left(\int_I\rho u_{t}^2r^m\,dr\right)^{\frac{1}{2}}\right]
        \left(\int_I u_{rtt}^2r^m\,dr\right)^{\frac{1}{2}}\nonumber\\
        \leq&\ \va\int_I u_{rtt}^2r^m\,dr
        +C(\va)\left(1+\int_I\left(u_{rt}^2
        +\frac{mu_t^2}{r^2}\right)r^m\,dr\right).
	\end{align}
For $Y_3$ and $Y_4$, by H\"{o}lder's and Cauchy's inequalities, \eqref{3.3-1}, \eqref{4.1-1}, \eqref{4.2-0}, \eqref{4.2-1}, \eqref{4.3-1}, \eqref{4.3-1-1}, and \eqref{4.5-4-1103}, we derive
    \begin{align}
		\label{4.6-6}
        Y_3
        \leq&\ C\|u_{tt}\|_{L^\infty(I)}
        \left[\|u\|_{L^\infty(I)}
        \left(\int_I\rho_t^2r^m\,dr\right)^{\frac{1}{2}}
        +\|\rho\|_{L^\infty(I)}^{\frac{1}{2}}
        \left(\int_I\rho u_{t}^2r^m\,dr\right)^{\frac{1}{2}}\right]\nonumber\\
        &\ \times\left[
        \left(\int_I u_{rt}^2r^m\,dr\right)^{\frac{1}{2}}
        +\|u_r\|_{L^\infty(I)}\left(\int_I u_{r}^2r^m\,dr\right)^{\frac{1}{2}}
        +\|u\|_{L^\infty(I)}\left(\int_I u_{rr}^2r^m\,dr\right)^{\frac{1}{2}}\right]
        \nonumber\\
        \leq&\ \va\int_I\left(u_{rtt}^2+\frac{mu_{tt}^2}{r^2}\right)r^m\,dr
        +C(\va)\left(1+\int_I u_{rt}^2r^m\,dr\right),
	\end{align}
and
    \begin{align}
		\label{4.6-71}
        Y_4
        \leq&\ C\|u_{tt}\|_{L^\infty(I)}
        \|u_t\|_{L^\infty(I)}
        \left(\int_I\rho_t^2r^m\,dr\right)^{\frac{1}{2}}
        \left(\int_I u_{r}^2r^m\,dr\right)^{\frac{1}{2}}\nonumber\\
        \leq&\ \va\int_I\left(u_{rtt}^2+\frac{mu_{tt}^2}{r^2}\right)r^m\,dr
        +C(\va)\left(1+\int_I\left(u_{rt}^2
        +\frac{mu_t^2}{r^2}\right)r^m\,dr\right),
	\end{align}
where we have used the following estimate
    \begin{equation*}
        \|u_{tt}\|_{L^\infty(I)}
        \leq C\left(\int_I\left(u_{rtt}^2+\frac{mu_{tt}^2}{r^2}\right)r^m
        \,dr\right)^{\frac{1}{2}}
	\end{equation*}
by \eqref{2.3-2} with $\varphi=u_{tt}$.
For $Y_5$, H\"{o}lder's inequality with \eqref{4.3-1-1} yields that
    \begin{equation}
		\label{4.6-72}
        Y_5
        \leq \|u_{r}\|_{L^\infty(I)}\int_I\rho u_{tt}^2r^m\,dr
        \leq C\int_I\rho u_{tt}^2r^m\,dr.
	\end{equation}
For $Y_6$ and $Y_7$, using H\"{o}lder's and Cauchy's inequalities, \eqref{1.7}, \eqref{3.3-1}, \eqref{coro3.1-1}, \eqref{4.2-1}, and \eqref{4.4-1-1}, we have
    \begin{align}
		\label{4.6-8}
        Y_6
        =&\ \int_I\left(P''(\rho)\rho_t^2+P'(\rho)\rho_{tt}\right)
        \left(u_{rtt}+\frac{mu_{tt}}{r}\right)r^m\,dr\nonumber\\
        \leq&\ C\left[\left\|P''(\rho) \rho_t\right\|_{L^\infty(I)}
        \left(\int_I\rho_t^2r^m\,dr\right)^{\frac{1}{2}}
        +\left\|P'(\rho)\right\|_{L^\infty(I)}
        \left(\int_I\rho_{tt}^2r^m\,dr\right)^{\frac{1}{2}}\right]
        \left(\int_I\left(u_{rtt}^2
        +\frac{mu_{tt}^2}{r^2}\right)r^m\,dr\right)^{\frac{1}{2}}\nonumber\\
        \leq&\ \va\int_I\left(u_{rtt}^2+\frac{mu_{tt}^2}{r^2}\right)r^m\,dr
        +C(\va)\left(1+\int_I\rho_{tt}^2r^m\,dr\right),
	\end{align}
and
    \begin{align}
		\label{4.6-9}
        Y_7
        =& -\int_I\left(\rho_{tt}H^2+4H\rho_tH_t+2\rho H_t^2+2\rho HH_{tt}\right)u_{rtt}r^m\,dr\nonumber\\
        \leq&\ C\|(H+\rho)(H+|H_t|)\|_{L^\infty(I)}
        \left(\int_I\left(\rho_{tt}^2+\rho_t^2+H_t^2+H_{tt}^2\right)r^m\,dr\right)^{\frac{1}{2}}
        \left(\int_I u_{rtt}^2r^m\,dr\right)^{\frac{1}{2}}\nonumber\\
        \leq&\ \va\int_I u_{rtt}^2r^m\,dr
        +C(\va)\left(1+\int_I\left(\rho_{tt}^2+H_{tt}^2\right)r^m\,dr\right).
	\end{align}
For $Y_8$, $Y_9$, and $Y_{10}$, employing H\"{o}lder's and Cauchy's inequalities, \eqref{3.2-1}, \eqref{3.3-1}, \eqref{4.2-0}, \eqref{4.2-1}, \eqref{4.3-1}, \eqref{4.4-1}, and \eqref{4.4-1-1}, one gets
    \begin{align}
        \label{4.6-11}
        Y_8+Y_9
        \leq&\ C
        \left[\|u\|_{L^\infty(I)}
        \left(\int_I\rho_t^2r^m\,dr\right)^{\frac{1}{2}}
        +\|\rho\|_{L^\infty(I)}^{\frac{1}{2}}
        \left(\int_I\rho u_{t}^2r^m\,dr\right)^{\frac{1}{2}}\right]\nonumber\\
        &\ \times\left(\|g g_r\|_{L^\infty(I)}
        +\|g\|_{L^\infty(I)}^2\right)
        \left(\int_I\left(u_{rtt}^2
        +\frac{mu_{tt}^2}{r^2}\right)r^m\,dr\right)^{\frac{1}{2}}\nonumber\\
        \leq&\ \va\int_I\left(u_{rtt}^2
        +\frac{mu_{tt}^2}{r^2}\right)r^m\,dr+C(\va),
	\end{align}
and
    \begin{align}
        \label{4.6-12}
        Y_{10}
        \leq&\ C
        \left(\|gg_t\|_{L^\infty(I)}
        +\|\rho g_t\|_{L^\infty(I)}
        +\|\rho g\|_{L^\infty(I)}\right)
        \left(\int_I\left(\rho_{t}^2+g_{t}^2+g_{tt}^2\right)
        r^m\,dr\right)^{\frac{1}{2}}
        \left(\int_I\frac{mu_{tt}^2}{r^2}r^m\,dr\right)^{\frac{1}{2}}\nonumber\\
        \leq&\ \va\int_I\frac{mu_{tt}^2}{r^2}r^m\,dr+C(\va).
	\end{align}
Plugging \eqref{4.6-4}--\eqref{4.6-12} into \eqref{4.6-3}, and choosing $\va>0$ suitably small, we obtain
    \begin{equation}
        \label{4.6-13}
        \frac{d}{dt}\int_I\rho u_{tt}^2r^m\,dr
        +\nu\int_I\left(u_{rtt}^2+\frac{mu_{tt}^2}{r^2}\right)r^m\,dr
        \leq C\int_I\left(\rho u_{tt}^2+u_{rt}^2
        +\frac{mu_t^2}{r^2}+\rho_{tt}^2+H_{tt}^2\right)r^m\,dr+C.
	\end{equation}
Multiplying \eqref{4.6-13} by $t^2$, and integrating the resulting inequality over $[s,\tilde{t}]$ with $0< s\leq \tilde{t}\leq T$, one has
    \begin{align}
        \label{4.6-14}
        &\ \tilde{t}^2\int_I\rho u_{tt}^2(r,\tilde{t})r^m\,dr
        +\nu\int_s^{\tilde{t}}\int_I t^2
        \left(u_{rtt}^2+\frac{mu_{tt}^2}{r^2}\right)r^m\,drdt\nonumber\\
        \leq&\ s^2\int_I\rho u_{tt}^2(r,s)r^m\,dr
        +2\int_s^{\tilde{t}}\int_I t\rho u_{tt}^2r^m\,drdt\nonumber\\
        &\ +C\int_s^{\tilde{t}}\int_I t^2\left(\rho u_{tt}^2+u_{rt}^2
        +\frac{mu_t^2}{r^2}+\rho_{tt}^2+H_{tt}^2\right)r^m\,drdt+C.
	\end{align}
It follows from \eqref{4.5-1} that
    \begin{equation*}
        t\int_I\rho u_{tt}^2r^m\,dr\in L^1([0,T]),
	\end{equation*}
which together with Lemma \ref{le2.5} implies that there exists a sequence $\{s_k\}$ such that
    \begin{equation*}
        s_k\to0,\ s_k^2\int_I\rho u_{tt}^2(r,s_k)r^m\,dr\to0
        \quad\text{as}\ k\to\infty.
	\end{equation*}
Taking $s=s_k$ in \eqref{4.6-14}, letting $k\to\infty$, and then utilizing Gronwall's inequality and \eqref{4.5-1}, we obtain
    \begin{equation*}
        \sup_{0\leq t\leq T}t^2\int_I\rho u_{tt}^2r^m\,dr
        +\int_0^T\int_I t^2\left(u_{rtt}^2+\frac{mu_{tt}^2}{r^2}\right)r^m\,drdt
        \leq C.
	\end{equation*}
Moreover, we deduce from \eqref{4.5-1}, \eqref{4.5-19}, and the above estimate that
    \begin{equation*}
        \sup_{0\leq t\leq T}t^2\int_I u_{rrt}^2r^m\,dr
        \leq C.
	\end{equation*}
The proof of Lemma \ref{le4.6} is finished.
\end{proof}

\section{Proofs of Theorems \ref{th1.1} and \ref{th2.1}}\label{sec5}

First, based on the local-in-time well-posedness obtained in Lemma \ref{le2.0-1} and the global-in-time a priori estimates established in Lemmas \ref{le3.1}--\ref{le3.3} and \ref{le4.1}--\ref{le4.6}, we are in a position to prove Theorem \ref{th2.1}.

\begin{proof}[\textbf{Proof of Theorem \ref{th2.1}.}]
By virtue of Lemma \ref{le2.0-1}, there exists a local classical solution $(\rho,u,H,g)(r,t)$ to the problem \eqref{2.9}--\eqref{2.9-1} in $I\times(0,T_*]$ with some $T_*>0$.
Let $T^*$ be the maximum existence time of the solution $(\rho,u,H,g)(r,t)$ obtained in Lemma \ref{le2.0-1}.
It is clear that $T^*\geq T_*$.

Below, we claim that $T^*>T$ with $T>0$ being any fixed positive constant given in Theorem \ref{th2.1}.
Otherwise, suppose $T^*\leq T$.
Then all the a priori estimates established in Lemmas \ref{le3.1}--\ref{le3.3} and \ref{le4.1}--\ref{le4.6} hold with $T$ replaced by $T^*$.
Therefore,
the function
    \begin{equation*}
        (\bar{\rho},\bar{u},\bar{H},\bar{g})(r)
        =(\rho,u,H,g)(r,T^*)
        \triangleq \lim\limits_{t\to T^*}(\rho,u,H,g)(r,t)
	\end{equation*}
satisfies
    \begin{equation*}
        \left(r^{\frac{m}{2}}\bar{\rho},\ r^{\frac{m}{2}}\bar{u},\
        r^{\frac{m}{2}}\bar{H},\ r^{\frac{m}{2}}\bar{g}\right)\in H^2(I),\quad
        \bar{u}(a)=\bar{u}(b)=0,
	\end{equation*}
and
    \begin{equation*}
        \bar{\al}\leq\bar{\rho}(r),\ \bar{g}(r)\leq \bar{\be},\quad
        \left(\bar{\rho} \bar{H}\bar{g}^m\right)(r)=1\quad
        \text{for}\ r\in I,
	\end{equation*}
where $0<\bar{\al},\bar{\be}<\infty$ are some fixed constants.
Using Lemma \ref{le2.0-1} again, we can take $(\bar{\rho},\bar{u},\bar{H},\bar{g})(r)$ as the initial data and extend the local classical solution beyond $T^*$, which contradicts
the assumption that $T^*$ is the maximum existence time of the solution $(\rho,u,H,g)(r,t)$.
It thus holds that $T^*>T$ for any $T>0$.
This completes the proof of Theorem \ref{th2.1}.
\end{proof}

In the following lemma, we show that the regularities in \eqref{th1.1-1} for the initial data $(\rho_0,U_0,\mathbb{F}_0)(x)$ in Cartesian coordinates and the corresponding regularities in \eqref{th2.1-1} for $(\rho_0,u_0,H_0,g_0)(r)$ in spherical coordinates are equivalent.
\begin{Lemma}\label{le5.1}
Let $n=2$ or $3$, and $0<a,b<\infty$.
Denote $\Omega=\{x\in\mathbb{R}^n \mid a<|x|<b\}$ and $I=(a,b)$.
If the initial data $(\rho_0,U_0,\mathbb{F}_0)(x)$ take the following form:
    \begin{equation}
        \label{5.1-1}
        \rho_0(x)=\rho_0(r),\quad
        U_0(x)=u_0(r)\frac{x}{r},\quad
        \mathbb{F}_0(x)=f_0(r)\frac{x\otimes x}{r^2}+g_0(r)\mathbb{I}_n,
        \quad r=|x|,
	\end{equation}
then the following two assertions are equivalent:
    \begin{align}
        (i)\quad&(\rho_0(x),U_0(x),\mathbb{F}_0(x))\in H^2(\Omega);\label{5.1-2}\\
        (ii)\quad&\left(r^{\frac{m}{2}}\rho_0(r),\ r^{\frac{m}{2}}u_0(r),\
        r^{\frac{m}{2}}H_0(r),\ r^{\frac{m}{2}}g_0(r)\right)\in H^2(I),\label{5.1-3}
	\end{align}
where $m=n-1$ and $H_0(r)=f_0(r)+g_0(r)$.
\end{Lemma}

\begin{proof}
Let $S^{n-1}$ be the $(n-1)$-dimensional unit sphere in $\mathbb{R}^n$ ($n=2,3$), and $\varpi$ be the surface area of $S^{n-1}$.
We introduce the unit spherical coordinate transformation on $S^{n-1}$
as follows:
    \begin{equation*}
        \tilde{x}_n=\prod_{i=1}^{n-1}\sin\theta_i
        \quad\text{and}\quad
        \tilde{x}_k=\cos\theta_k\prod_{i=1}^{k-1}\sin\theta_i
        \quad \text{for}\ k=1,\dots,n-1,
	\end{equation*}
where $\theta_1,\dots,\theta_{n-2}\in[0,\pi]$ and $\theta_{n-1}\in[0,2\pi)$.
For any real integrable function $\psi(x)$, it holds that
    \begin{equation}
		\label{5.1-4}
        \int_{\Omega} \psi(x)\,dx
        =\int_I\int_{S^{n-1}} \psi(r\tilde{x})r^m\,d\si(\tilde{x})\,dr.
	\end{equation}

\textbf{Step 1:} $(i)\Longrightarrow(ii)$.
Assume that \eqref{5.1-2} holds.
Let
    \begin{equation*}
        e=\frac{x}{r},\quad
        \mathbb{P}=e\otimes e,\quad
        \mathbb{Q}=\mathbb{I}_n-\mathbb{P},\quad
        \left<z\right>=\frac{1}{\varpi}\int_{S^{n-1}} z(e)\,d\si(e).
	\end{equation*}
By \eqref{5.1-1} and the orthogonality of $\mathbb{P}$ and $\mathbb{Q}$, we have
    \begin{equation}
        \label{5.1-5}
        \rho_0(r)=\left<\rho_0(re)\right>,\quad
        u_0(r)=\left<e\cdot U_0(re)\right>,\quad
        H_0(r)=\left<\mathbb{P}:\mathbb{F}_0(re)\right>,\quad
        g_0(r)=\frac{1}{m}\left<\mathbb{Q}:\mathbb{F}_0(re)\right>.
	\end{equation}
Indeed, any of these averages can be written in the form
    \begin{equation*}
        \mathcal{T}_B W(r)=\left<B(e)W(re)\right>,
	\end{equation*}
where $B(e)$ is some linear functional of norm at most one.
Note that
    \begin{equation*}
        \frac{\pa W(re)}{\pa_r}
        =\frac{\pa W(x)}{\pa_{x_i}}\frac{x_i}{r},
	\end{equation*}
and
    \begin{equation*}
        \frac{\pa^2 W(re)}{{\pa_r}^2}
        =\frac{\pa}{\pa_r}\left(\frac{\pa W(x)}{\pa_{x_i}}\frac{x_i}{r}\right)
        =\frac{\pa}{\pa_{x_j}}\left(\frac{\pa W(x)}{\pa_{x_i}}\frac{x_i}{r}\right)\frac{x_j}{r}
        =\frac{\pa^2 W(x)}{\pa_{x_i}\pa_{x_j}}\frac{x_ix_j}{r^2}.
	\end{equation*}
It thus follows from Jensen's inequality that for $k=0,1,2$,
    \begin{align}
        \label{5.1-6}
        \int_I \left|\frac{\pa^k (\mathcal{T}_B W(r))}{{\pa_r}^k}\right|^2r^m\,dr
        &=\int_I \left|\left<B(e)\frac{\pa^k W(re)}{{\pa_r}^k}\right>\right|^2r^m\,dr
        \leq\int_I \Bigg(\frac{1}{\varpi}\int_{S^{n-1}} \left|B(e)\frac{\pa^k W(re)}{{\pa_r}^k}\right|^2\,d\si(e)\Bigg)r^mdr\nonumber\\
        &\leq\frac{1}{\varpi}\int_I \int_{S^{n-1}} |\na^k W(re)|^2r^m\,d\si(e)dr
        =\frac{1}{\varpi}\int_\Omega |\na^k W(x)|^2\,dx.
	\end{align}
Applying \eqref{5.1-2}, \eqref{5.1-5}, and \eqref{5.1-6}, we obtain
    \begin{equation}
		\label{5.1-7}
        \left(r^{\frac{m}{2}}\varphi(r),
        r^{\frac{m}{2}}(\varphi(r))_r,
        r^{\frac{m}{2}}(\varphi(r))_{rr}\right)\in L^2(I)
        \quad\text{for}\ \varphi(r)=\rho_0(r),u_0(r),H_0(r),g_0(r).
	\end{equation}
Moreover, a direct calculation gives that
    \begin{align*}
		\left(r^{\frac{m}{2}}\varphi(r)\right)_r
        &=\frac{m}{2}r^{\frac{m-2}{2}}\varphi(r)
        +r^{\frac{m}{2}}(\varphi(r))_r,\\
        \left(r^{\frac{m}{2}}\varphi(r)\right)_{rr}
        &=\frac{m(m-2)}{4}r^{\frac{m-4}{2}}\varphi(r)
        +mr^{\frac{m-2}{2}}(\varphi(r))_r
        +r^{\frac{m}{2}}(\varphi(r))_{rr},
	\end{align*}
which combined with \eqref{5.1-7} implies
\eqref{5.1-3} for $a>0$.

\textbf{Step 2:} $(ii)\Longrightarrow(i)$.
Assume that \eqref{5.1-3} holds.
Then, we have for $\varphi(r)=\rho_0(r),u_0(r),H_0(r),g_0(r)$,
    \begin{align*}
		r^{\frac{m}{2}}(\varphi(r))_r
        &=\left(r^{\frac{m}{2}}\varphi(r)\right)_r
        -\frac{m}{2}r^{\frac{m-2}{2}}\varphi(r),\\
        r^{\frac{m}{2}}(\varphi(r))_{rr}
        &=\left(r^{\frac{m}{2}}\varphi(r)\right)_{rr}
        -\frac{m(m-2)}{4}r^{\frac{m-4}{2}}\varphi(r)
        -mr^{\frac{m-2}{2}}(\varphi(r))_r.
	\end{align*}
The above two identities together with \eqref{5.1-3}, $f_0(r)=H_0(r)-g_0(r)$, and $a>0$ yield that
    \begin{equation}
		\label{5.1-8}
        \left(r^{\frac{m}{2}}\varphi(r),
        r^{\frac{m}{2}}(\varphi(r))_r,
        r^{\frac{m}{2}}(\varphi(r))_{rr}\right)\in L^2(I)
        \quad\text{for}\ \varphi(r)=\rho_0(r),u_0(r),f_0(r),g_0(r).
	\end{equation}
Under the condition \eqref{5.1-1}, we obtain
    \begin{itemize}
        \item for $\rho_0(x)$,
        \begin{equation*}
		\frac{\pa \rho_0(x)}{\pa x_i}
        =(\rho_0(r))_r\frac{x_i}{r},\quad
        \frac{\pa^2 \rho_0(x)}{\pa x_i\pa x_j}
        =(\rho_0(r))_{rr}\frac{x_ix_j}{r^2}
        +(\rho_0(r))_r\left(\frac{\de^{ij}}{r}-\frac{x_ix_j}{r^3}\right);
	    \end{equation*}
        \item for $U_0(x)$,
        \begin{align*}
		\frac{\pa (U_0)_i(x)}{\pa x_j}
        =&\ \frac{\pa}{\pa x_j}\left(u_0(r)\frac{x_i}{r}\right)
        =(u_0(r))_r\frac{x_ix_j}{r^2}
        +u_0(r)\left(\frac{\de^{ij}}{r}-\frac{x_ix_j}{r^3}\right),
        \\
        \frac{\pa^2 (U_0)_i(x)}{\pa x_j\pa x_k}
        =&\ (u_0(r))_{rr}\frac{x_ix_jx_k}{r^3}
        +(u_0(r))_r\Bigg(\frac{\de^{ik}x_j+\de^{jk}x_i+\de^{ij}x_k}{r^2}
        -3\frac{x_ix_jx_k}{r^4}\Bigg)\\
        &\ +u_0(r)\Bigg(3\frac{x_ix_jx_k}{r^5}
        -\frac{\de^{ij}x_k+\de^{ik}x_j+\de^{jk}x_i}{r^3}\Bigg);
	    \end{align*}
        \item for $\mathbb{F}_0(x)$,
        \begin{align*}
		\frac{\pa(\mathbb{F}_0)^{ij}(x)}{\pa x_k}
        =&\ \frac{\pa}{\pa x_k}
        \left(f_0(r)\frac{x_ix_j}{r^2}+g_0(r)\de^{ij}\right)\\
        =&\ (f_0(r))_r\frac{x_ix_jx_k}{r^3}
        +f_0(r)\Bigg(\frac{\de^{ik}x_j+\de^{jk}x_i}{r^2}-2\frac{x_ix_jx_k}{r^4}\Bigg)
        +(g_0(r))_r\frac{\de^{ij}x_k}{r},\\
        \frac{\pa^2(\mathbb{F}_0)^{ij}(x)}{\pa x_k\pa x_l}
        =&\ (f_0(r))_{rr}\frac{x_ix_jx_kx_l}{r^4}
        +(f_0(r))_r
        \Bigg(\frac{\de^{il}x_jx_k+\de^{jl}x_ix_k+\de^{kl}x_ix_j
        +\de^{ik}x_jx_l+\de^{jk}x_ix_l}{r^3}
        -5\frac{x_ix_jx_kx_l}{r^5}\Bigg)\\
        &\ +f_0(r)\Bigg(\frac{\de^{ik}\de^{jl}+\de^{jk}\de^{il}}{r^2}
        -2\frac{\de^{ik}x_jx_l+\de^{jk}x_ix_l+\de^{il}x_jx_k
        +\de^{jl}x_ix_k+\de^{kl}x_ix_j}{r^4}
        +8\frac{x_ix_jx_kx_l}{r^6}\Bigg)\\
        &\ +(g_0(r))_{rr}\frac{\de^{ij}x_kx_l}{r^2}
        +(g_0(r))_r\Bigg(\frac{\de^{ij}\de^{kl}}{r}-\frac{\de^{ij}x_kx_l}{r^3}\Bigg).
	    \end{align*}
    \end{itemize}
For $a>0$, we deduce \eqref{5.1-2} from the above calculations, \eqref{5.1-8}, and \eqref{5.1-4}.
The proof of Lemma \ref{le5.1} is finished.
\end{proof}

\begin{Remark}\label{re5.1}
By the arguments similar to those in the proof of Lemma \ref{le5.1},
it is not difficult to deduce the regularities of $(\rho,U,\mathbb{F})(x,t)$ in \eqref{th1.1-4} from the corresponding regularities of $(\rho,u,H,g)(r,t)$ in \eqref{th2.1-4}.
Conversely, from \eqref{th1.1-4},
we can obtain \eqref{th2.1-4}, except for $r^{\frac{m}{2}}g_{tt}\in L^\infty(0,T;L^2(I))$.
To derive the $L^\infty(0,T;L^2(I))$ estimate of $r^{\frac{m}{2}}g_{tt}$,
we differentiate the equation $\eqref{2.9}_4$ with respect to $t$ and obtain
    \begin{equation*}
        |g_{tt}|=\left|-ug_{rt}-u_tg_r+\frac{ug_t+u_tg}{r}\right|
        \leq |u|\left(|g_{rt}|+\frac{|g_t|}{a}\right)
        +\rho^{-\frac{1}{2}}\left|\rho^{\frac{1}{2}}u_t\right|
        \left(|g_r|+\frac{|g|}{a}\right).
	\end{equation*}
Hence, we deduce that for $t\in[0,T]$,
    \begin{equation*}
        \int_I g_{tt}^2r^m\,dr
        \leq 4\left(1+a^{-2}\right)
        \left[\|u\|_{L^\infty(I)}^2+
        \left(\|g_r\|_{L^\infty(I)}^2+\|g\|_{L^\infty(I)}^2\right)
        \left\|\rho^{-1}\right\|_{L^\infty(I)}\right]
        \int_I \left(g_{rt}^2+g_t^2+\rho u_t^2\right)r^m\,dr,
	\end{equation*}
which implies
    \begin{equation*}
        \sup_{0\leq t\leq T}\int_I g_{tt}^2r^m\,dr
        \leq C(a,T).
	\end{equation*}
\end{Remark}

With Theorem \ref{th2.1}, Lemma \ref{le2.1}, and Lemma \ref{le5.1},
we are now ready to prove Theorem \ref{th1.1}.
\begin{proof}[\textbf{Proof of Theorem \ref{th1.1}.}]
Let $r=|x|$.
First, in Theorem \ref{th1.1}, the initial data
    \begin{equation*}
        \rho_0(x)=\rho_0(r),\quad
        U_0(x)=u_0(r)\frac{x}{r},\quad
        \mathbb{F}_0(x)=f_0(r)\frac{x\otimes x}{r^2}+g_0(r)\mathbb{I}_n
	\end{equation*}
are spherically symmetric and satisfy \eqref{th1.1-1} and \eqref{th1.1-3}.
This combined with Lemma \ref{le5.1} yields that the data $(\rho_0,u_0,H_0=f_0+g_0,g_0)(r)$ satisfy \eqref{th2.1-1}--\eqref{th2.1-2}.
Then it follows from Theorem \ref{th2.1} that the initial-boundary value problem \eqref{2.9}--\eqref{2.9-1} admits a unique global classical solution $(\rho,u,H,g)(r,t)$ in $I\times(0,\infty)$ satisfying \eqref{th2.1-3}--\eqref{th2.1-4} with any $T>0$.

Next, we set $f(r,t)=H(r,t)-g(r,t)$.
By virtue of Lemma \ref{le2.1}, one can denote
    \begin{equation}
        \label{1.9-1108}
        \rho(x,t)=\rho(r,t),\quad
        U(x,t)=u(r,t)\frac{x}{r},\quad
        \mathbb{F}(x,t)=f(r,t)\frac{x\otimes x}{r^2}+g(r,t)\mathbb{I}_n,
	\end{equation}
which, along with the boundary condition
    \begin{equation*}
        u(r,t)=0\quad
        \text{for}\ r=a\ \text{or}\ b,\ t\geq0
	\end{equation*}
in \eqref{2.9-1}, implies that the triple $(\rho,U,\mathbb{F})(x,t)$ satisfies the initial and boundary conditions \eqref{1.2}--\eqref{1.2-1}.
Moreover, by the definition of $(\rho,U,\mathbb{F})(x,t)$ given in \eqref{1.9-1108} and
the fact that $(\rho,u,H,g)(r,t)$ is the classical solution of system \eqref{2.9},
direct calculations give that $(\rho,U,\mathbb{F})(x,t)$ also satisfies the equations \eqref{1.1} pointwise.
Besides, using the regularities of $(\rho,u,H,g)(r,t)$ in \eqref{th2.1-3}--\eqref{th2.1-4} and the arguments analogous to those used in the proof of Lemma \ref{le5.1}, we obtain that the solution $(\rho,U,\mathbb{F})(x,t)$ satisfies \eqref{th1.1-4} and \eqref{th1.1-6} for any $T>0$ (see Remark \ref{re5.1}).

Finally, we show that the solution $(\rho,U,\mathbb{F})(x,t)$ obtained above is indeed a classical one to the initial-boundary value problem \eqref{1.1}--\eqref{1.2-1} in $\Omega\times(0,\infty)$.
It follows from \eqref{re2.3-2}--\eqref{re2.3-4} in Remark \ref{re2.3} and $f=H-g$ that for any $0<\tau<T<\infty$,
    \begin{equation}
        \label{5.4}
        (\rho,\ \rho_r,\ \rho_t,\ P(\rho)_r,\ u,\ u_r,\ f,\ f_r,\ f_t,\ g,\ g_r,\ g_t)\in C([a,b]\times[0,T]),
	\end{equation}
and
    \begin{equation}
        \label{5.5}
        (u_{rr},\ u_t)\in C([a,b]\times[\tau,T]).
	\end{equation}
Moreover, by the definition of $(\rho,U,\mathbb{F})(x,t)$ in \eqref{1.9-1108}, one has
    \begin{align*}
		\frac{\pa \rho(x,t)}{\pa x_i}
        =&\ (\rho(r,t))_r\frac{x_i}{r},\quad
        \frac{\pa \rho(x,t)}{\pa t}
        =(\rho(r,t))_t,\\
        \frac{\pa P(\rho(x,t))}{\pa x_i}
        =&\ \frac{\pa P(\rho)}{\pa \rho}\frac{\pa \rho(x,t)}{\pa x_i}
        =P'(\rho)(\rho(r,t))_r\frac{x_i}{r}
        =[P(\rho(r,t))]_r\frac{x_i}{r},\\
        \frac{\pa U_i(x,t)}{\pa x_j}
        =&\ \frac{\pa}{\pa x_j}\left(u(r,t)\frac{x_i}{r}\right)
        =(u(r,t))_r\frac{x_ix_j}{r^2}
        +u(r,t)\left(\frac{\de^{ij}}{r}-\frac{x_ix_j}{r^3}\right),\\
        \frac{\pa^2 U_i(x,t)}{\pa x_j\pa x_k}
        =&\ (u(r,t))_{rr}\frac{x_ix_jx_k}{r^3}
        +(u(r,t))_r\Bigg(\frac{\de^{ik}x_j+\de^{jk}x_i+\de^{ij}x_k}{r^2}
        -3\frac{x_ix_jx_k}{r^4}\Bigg)\\
        &\ +u(r,t)\Bigg(3\frac{x_ix_jx_k}{r^5}
        -\frac{\de^{ij}x_k+\de^{ik}x_j+\de^{jk}x_i}{r^3}\Bigg),\\
        \frac{\pa U_i(x,t)}{\pa t}
        =&\ (u(r,t))_t\frac{x_i}{r},\quad
        \frac{\pa\mathbb{F}^{ij}(x,t)}{\pa t}
        =(f(r,t))_t\frac{x_ix_j}{r^2}+(g(r,t))_t\de^{ij}\\
        \frac{\pa\mathbb{F}^{ij}(x,t)}{\pa x_k}
        =&\ \frac{\pa}{\pa x_k}
        \left(f(r,t)\frac{x_ix_j}{r^2}+g(r,t)\de^{ij}\right)\\
        =&\ (f(r,t))_r\frac{x_ix_jx_k}{r^3}
        +f(r,t)\Bigg(\frac{\de^{ik}x_j+\de^{jk}x_i}{r^2}-2\frac{x_ix_jx_k}{r^4}\Bigg)
        +(g(r,t))_r\frac{\de^{ij}x_k}{r}.
	\end{align*}
The above calculations with \eqref{5.4}--\eqref{5.5} together yield that
    \begin{equation}
        \label{5.6-1}
        (\rho,\ \na\rho,\ \rho_t,\ \na P(\rho),\ U,\ \na U,\ \mathbb{F},\ \na\mathbb{F},\ \mathbb{F}_t)\in C(\overline{\Omega}\times[0,T]),
	\end{equation}
and
    \begin{equation}
        \label{5.6-2}
        (\na^2 U,\ U_t)\in C(\overline{\Omega}\times[\tau,T])
	\end{equation}
for any $0<\tau<T<\infty$.
The proof of Theorem \ref{th1.1} is completed.
\end{proof}

\section*{Acknowledgements}


This work was supported by National Key R\&D Program of China (No. 2021YFA1002900). Zhong Tan was partially supported by National Natural Science Foundation of China (No. 12231016). Yong Wang was partially supported by Guangdong Provincial Key Laboratory of Applied Mathematics and Artificial Intelligence (No. 2026B1212020015).

\bigskip

{\bf Data Availability:} Data sharing is not applicable to this article.

\bigskip

{\bf Conflict of Interest:} The authors declare that they have no conflict of interest.

\appendix
\renewcommand{\appendixname}{Appendix~\Alph{section}}

\section{Proof of Lemma \ref{le2.0}}\label{appendix}
In this section, we prove the local well-posedness of the initial-boundary value problem \eqref{1.1}--\eqref{1.2-1} stated in Lemma \ref{le2.0}.
To begin with, we give some regularity estimates on the Lam\'{e} system with the Dirichlet boundary condition in a bounded annular domain.
\begin{Lemma}\label{leA.1}
Let $n=2$ or $3$, and $\Omega=\{x\in\mathbb{R}^n \mid a<|x|<b\}$ with some $0<a<b<\infty$.
Assume that $V=V(x)\in H^1(\Omega)$ is a weak solution to the following boundary value problem
    \begin{equation*}
            \begin{cases}
            \ -\mu\Delta V-(\mu+\la)\na\diver V
            =W,&x\in\Omega,\\
            \ V=0,&x\in\pa\Omega,
            \end{cases}
	\end{equation*}
where $\mu>0$ and $2\mu+n\la\geq0$.
If $W\in H^k(\Omega)$ for $k\geq0$, then there exists a positive constant $C$ depending only on $k$, $n$, $a$, $b$, $\mu$, and $\la$ such that
    \begin{equation}
		\label{A.1-1}
        \|\na^{k+2}V\|_{L^2(\Omega)}
        \leq C(\|W\|_{H^k(\Omega)}+\|\na V\|_{L^2(\Omega)}).
	\end{equation}
\end{Lemma}

\begin{proof}
The proof is similar to that of \cite[Lemma 13]{Cho-Choe-Kim2004}.
\end{proof}

Below, we show the proof of Lemma \ref{le2.0}.
\begin{proof}[\textbf{Proof of Lemma \ref{le2.0}.}]
Under the initial assumption \eqref{th1.1-1}, we can prove by the arguments similar to those employed in \cite{Kagei-Kawashima2006} that there exist a positive time $T_*>0$ and a unique solution $(\rho,U,\mathbb{F})(x,t)$ to the problem \eqref{1.1}--\eqref{1.2-1} in $\Omega\times(0,T_*]$ such that
    \begin{equation}
		\label{2.1-1}
        \begin{cases}
        \ (\rho,\ \mathbb{F})\in C([0,T_*];H^2(\Omega)),\quad
        U\in C([0,T_*];H^2(\Omega))\cap L^2(0,T_*;H^3(\Omega)),\\
        \ (\rho_t,\ \mathbb{F}_t)\in C([0,T_*];H^1(\Omega)),\quad
        \left(\rho_{tt},\ \mathbb{F}_{tt}\right)\in L^2(0,T_*; L^2(\Omega)),\\
        \ \rho^{\frac{1}{2}}U_t\in L^\infty(0,T_*;L^2(\Omega)),\quad
        U_t\in L^2(0,T_*;H^1(\Omega)).
        \end{cases}
	\end{equation}
We also refer the reader to \cite[Theorem 2.1]{Qian2011}.
In what follows, we further prove that the solution $(\rho,U,\mathbb{F})(x,t)$ satisfies
    \begin{equation}
		\label{2.1-2}
        \begin{cases}
        \ \left(t^{\frac{1}{2}}\rho_{tt},\ t^{\frac{1}{2}}\mathbb{F}_{tt},\ t^{\frac{1}{2}}\na U_t,\ t^{\frac{1}{2}}\na^3 U,\ t\rho^{\frac{1}{2}}U_{tt},\ t\na^2 U_t\right)
        \in L^\infty(0,T_*;L^2(\Omega)),\\
        \ \left(t^{\frac{1}{2}}\rho^{\frac{1}{2}}U_{tt},\ t^{\frac{1}{2}}\na^2 U_t,\ t\na U_{tt}\right)
        \in L^2(0,T_*;L^2(\Omega)).
        \end{cases}
	\end{equation}
We denote by $C>0$ a generic constant depending only on $T_*$, $n$, $a$, $b$, $\mu$, $\la$, $\hat{\rho}$, $\tilde{\rho}$, $\tilde{c}$, $P$, $P'$, $P''$, and the initial data.

First, differentiating $\eqref{1.1}_2$ with respect to $t$ gives
    \begin{align}
        \label{2.1-3}
         &\ \rho U_{tt}+\rho U\cdot\na U_t
        -\mu\De U_t-(\mu+\la)\na\diver U_t\nonumber\\
        =& -\rho_t(U_t+U\cdot\na U)
        -\rho U_t\cdot\na U
        -\na P_t
        +\diver(\rho \mathbb{F}\mathbb{F}^\top)_t.
	\end{align}
Multiplying \eqref{2.1-3} by $U_{tt}$, and integrating the resulting equation over $\Omega$, by the equation $\eqref{1.1}_1$ and integration by parts, we obtain
    \begin{align}
        \label{2.1-4}
        &\ \frac{1}{2}\frac{d}{dt}\int_\Omega \left[\mu|\na U_t|^2+(\mu+\la)|\diver U_t|^2\right]\,dx
        +\int_\Omega \rho|U_{tt}|^2\,dx\nonumber\\
        =&\ -\int_\Omega \rho(U\cdot\na U_t+U_t\cdot\na U)\cdot U_{tt}\,dx
        +\int_\Omega \diver(\rho U)(U_t+U\cdot\na U)\cdot U_{tt}\,dx\nonumber\\
        &\ -\int_\Omega \na P_t\cdot U_{tt}\,dx
        +\int_\Omega \diver(\rho \mathbb{F}\mathbb{F}^\top)_t\cdot U_{tt}\,dx\nonumber\\
        =& -\int_\Omega \rho[U\cdot\na (2U_t+U\cdot\na U)+U_t\cdot\na U]\cdot U_{tt}\,dx
        -\int_\Omega [(U_t+U\cdot\na U)\otimes\rho U]:\na U_{tt}\,dx\nonumber\\
        & +\int_\Omega P_t\diver U_{tt}\,dx
        -\int_\Omega (\rho \mathbb{F}\mathbb{F}^\top)_t:\na U_{tt}\,dx\nonumber\\
        \triangleq&\ \sum_{i=1}^4 \mathcal{I}_i.
	\end{align}
Applying H\"{o}lder's and Cauchy's inequalities, the Sobolev embedding theorem, \eqref{1.7}, and \eqref{2.1-1}, we estimate $\mathcal{I}_1$--$\mathcal{I}_4$ as follows.
    \begin{align*}
        \mathcal{I}_1
        \leq&\ C\int_\Omega \rho\left(|U||\na U_t|+|U||\na U|^2+|U|^2|\na^2 U|
        +|U_t||\na U|\right)|U_{tt}|\,dx\nonumber\\
        \leq&\ C\|\rho\|_{L^\infty(\Omega)}^{\frac{1}{2}}
        \Big(\|U\|_{L^\infty(\Omega)}\|\na U_t\|_{L^2(\Omega)}
        +\|U\|_{L^\infty(\Omega)}\|\na U\|_{L^4(\Omega)}^2\nonumber\\
        &\ +\|U\|_{L^\infty(\Omega)}^2\|\na^2 U\|_{L^2(\Omega)}
        +\|U_t\|_{L^4(\Omega)}\|\na U\|_{L^4(\Omega)}\Big)
        \left\|\rho^{\frac{1}{2}}U_{tt}\right\|_{L^2(\Omega)}\nonumber\\
        \leq&\ \frac{1}{4}\left\|\rho^{\frac{1}{2}}U_{tt}\right\|_{L^2(\Omega)}^2
        +C\left(1+\|U_t\|_{H^1(\Omega)}^2\right),
	\end{align*}
    \begin{align*}
        \mathcal{I}_2
        =& -\frac{d}{dt}\int_\Omega [(U_t+U\cdot\na U)\otimes\rho U]:\na U_{t}\,dx
        +\int_\Omega [(U_t+U\cdot\na U)\otimes\rho U]_t:\na U_{t}\,dx\nonumber\\
        \leq& -\frac{d}{dt}\int_\Omega [(U_t+U\cdot\na U)\otimes\rho U]:\na U_{t}\,dx
        +\int_\Omega (|U_{tt}|+|U_t||\na U|+|U||\na U_t|)
        \rho|U||\na U_{t}|\,dx\nonumber\\
        & +\int_\Omega (|U_t|+|U||\na U|)
        (|\rho_t||U|+\rho|U_t|)|\na U_{t}|\,dx\nonumber\\
        \leq& -\frac{d}{dt}\int_\Omega [(U_t+U\cdot\na U)\otimes\rho U]:\na U_{t}\,dx
        +C\left\|\rho^{\frac{1}{2}}U_{tt}\right\|_{L^2(\Omega)}
        \left\|\rho^{\frac{1}{2}}U\right\|_{L^\infty(\Omega)}
        \|\na U_t\|_{L^2(\Omega)}
        \nonumber\\
        & +C\left(\|U_t\|_{L^4(\Omega)}\|\na U\|_{L^4(\Omega)}
        \|\rho U\|_{L^\infty(\Omega)}
        +\|\na U_t\|_{L^2(\Omega)}\left\|\rho|U|^2\right\|_{L^\infty(\Omega)}\right)
        \|\na U_t\|_{L^2(\Omega)}\nonumber\\
        & +C(\|U_t\|_{L^4(\Omega)}
        +\|U\|_{L^\infty(\Omega)}\|\na U\|_{L^4(\Omega)})
        (\|\rho_t\|_{L^4(\Omega)}\|U\|_{L^\infty(\Omega)}
        +\|\rho\|_{L^\infty(\Omega)}\|U_t\|_{L^4(\Omega)})
        \|\na U_t\|_{L^2(\Omega)}\nonumber\\
        \leq& -\frac{d}{dt}\int_\Omega [(U_t+U\cdot\na U)\otimes\rho U]:\na U_{t}\,dx
        +\frac{1}{4}\left\|\rho^{\frac{1}{2}}U_{tt}\right\|_{L^2(\Omega)}^2
        +C\left(1+\|U_t\|_{H^1(\Omega)}^2\right)\left(1+\|\na U_t\|_{L^2}^2\right),
	\end{align*}
    \begin{align*}
        \mathcal{I}_3
        =&\ \frac{d}{dt}\int_\Omega P_t\diver U_t\,dx
        -\int_\Omega P_{tt}\diver U_t\,dx\nonumber\\
        =&\ \frac{d}{dt}\int_\Omega P_t\diver U_t\,dx
        -\int_\Omega \left(P''(\rho)\rho_t^2+P'(\rho)\rho_{tt}\right)\diver U_t\,dx\nonumber\\
        \leq&\ \frac{d}{dt}\int_\Omega P_t\diver U_t\,dx
        +C\left(\left\|P''(\rho)\right\|_{L^\infty(\Omega)}\|\rho_{t}\|_{L^4(\Omega)}^2
        +\left\|P'(\rho)\right\|_{L^\infty(\Omega)}\|\rho_{tt}\|_{L^2(\Omega)}\right)
        \|\na U_t\|_{L^2(\Omega)}\nonumber\\
        \leq&\ \frac{d}{dt}\int_\Omega P_t\diver U_t\,dx
        +C\left(1+\|\rho_{tt}\|_{L^2(\Omega)}^2+\|\na U_t\|_{L^2(\Omega)}^2\right),
	\end{align*}
and
    \begin{align*}
        \mathcal{I}_4
        =& -\frac{d}{dt}\int_\Omega (\rho \mathbb{F}\mathbb{F}^\top)_t:\na U_{t}\,dx
        +\int_\Omega (\rho \mathbb{F}\mathbb{F}^\top)_{tt}:\na U_{t}\,dx\nonumber\\
        \leq& -\frac{d}{dt}\int_\Omega (\rho \mathbb{F}\mathbb{F}^\top)_t:\na U_{t}\,dx
        +C\int_\Omega (|\rho_{tt}||\mathbb{F}|^2+
        |\rho_{t}||\mathbb{F}_{t}||\mathbb{F}|
        +\rho|\mathbb{F}_{t}|^2
        +\rho|\mathbb{F}||\mathbb{F}_{tt}|)|\na U_{t}|\,dx\nonumber\\
        \leq& -\frac{d}{dt}\int_\Omega (\rho \mathbb{F}\mathbb{F}^\top)_t:\na U_{t}\,dx
        +C\Big(\|\mathbb{F}\|_{L^\infty(\Omega)}^2\|\rho_{tt}\|_{L^2(\Omega)}
        +\|\mathbb{F}\|_{L^\infty(\Omega)}\|\rho_{t}\|_{L^4(\Omega)}\|\mathbb{F}_{t}\|_{L^4(\Omega)}\nonumber\\
        &\ +\|\rho\|_{L^\infty(\Omega)}\|\mathbb{F}_{t}\|_{L^4(\Omega)}^2
        +\|\rho\mathbb{F}\|_{L^\infty(\Omega)}\|\mathbb{F}_{tt}\|_{L^2(\Omega)}\Big)
        \|\na U_t\|_{L^2(\Omega)}\nonumber\\
        \leq& -\frac{d}{dt}\int_\Omega (\rho \mathbb{F}\mathbb{F}^\top)_t:\na U_{t}\,dx
        +C\left(1+\|\rho_{tt}\|_{L^2(\Omega)}^2+\|\mathbb{F}_{tt}\|_{L^2(\Omega)}^2
        +\|\na U_t\|_{L^2(\Omega)}^2\right).
	\end{align*}
Plugging the above estimates for $\mathcal{I}_1$--$\mathcal{I}_4$ into \eqref{2.1-4} gives
    \begin{equation}
        \label{2.1-9}
        \Lambda'(t)
        +\left\|\rho^{\frac{1}{2}}U_{tt}\right\|_{L^2(\Omega)}^2
        \leq C\left(1+\|\rho_{tt}\|_{L^2(\Omega)}^2
        +\|\mathbb{F}_{tt}\|_{L^2(\Omega)}^2+\|U_t\|_{H^1(\Omega)}^2\right)
        \left(1+\|\na U_t\|_{L^2(\Omega)}^2\right),
	\end{equation}
where
    \begin{align*}
        \Lambda(t)\triangleq&
        \int_\Omega \left[\mu|\na U_t|^2+(\mu+\la)|\diver U_t|^2\right]\,dx\\
        & +2\int_\Omega \left[\big((U_t+U\cdot\na U)\otimes\rho U\big):\na U_{t}
        -P_t\diver U_t+(\rho \mathbb{F}\mathbb{F}^\top)_t:\na U_{t}\right]\,dx.
	\end{align*}
Indeed, it follows from \eqref{1.7}, \eqref{2.1-1}, H\"{o}lder's and Cauchy's inequalities that
    \begin{align*}
        &\ 2\left|\int_\Omega \left[\big((U_t+U\cdot\na U)\otimes\rho U\big):\na U_{t}
        -P_t\diver U_t+(\rho \mathbb{F}\mathbb{F}^\top)_t:\na U_{t}\right]\,dx\right|\\
        \leq&\ C\left(\left\|\rho^{\frac{1}{2}}U\right\|_{L^\infty(\Omega)}
        \left\|\rho^{\frac{1}{2}}U_t\right\|_{L^2(\Omega)}
        +\left\|\rho|U|^2\right\|_{L^\infty(\Omega)}
        \|\na U\|_{L^2(\Omega)}\right)
        \|\na U_t\|_{L^2(\Omega)}\\
        &\ +C\left(\left\|P'(\rho)\right\|_{L^\infty(\Omega)}
        \|\rho_t\|_{L^2(\Omega)}
        +\|\mathbb{F}\|_{L^\infty(\Omega)}^2
        \|\rho_t\|_{L^2(\Omega)}
        +\|\rho\mathbb{F}\|_{L^\infty(\Omega)}\|\mathbb{F}_t\|_{L^2(\Omega)}\right)
        \|\na U_t\|_{L^2(\Omega)}\\
        \leq&\ \frac{\mu}{2}\|\na U_t\|_{L^2(\Omega)}^2+C,
	\end{align*}
which implies
    \begin{equation}
        \label{2.1-10}
        \frac{\mu}{2}\|\na U_t\|_{L^2(\Omega)}^2-C
        \leq \Lambda(t)
        \leq C\|\na U_t\|_{L^2(\Omega)}^2+C.
	\end{equation}
Multiplying \eqref{2.1-9} by $t$, and integrating the resulting inequality over $[s,\tilde{t}]$ with $0< s\leq \tilde{t}\leq T_*$, we derive
    \begin{align}
        \label{2.1-11}
        &\ \tilde{t}\Lambda(\tilde{t})
        +\int_s^{\tilde{t}}t\left\|\rho^{\frac{1}{2}}U_{tt}\right\|_{L^2(\Omega)}^2\,dt
        \nonumber\\
        \leq&\ s|\Lambda(s)|
        +\int_s^{\tilde{t}}\Lambda(t)\,dt
        +C\int_s^{\tilde{t}}t\left(1+\|\rho_{tt}\|_{L^2(\Omega)}^2
        +\|\mathbb{F}_{tt}\|_{L^2(\Omega)}^2+\|U_t\|_{H^1(\Omega)}^2\right)
        \left(1+\|\na U_t\|_{L^2(\Omega)}^2\right)\,dt.
	\end{align}
Since $U_t\in L^2(0,T_*;H^1(\Omega))$ (see \eqref{2.1-1}), one deduces from \eqref{2.1-10} that $|\Lambda(t)|\in L^1([0,T_*])$, which combined with Lemma \ref{le2.5} yields that there exists a sequence $\{s_k\}$ such that
    \begin{equation*}
        s_k\to0,\ s_k|\Lambda(s_k)|\to0\quad\text{as}\ k\to\infty.
	\end{equation*}
Taking $s=s_k$ in \eqref{2.1-11}, letting $k\to\infty$, and employing \eqref{2.1-10}, one has
    \begin{align*}
        &\ \frac{\mu}{2}\tilde{t}\|\na U_t(\cdot,\tilde{t})\|_{L^2(\Omega)}^2
        +\int_0^{\tilde{t}}t\left\|\rho^{\frac{1}{2}}U_{tt}\right\|_{L^2(\Omega)}^2\,dt\\
        \leq&\ C+C\int_0^{\tilde{t}}\|\na U_t\|_{L^2(\Omega)}^2\,dt
        +C\int_0^{\tilde{t}}t\left(1+\|\rho_{tt}\|_{L^2(\Omega)}^2
        +\|\mathbb{F}_{tt}\|_{L^2(\Omega)}^2+\|U_t\|_{H^1(\Omega)}^2\right)
        \left(1+\|\na U_t\|_{L^2(\Omega)}^2\right)\,dt,
	\end{align*}
which together with Gronwall's inequality and \eqref{2.1-1} leads to
    \begin{equation}
        \label{2.1-12}
        \sup_{0\leq t\leq T_*}t\|\na U_t\|_{L^2(\Omega)}^2
        +\int_0^{T_*}t\left\|\rho^{\frac{1}{2}}U_{tt}\right\|_{L^2(\Omega)}^2\,dt
        \leq C.
	\end{equation}
Indeed, for any fixed time $t\in(0,T_*]$, it follows from the equation $\eqref{1.1}_2$ that $U=U(x,t)$ is a solution of the following boundary value problem
    \begin{equation*}
            \begin{cases}
            \ -\mu\Delta U-(\mu+\la)\na\diver U
            =-\rho U_t-\rho U\cdot\na U-\nabla P
            +\diver(\rho\mathbb{F}\mathbb{F}^{\top}),&x\in\Omega,\\
            \ U=0,&x\in\pa\Omega.
            \end{cases}
	\end{equation*}
By the inequality \eqref{A.1-1} in Lemma \ref{leA.1}, H\"{o}lder's inequality, the Sobolev embedding theorem, \eqref{1.7}, and \eqref{2.1-1}, we get
    \begin{align}
		\label{2.1-13}
        \|\na^3 U\|_{L^2(\Omega)}
        \leq&\ C\left(\|\rho U_t\|_{H^1(\Omega)}
        +\|\rho U\cdot\na U\|_{H^1(\Omega)}
        +\|\nabla P\|_{H^1(\Omega)}
        +\|\diver(\rho\mathbb{F}\mathbb{F}^{\top})\|_{H^1(\Omega)}
        +\|\na U\|_{L^2(\Omega)}\right)\nonumber\\
        \leq&\ C\bigg[\|\rho\|_{L^\infty(\Omega)}^{\frac{1}{2}}
        \left\|\rho^{\frac{1}{2}}U_{t}\right\|_{L^2(\Omega)}
        +\|\na\rho\|_{L^4(\Omega)}\|U_t\|_{L^4(\Omega)}
        +\|\rho\|_{L^\infty(\Omega)}\|\na U_t\|_{L^2(\Omega)}\nonumber\\
        &\ +\|\rho U\|_{L^\infty(\Omega)}(\|\na U\|_{L^2(\Omega)}+\|\na^2 U\|_{L^2(\Omega)})
        +\|\na \rho\|_{L^4(\Omega)}\|U\|_{L^\infty(\Omega)}\|\na U\|_{L^4(\Omega)}\nonumber\\
        &\ +\|\rho\|_{L^\infty(\Omega)}\|\na U\|_{L^4(\Omega)}^2
        +\|P'(\rho)\|_{L^\infty(\Omega)}(\|\na \rho\|_{L^2(\Omega)}+\|\na^2 \rho\|_{L^2(\Omega)})
        +\|P''(\rho)\|_{L^\infty(\Omega)}\|\na \rho\|_{L^4(\Omega)}^2\nonumber\\
        &\ +\|\mathbb{F}\|_{L^\infty(\Omega)}^2(\|\na \rho\|_{L^2(\Omega)}+\|\na^2 \rho\|_{L^2(\Omega)})
        +\|\rho\mathbb{F}\|_{L^\infty(\Omega)}(\|\na \mathbb{F}\|_{L^2(\Omega)}+\|\na^2 \mathbb{F}\|_{L^2(\Omega)})\nonumber\\
        &\ +\|\mathbb{F}\|_{L^\infty(\Omega)}\|\na\rho\|_{L^4(\Omega)}
        \|\na\mathbb{F}\|_{L^4(\Omega)}
        +\|\rho\|_{L^\infty(\Omega)}\|\na\mathbb{F}\|_{L^4(\Omega)}^2
        +\|\na U\|_{L^2(\Omega)}\bigg]\nonumber\\
        \leq&\ C(1+\|\na U_t\|_{L^2(\Omega)}),
	\end{align}
where we have used the following estimate
    \begin{equation}
		\label{2.1-14}
        \|U_t\|_{L^4(\Omega)}
        \leq C\|U_t\|_{H^1(\Omega)}
        \leq C\|\na U_t\|_{L^2(\Omega)}
	\end{equation}
due to the Sobolev embedding $H^1(\Omega)\hookrightarrow L^4(\Omega)$ and Poincar\'{e}'s inequality.
It thus follows from \eqref{2.1-12} and \eqref{2.1-13} that
    \begin{equation}
        \label{2.1-12-1125}
        \sup_{0\leq t\leq T_*}t\|\na^3 U\|_{L^2(\Omega)}^2
        \leq C.
	\end{equation}
Moreover, for any fixed time $t\in(0,T_*]$, we deduce from \eqref{2.1-3} that $U_t=U_t(x,t)$ solves the following boundary value problem
    \begin{equation*}
            \begin{cases}
            \ -\mu\Delta U_t-(\mu+\la)\na\diver U_t\\
            \quad =-\rho U_{tt}-\rho(U\cdot\na U_t+U_t\cdot\na U)-\rho_t(U_t+U\cdot\na U)
            -\na P_t+\diver(\rho \mathbb{F}\mathbb{F}^\top)_t,&x\in\Omega,\\
            \ U_t=0,&x\in\pa\Omega.
            \end{cases}
	\end{equation*}
Employing the inequality \eqref{A.1-1} in Lemma \ref{leA.1}, H\"{o}lder's inequality, \eqref{1.7}, \eqref{2.1-1}, and \eqref{2.1-14}, one has
    \begin{align}
		\label{2.1-15}
        \|\na^2 U_t\|_{L^2(\Omega)}
        \leq&\ C\Big(\|\rho U_{tt}\|_{L^2(\Omega)}
        +\|\rho(U\cdot\na U_t+U_t\cdot\na U)\|_{L^2(\Omega)}
        +\|\rho_t(U_t+U\cdot\na U)\|_{L^2(\Omega)}\nonumber\\
        &\ +\|\na P_t\|_{L^2(\Omega)}
        +\|\diver(\rho \mathbb{F}\mathbb{F}^\top)_t\|_{L^2(\Omega)}
        +\|\na U_t\|_{L^2(\Omega)}\Big)\nonumber\\
        \leq&\ C\bigg[\|\rho\|_{L^\infty(\Omega)}^{\frac{1}{2}}
        \left\|\rho^{\frac{1}{2}}U_{tt}\right\|_{L^2(\Omega)}
        +\|\rho\|_{L^\infty(\Omega)}(\|U\|_{L^\infty(\Omega)}\|\na U_t\|_{L^2(\Omega)}+\|U_{t}\|_{L^4(\Omega)}\|\na U\|_{L^4(\Omega)})\nonumber\\
        &\ +\|\rho_t\|_{L^4(\Omega)}(\|U_{t}\|_{L^4(\Omega)}
        +\|U\|_{L^\infty(\Omega)}\|\na U\|_{L^4(\Omega)})
        +\|P''(\rho)\|_{L^\infty(\Omega)}\|\rho_t\|_{L^4(\Omega)}
        \|\na\rho\|_{L^4(\Omega)}\nonumber\\
        &\ +\|P'(\rho)\|_{L^\infty(\Omega)}\|\na\rho_t\|_{L^2(\Omega)}
        +\|\rho\|_{L^\infty(\Omega)}(\|\na\mathbb{F}\|_{L^4(\Omega)}
        \|\mathbb{F}_t\|_{L^4(\Omega)}
        +\|\mathbb{F}\|_{L^\infty(\Omega)}\|\na\mathbb{F}_t\|_{L^2(\Omega)})
        \nonumber\\&\
        +\|\mathbb{F}\|_{L^\infty(\Omega)}
        (\|\na\rho\|_{L^4(\Omega)}\|\mathbb{F}_t\|_{L^4(\Omega)}
        +\|\rho_t\|_{L^4(\Omega)}\|\na\mathbb{F}\|_{L^4(\Omega)}
        +\|\mathbb{F}\|_{L^\infty(\Omega)}\|\na\rho_t\|_{L^2(\Omega)})
        +\|\na U_t\|_{L^2(\Omega)}\bigg]\nonumber\\
        \leq&\ C\left(1+\left\|\rho^{\frac{1}{2}}U_{tt}\right\|_{L^2(\Omega)}
        +\|\na U_t\|_{L^2(\Omega)}\right),
	\end{align}
which together with \eqref{2.1-12} yields
    \begin{equation}
		\label{A.14}
        \int_0^{T_*}t\|\na^2 U_t\|_{L^2(\Omega)}^2\,dt
        \leq C.
	\end{equation}
With the equation $\eqref{1.1}_3$, applying H\"{o}lder's inequality, \eqref{2.1-1}, \eqref{2.1-12}, and \eqref{2.1-14}, we obtain
    \begin{align}
        \label{2.1-16}
        \sup_{0\leq t\leq T_*}t\|\mathbb{F}_{tt}\|_{L^2(\Omega)}^2
        =&\ \sup_{0\leq t\leq T_*}t\|(-U\cdot\na \mathbb{F}+\na U\mathbb{F})_t\|_{L^2(\Omega)}^2\nonumber\\
        \leq&\ C\sup_{0\leq t\leq T_*}t
        \Big(\|U_t\|_{L^4(\Omega)}\|\na\mathbb{F}\|_{L^4(\Omega)}
        +\|U\|_{L^\infty(\Omega)}\|\na\mathbb{F}_t\|_{L^2(\Omega)}\nonumber\\
        &\ +\|\na U_t\|_{L^2(\Omega)}\|\mathbb{F}\|_{L^\infty(\Omega)}
        +\|\na U\|_{L^4(\Omega)}\|\mathbb{F}_t\|_{L^4(\Omega)}\Big)^2\nonumber\\
        \leq&\ C.
	\end{align}
Repeating the arguments similar to the ones used in \eqref{2.1-16}, one can deduce from $\eqref{1.1}_1$ that
    \begin{equation}
        \label{A.15}
        \sup_{0\leq t\leq T_*}t\|\rho_{tt}\|_{L^2(\Omega)}^2
        \leq C.
	\end{equation}

Next, differentiating \eqref{2.1-3} with respect to $t$ gives
    \begin{align}
        \label{2.1-17-1210}
        &\ \rho U_{ttt}+\rho U\cdot\na U_{tt}
        -\mu\De U_{tt}-(\mu+\la)\na\diver U_{tt}\nonumber\\
        =& -2\rho_tU_{tt}
        -\rho_{tt}(U_t+U\cdot\na U)
        -2(\rho U)_t\cdot\na U_t
        -2\rho_t U_t\cdot\na U
        -\rho U_{tt}\cdot\na U
        -\na P_{tt}
        +\diver(\rho \mathbb{F}\mathbb{F}^\top)_{tt}.
	\end{align}
Multiplying \eqref{2.1-17-1210} by $U_{tt}$, and integrating the resulting equation over $\Omega$, by the equation $\eqref{1.1}_1$ and integration by parts, we derive
    \begin{align}
        \label{2.1-17}
        &\ \frac{1}{2}\frac{d}{dt}\int_\Omega \rho|U_{tt}|^2\,dx
        +\int_\Omega \left[\mu|\na U_{tt}|^2+(\mu+\la)|\diver U_{tt}|^2\right]\,dx\nonumber\\
        =&\ 2\int_\Omega \diver(\rho U)U_{tt}\cdot U_{tt}\,dx
        +\int_\Omega \diver(\rho U)_t(U_t+U\cdot\na U)\cdot U_{tt}\,dx\nonumber\\
        & -2\int_\Omega [(\rho U)_t\cdot\na U_t]\cdot U_{tt}\,dx
         -2\int_\Omega (\rho_tU_t\cdot\na U)\cdot U_{tt}\,dx\nonumber\\
        & -\int_\Omega (\rho U_{tt}\cdot\na U)\cdot U_{tt}\,dx
        -\int_\Omega \na P_{tt}\cdot U_{tt}\,dx
        +\int_\Omega \diver(\rho \mathbb{F}\mathbb{F}^\top)_{tt}\cdot U_{tt}\,dx\nonumber\\
        =& -4\int_\Omega (\rho U\cdot\na U_{tt})\cdot U_{tt}\,dx
        -\int_\Omega [(\rho U)_t\cdot\na U_{tt}]\cdot (U_t+U\cdot\na U)\,dx\nonumber\\
        & -\int_\Omega [(\rho U)_t\cdot\na (3U_t+U\cdot\na U)]\cdot U_{tt}\,dx
         -2\int_\Omega (\rho_tU_t\cdot\na U)\cdot U_{tt}\,dx\nonumber\\
        & -\int_\Omega (\rho U_{tt}\cdot\na U)\cdot U_{tt}\,dx
        +\int_\Omega P_{tt}\diver U_{tt}\,dx
        -\int_\Omega (\rho \mathbb{F}\mathbb{F}^\top)_{tt}:\na U_{tt}\,dx\nonumber\\
        \triangleq&\ \sum_{i=5}^{11}\mathcal{I}_i.
	\end{align}
Applying H\"{o}lder's and Cauchy's inequalities, the Sobolev embedding theorem, \eqref{1.7}, \eqref{2.1-1}, and \eqref{2.1-14}, we estimate $\mathcal{I}_5$--$\mathcal{I}_{11}$ as follows.
    \begin{align*}
        \mathcal{I}_5+\mathcal{I}_6
        \leq&\ C\left\|\rho^{\frac{1}{2}}U\right\|_{L^\infty(\Omega)}
        \left\|\rho^{\frac{1}{2}}U_{tt}\right\|_{L^2(\Omega)}
        \|\na U_{tt}\|_{L^2(\Omega)}\nonumber\\
        &\ +C(\|\rho_{t}\|_{L^4(\Omega)}\|U\|_{L^\infty(\Omega)}
        +\|\rho\|_{L^\infty(\Omega)}\|U_t\|_{L^4(\Omega)})
        (\|U_t\|_{L^4(\Omega)}+\|U\|_{L^\infty(\Omega)}\|\na U\|_{L^4(\Omega)})
        \|\na U_{tt}\|_{L^2(\Omega)}\nonumber\\
        \leq&\ C\left\|\rho^{\frac{1}{2}}U_{tt}\right\|_{L^2(\Omega)}
        \|\na U_{tt}\|_{L^2(\Omega)}
        +C(1+\|\na U_t\|_{L^2(\Omega)})^2\|\na U_{tt}\|_{L^2(\Omega)}\nonumber\\
        \leq&\ \frac{\mu}{6}\|\na U_{tt}\|_{L^2(\Omega)}^2
        +C\left(1+\left\|\rho^{\frac{1}{2}}U_{tt}\right\|_{L^2(\Omega)}^2
        +\|\na U_t\|_{L^2(\Omega)}^4\right),
	\end{align*}
    \begin{equation*}
        \mathcal{I}_9
        \leq C\|\na U\|_{L^\infty(\Omega)}
        \left\|\rho^{\frac{1}{2}}U_{tt}\right\|_{L^2(\Omega)}^2
        \leq C\|\na U\|_{H^2(\Omega)}
        \left\|\rho^{\frac{1}{2}}U_{tt}\right\|_{L^2(\Omega)}^2,
	\end{equation*}
and
    \begin{align*}
        \mathcal{I}_{10}+\mathcal{I}_{11}
        \leq&\ C\int_\Omega \left(
        |P''(\rho)||\rho_t|^2+|P'(\rho)||\rho_{tt}|
        +|\rho_{tt}||\mathbb{F}|^2+
        |\rho_{t}||\mathbb{F}_{t}||\mathbb{F}|
        +\rho|\mathbb{F}_{t}|^2
        +\rho|\mathbb{F}||\mathbb{F}_{tt}|
        \right)|\na U_{tt}|\,dx\nonumber\\
        \leq&\ C\Big[\left\|P''(\rho)\right\|_{L^\infty(\Omega)}
        \|\rho_{t}\|_{L^4(\Omega)}^2
        +\left\|P'(\rho)\right\|_{L^\infty(\Omega)}\|\rho_{tt}\|_{L^2(\Omega)}
        +\|\mathbb{F}\|_{L^\infty(\Omega)}^2\|\rho_{tt}\|_{L^2(\Omega)}
        \nonumber\\
        &\ +\|\mathbb{F}\|_{L^\infty(\Omega)}\|\rho_{t}\|_{L^4(\Omega)}
        \|\mathbb{F}_{t}\|_{L^4(\Omega)}
        +\|\rho\|_{L^\infty(\Omega)}\|\mathbb{F}_{t}\|_{L^4(\Omega)}^2
        +\|\rho\mathbb{F}\|_{L^\infty(\Omega)}\|\mathbb{F}_{tt}\|_{L^2(\Omega)}\Big]
        \|\na U_{tt}\|_{L^2(\Omega)}\nonumber\\
        \leq&\ \frac{\mu}{6}\|\na U_{tt}\|_{L^2(\Omega)}^2
        +C\left(1+\|\rho_{tt}\|_{L^2(\Omega)}^2
        +\|\mathbb{F}_{tt}\|_{L^2(\Omega)}^2\right).
	\end{align*}
For $\mathcal{I}_7$ and $\mathcal{I}_8$, the Sobolev embedding $H^1(\Omega)\hookrightarrow L^4(\Omega)$ together with Poincar\'{e}'s inequality yields
    \begin{equation}
		\label{2.1-14-1126}
        \|U_{tt}\|_{L^4(\Omega)}
        \leq C\|U_{tt}\|_{H^1(\Omega)}
        \leq C\|\na U_{tt}\|_{L^2(\Omega)}.
	\end{equation}
With \eqref{2.1-1}, \eqref{2.1-14}, and \eqref{2.1-14-1126}, we have
    \begin{align*}
        \mathcal{I}_7+\mathcal{I}_8
        \leq&\ C(\|\rho_{t}\|_{L^4(\Omega)}\|U\|_{L^\infty(\Omega)}
        +\|\rho\|_{L^\infty(\Omega)}\|U_t\|_{L^4(\Omega)}
        +\|\rho_t\|_{L^2(\Omega)}\|U_t\|_{L^4(\Omega)})\nonumber\\
        &\ \times(\|\na U_{t}\|_{L^2(\Omega)}
        +\|\na U\|_{L^4(\Omega)}^2
        +\|U\|_{L^\infty(\Omega)}\|\na^2 U\|_{L^2(\Omega)}
        +\|\na U\|_{L^\infty(\Omega)})
        \|U_{tt}\|_{L^4(\Omega)}\nonumber\\
        \leq&\ C(1+\|\na U_{t}\|_{L^2(\Omega)})
        (1+\|\na U_{t}\|_{L^2(\Omega)}+\|\na U\|_{H^2(\Omega)})
        \|\na U_{tt}\|_{L^2(\Omega)}\nonumber\\
        \leq&\ \frac{\mu}{6}\|\na U_{tt}\|_{L^2(\Omega)}^2
        +C\left(1+\|\na U_{t}\|_{L^2(\Omega)}^4+\|\na^3 U\|_{L^2(\Omega)}^4\right).
	\end{align*}
Substituting the above estimates for $\mathcal{I}_5$--$\mathcal{I}_{11}$ into \eqref{2.1-17} leads to
    \begin{align}
        \label{2.1-18}
        &\ \frac{d}{dt}\int_\Omega \rho|U_{tt}|^2\,dx
        +\int_\Omega \left[\mu|\na U_{tt}|^2+(\mu+\la)|\diver U_{tt}|^2\right]\,dx\nonumber\\
        \leq&\ C\left(1+\|\na U_{t}\|_{L^2(\Omega)}^4+\|\na^3 U\|_{L^2(\Omega)}^4
        +\|\rho_{tt}\|_{L^2(\Omega)}^2+\|\mathbb{F}_{tt}\|_{L^2(\Omega)}^2\right)
        +C\left(1+\|\na U\|_{H^2(\Omega)}^2\right)
        \left\|\rho^{\frac{1}{2}}U_{tt}\right\|_{L^2(\Omega)}^2.
	\end{align}
Multiplying \eqref{2.1-18} by $t^2$, and integrating the resulting inequality over $[\tau,\bar{t}]$ with $0< \tau\leq \bar{t}\leq T_*$, we derive
    \begin{align}
        \label{2.1-19}
        &\ \bar{t}^2\left\|\left(\rho^{\frac{1}{2}}U_{tt}\right)(\cdot,\bar{t})\right\|_{L^2(\Omega)}^2
        +\int_\tau^{\bar{t}}t^2\left[\mu\|\na U_{tt}\|_{L^2(\Omega)}^2
        +(\mu+\la)\|\diver U_{tt}\|_{L^2(\Omega)}^2\right]\,dt
        \nonumber\\
        \leq&\ \tau^2\left\|\left(\rho^{\frac{1}{2}}U_{tt}\right)(\cdot,\tau)\right\|_{L^2(\Omega)}^2
        +2\int_\tau^{\bar{t}}t\left\|\rho^{\frac{1}{2}}U_{tt}\right\|_{L^2(\Omega)}^2\,dt
        +C\int_\tau^{\bar{t}}t^2\left(1+\|\na U\|_{H^2(\Omega)}^2\right)
        \left\|\rho^{\frac{1}{2}}U_{tt}\right\|_{L^2(\Omega)}^2\,dt\nonumber\\
        &\ +C\int_\tau^{\bar{t}}t^2\left(1+\|\na U_{t}\|_{L^2(\Omega)}^4+\|\na^3 U\|_{L^2(\Omega)}^4+\|\rho_{tt}\|_{L^2(\Omega)}^2
        +\|\mathbb{F}_{tt}\|_{L^2(\Omega)}^2\right)\,dt.
	\end{align}
It follows from \eqref{2.1-12} that
    \begin{equation*}
        t\left\|\rho^{\frac{1}{2}}U_{tt}\right\|_{L^2(\Omega)}^2\in L^1([0,T_*]),
	\end{equation*}
which, along with Lemma \ref{le2.5}, yields that there exists a sequence $\{\tau_k\}$ such that
    \begin{equation*}
        \tau_k\to0,\ \tau_k^2\left\|\rho^{\frac{1}{2}}U_{tt}(\cdot,\tau_k)\right\|_{L^2(\Omega)}^2\to0
        \quad\text{as}\ k\to\infty.
	\end{equation*}
Taking $\tau=\tau_k$ in \eqref{2.1-19}, and letting $k\to\infty$, by \eqref{2.1-12} and \eqref{2.1-12-1125}, one deduces
    \begin{align*}
        &\ \bar{t}^2\left\|\left(\rho^{\frac{1}{2}}U_{tt}\right)(\cdot,\bar{t})\right\|_{L^2(\Omega)}^2
        +\int_0^{\bar{t}}t^2\left[\mu\|\na U_{tt}\|_{L^2(\Omega)}^2
        +(\mu+\la)\|\diver U_{tt}\|_{L^2(\Omega)}^2\right]\,dt\nonumber\\
        \leq&\ C
        +C\int_0^{\bar{t}}t^2\left(1+\|\na U\|_{H^2(\Omega)}^2\right)
        \left\|\rho^{\frac{1}{2}}U_{tt}\right\|_{L^2(\Omega)}^2\,dt
        +C\int_0^{\bar{t}}t^2\left(1+\|\rho_{tt}\|_{L^2(\Omega)}^2
        +\|\mathbb{F}_{tt}\|_{L^2(\Omega)}^2\right)\,dt,
	\end{align*}
which together with Gronwall's inequality and \eqref{2.1-1} implies
    \begin{equation}
        \label{2.1-20}
        \sup_{0\leq t\leq T_*}t^2\left\|\rho^{\frac{1}{2}}U_{tt}\right\|_{L^2(\Omega)}^2
        +\int_0^{T_*}t^2\|\na U_{tt}\|_{L^2(\Omega)}^2\,dt
        \leq C.
	\end{equation}
Finally, from the estimates \eqref{2.1-12}, \eqref{2.1-15}, and \eqref{2.1-20}, it follows that
    \begin{equation}
        \label{A.16}
        \sup_{0\leq t\leq T_*}t^2\|\na^2 U_t\|_{L^2(\Omega)}^2
        \leq C.
	\end{equation}
Collecting the estimates \eqref{2.1-12}, \eqref{2.1-12-1125}, \eqref{A.14}--\eqref{A.15}, \eqref{2.1-20}, and \eqref{A.16}, we arrive at \eqref{2.1-2} and hence complete the proof of Lemma \ref{le2.0}.
\end{proof}


\end{document}